\documentclass[11pt]{article}
\usepackage[margin=1in]{geometry}
\usepackage{amsmath,amssymb,amsthm}
\usepackage{xcolor}
\usepackage[shortlabels]{enumitem}
\usepackage[colorlinks=true,linkcolor=blue!60!black,citecolor=blue!60!black,urlcolor=blue!60!black]{hyperref}

\newtheorem{theorem}{Theorem}[section]
\newtheorem{lemma}[theorem]{Lemma}
\newtheorem{proposition}[theorem]{Proposition}
\newtheorem{corollary}[theorem]{Corollary}
\newtheorem*{theoremA}{Theorem A}
\newtheorem*{theoremB}{Theorem B}
\newtheorem*{theoremC}{Theorem C}
\theoremstyle{definition}

\newtheorem{question}[theorem]{Question}
\theoremstyle{remark}
\newtheorem{remark}[theorem]{Remark}

\newcommand{\Z}{\mathbb{Z}}
\newcommand{\Q}{\mathbb{Q}}

\newcommand{\Zp}{\mathbb{Z}_{p^\infty}}
\newcommand{\J}{\mathbb{J}}
\newcommand{\Fp}{\mathbb{F}_p}
\newcommand{\cc}{c.c.}
\newcommand{\gen}[1]{\langle #1\rangle}
\newcommand{\Aut}{\operatorname{Aut}}
\newcommand{\tl}[1]{\widetilde{#1}}
\title{Categoricity and non-universality of computable abelian groups}
\author{Alexander G. Melnikov\thanks{The author was supported by the Rutherford Discovery Fellowship RDF-VUW1902 of the
Royal Society Te Ap\=arangi.}\\[1ex]
\small Victoria University of Wellington, Wellington, New Zealand\\
\small\texttt{sasha.melnikov@vuw.ac.nz}}
\date{}

\begin{document}
\maketitle

\begin{abstract}
We prove that every computably categorical abelian group is relatively $\Delta^0_\alpha$-categorical for some computable
ordinal $\alpha$ (depending on the group), and that the same holds for every abelian group of
finite computable dimension, also after naming finitely many constants. Together with Turetsky's computably categorical
structure of non-computable Scott rank, this shows that the class of abelian groups is not universal under any notion of
effective universality that preserves computable categoricity (or computable dimension) and reflects relative
hyperarithmetical categoricity. %
We also give two examples of
relatively computably categorical mixed groups of rank one whose primary components are far from computably categorical,
and the easy case in which the primary components split off, where the bound is $\Delta^0_3$.
\end{abstract}

\paragraph{Use of generative AI.}
This paper grew out of the author's informal notes. Fable 5.2, Sonnet 5.5, GPT-6.2,  and
Opus 5.5 provided substantial assistance in developing the results
and proofs, proposing strategies and developing arguments, some of
which were retained in the manuscript, and in developing the accompanying Lean formalisation
\cite{LEAN}.  In many places, the
author's contributions to the development of the proofs cannot be
cleanly separated from those of the tools. The author has put
significant effort into verifying the proofs, into
explaining the results and the ideas behind them, and into
restructuring and rewriting the exposition so that the arguments
can be read and checked by a human reader independently of the
formalisation. The author takes full responsibility for the final
statements and proofs.

\tableofcontents

\section{Introduction}\label{sec:intro}
The study of algorithmic properties of abelian groups has a long tradition. The finitely generated case is essentially
folklore, and it has many applications, including those in algebraic topology; see, e.g.,
\cite[Chapter~1, \S11]{Mun84}, which is devoted to the computability of homology groups. The much more interesting case
is when the group is not finitely generated. Such studies can be traced back to Mal'cev \cite{Mal62}. Recall that a
countable group is \emph{computable} if its domain is a computable set of natural numbers and its operation is a
computable function. More generally, a countable (or finite) algebraic structure is \emph{computable} if its domain is
a computable set and its operations and relations are uniformly computable. Over the years, the subject has attracted
considerable attention, with early results by Lin~\cite{Lin81a,Lin81b}, Smith~\cite{Smi81}, Goncharov~\cite{Gon80} and
Khisamiev~\cite{Khi86}, among others. We refer the reader to the surveys \cite{Khi98,Mel14} and the book \cite{DM25}
for a detailed exposition of the theory.

Despite the relatively well-developed theory, some seemingly basic questions still remain unresolved. In the present
article we aim to partially close this gap by attacking the following problem:
\begin{center}
\emph{Is the class of abelian groups effectively universal?}
\end{center}

Informally, a class $\mathfrak K$ of countable structures is \emph{effectively universal} if every countable structure
(in a computable language) can be coded into a member of $\mathfrak K$ in such a way that the coding preserves the
computability-theoretic properties that we care about. For example, graphs, partial orders, lattices and fields are
universal in the strongest sense considered in the literature, and several further classes become universal once we
name finitely many constants \cite{HKSS,Mon,HTMM}; for fields, this is a theorem of Miller, Poonen, Schoutens and
Shlapentokh \cite{MPSS}.

The issue with this question is that the notion of effective universality is, essentially, not well established, since
different transformations may or may not preserve various properties of interest. Consider the weakest notion, in which
the coding is merely a computable transformation of indices of computable structures, and we require nothing but
injectivity on isomorphism types. Under this notion, already the class of torsion-free abelian groups is universal.
Indeed, the isomorphism relation on computable torsion-free abelian groups is complete among all $\Sigma^1_1$
equivalence relations on $\omega$ \cite{FFHKMM}; the proof is based on \cite{DMo08,FKMQS}. (We also note that, by a
recent result of Paolini and Shelah \cite{PS24}, the class of countable torsion-free abelian groups is Borel complete.)
However, such a transformation preserves essentially nothing but the isomorphism type, and this is unsatisfactory. In
\cite{HKSS}, a variety of universality notions were suggested, each preserving some property. In \cite{HTMM}, an attempt
was made to unify these definitions and to propose one general definition in terms of computable functors. However, the
same paper also contains another, perhaps the strongest possible, version of universality, via effective
bi-interpretability. In Proposition~\ref{prop:C3} below we note that, under this most `extreme' notion, abelian groups
are not effectively universal, as there are graphs that are not bi-interpretable (without parameters) with any abelian
group; this is a mere observation. What about the weaker notions?

The following notions are among the key properties that are typically used to convincingly establish that a class is
not universal:
\begin{enumerate}[label=\textup{(\Roman*)}]
\item computable dimension;
\item degree spectra;
\item $\Delta^0_\alpha$-dimension.
\end{enumerate}
We will not define degree spectra here (see, e.g., \cite{HKSS}). The \emph{computable dimension} of a computable
structure is the number of its computable presentations (computable copies) up to computable isomorphism, and to define
its \emph{$\Delta^0_\alpha$-dimension} we simply replace `computable isomorphism' with `$\Delta^0_\alpha$ isomorphism' in
this definition. A structure of computable dimension~$1$ is called \emph{computably categorical}, and a structure of
$\Delta^0_\alpha$-dimension~$1$ is called \emph{$\Delta^0_\alpha$-categorical}. Thus, for example, an effective
transformation of arbitrary structures into abelian groups would witness universality with respect to computable
dimension if it were injective on isomorphism types and also preserved the computable dimension. In particular, if some
computable dimensions are `missing' in a class, then the class cannot be effectively universal. This is the standard way
to argue that neither the class of torsion-free abelian groups nor the class of torsion abelian groups is effectively
universal. Indeed, a computable group in either class has computable dimension $1$ or $\omega$ (for torsion-free groups
see \cite{Gon80} and also \cite{Dob83,HTM}; for torsion groups see \cite{MN}), whereas there exist structures of finite
computable dimension greater than~$1$ \cite{Gon80b}.

Further, it is well known that for every computable ordinal $\alpha>0$ there is a computable structure that is
$\Delta^0_\alpha$-categorical but is not $\Delta^0_\beta$-categorical for any $\beta<\alpha$ (folklore after Ash~\cite{Ash86,Ash87}).  In particular, the class of completely decomposable groups,
i.e., of direct sums of subgroups of $(\Q,+)$, cannot be universal with respect to any transformation preserving this
property, since every computable group in this class is $\Delta^0_5$-categorical \cite{DM14}. A similar method, but in
primitive recursive algebra, has been implemented in \cite{DHKMT,DGMNT,KMM}.

It is fair to say that if at least one of
these properties (I)--(III) indicates that the class fails to be sufficiently `rich' (some spectra are missing, or some computable
or $\Delta^0_\alpha$-dimensions cannot be realised), then there is no hope of obtaining any `reasonable' transformation
of an arbitrary graph into a structure of the class that would be particularly useful from the perspective of the
theory.

At this point, we note that it is not known whether the class of abelian groups is effectively universal with respect
to either of the first two invariants, which are seemingly the most important ones. For computable dimension, it is
a well-known open question whether there is an abelian group of finite computable dimension greater than~$1$; see
Question~\ref{q:goncharov} in Section~\ref{sec:questions}. As for degree spectra, we note that in their recent preprint \cite{CHT} Crittenden
and Harrison-Trainor used the techniques of \cite{PS24} to construct a torsion-free abelian group that has no computable
copy but has a copy computable in every non-computable set; this gives further evidence that abelian groups might be
universal with respect to degree spectra.

In the present paper we use (III), in combination with (I), to argue that, nonetheless,

\begin{center}
\emph{the class of abelian groups
cannot be effectively universal.}
\end{center}

We show that every computable abelian group of finite computable dimension (in
particular, every computably categorical abelian group) has $\Delta^0_\alpha$-dimension~$1$ for some computable ordinal
$\alpha$; in fact, we prove a stronger, relativised version of this property (Theorems~A and~B below). This is not the
case for arbitrary structures: by a result of Turetsky \cite[Corollary~3]{Tur}, there is a computable structure of computable
dimension~$2$ whose $\Delta^0_\alpha$-dimension is at least~$2$ for every computable ordinal $\alpha$ (see
Theorem~\ref{thm:tur}). In fact, the class of abelian groups fails to be universal in a rather strong sense: the result
does not depend on the exact notion of coding, as long as the coding preserves computable categoricity and reflects
relative hyperarithmetical categoricity (Theorem~C). This of course contrasts with the results of
\cite{FFHKMM,PS24} mentioned above. However, those results rely on transformations that are not designed to preserve
effective properties of structures and are concerned only with injectivity on isomorphism types; thus, there is no
contradiction.

We remark here that the paper also grew out of our attempts to attack the following long-standing problem, which can
be traced back to Mal'cev. (The problem is often incorrectly attributed to Goncharov; see \cite{MN} and
\cite[Section~9.3.2]{DM25} for a discussion.)
\begin{center}
\emph{Describe computably categorical abelian groups.}
\end{center}
(See also Question~\ref{q:malcev} in Section~\ref{sec:questions}.)
For torsion-free abelian groups and for abelian $p$-groups, satisfactory descriptions have been known for a long time.
A computable torsion-free abelian group is computably categorical iff its rank is finite (Nurtazin \cite{Nur74}), and
the computably categorical abelian $p$-groups were described by Goncharov \cite{Gon80} and Smith \cite{Smi81}; we recall
their description in Section~\ref{sec:examples}. Both descriptions are purely algebraic. However, Melnikov and Ng
\cite{MN} illustrated that already in the torsion case there is plenty of pathology. Indeed, the index set of
computably categorical torsion abelian groups is $\Pi^0_4$-complete, and there exist computably categorical torsion
abelian groups that are not relatively computably categorical. Thus, as argued in \cite{MN} and in
\cite[Section~10.1.1]{DM25}, one should not expect a purely algebraic satisfactory description similar to those
obtained for the special cases of torsion-free groups and of $p$-groups. If no such description is to be expected, then
one should revise what is meant by a satisfactory description. Perhaps, if the index set of computably categorical
abelian groups were arithmetical, or at least hyperarithmetical, then one could conclude that such groups are
tractable. While our results fail to establish such a bound, we will see that we come close. By Theorem~A below, each
individual computably categorical abelian group is relatively $\Delta^0_\alpha$-categorical for some computable ordinal
$\alpha$, which is not the case for computably categorical structures in general \cite[Theorem~2 and Proposition~1]{Tur}.
Moreover, if the ordinal
$\alpha$ could be chosen independently of the group, then the index set would be hyperarithmetical; see Questions~\ref{q:uniform}
and~\ref{q:index} in Section~\ref{sec:questions}. Further, in Section~\ref{sec:examples} we give two new pathological examples of computably
categorical groups. These examples further indicate why Mal'cev's problem has remained open for so many years, and why
it has resisted the attacks of the publicly accessible AI models as of the end of 2026. While we fully expect that the
problem might be solvable using more advanced technology, it appears that quite significant machinery will have to be
used, some of which will have to be developed anew.

Finally, before we turn to the results, we note that our main results are in fact technical results about computable
categoricity, $\Delta^0_\alpha$-categoricity and computable dimension of abelian groups. Thus, if the reader is not
prepared to `buy' the argument above, they are welcome to take these results at their face value, and to ignore the
issues related to Mal'cev's question and the effective universality of the class.

\subsection{Main results}\label{subsec:main}

We begin with the strongest notion of universality, for which the answer is easy. A class $\mathfrak K$ is universal for
effective bi-interpretability if every countable structure is effectively bi-interpretable with a member of $\mathfrak K$
\cite{Mon,HTMM}. It is well known that bi-interpretable structures have isomorphic automorphism groups; this holds already
for bi-interpretations in $L_{\omega_1\omega}$, and effective bi-interpretations are a special case \cite{HTMM2}. %
The following observation is folklore.

\begin{proposition}\label{prop:C3}
 The class of  abelian groups is not universal for effective
bi-interpretability without parameters.

\end{proposition}
Indeed, no abelian group has an automorphism group that is cyclic of order $3$, while it is easy to find a directed graph with such an automorphism group.\footnote{The proof is elementary. Let $A$ be an abelian group, and suppose that $\Aut(A)\cong\Z_3$. The map $x\mapsto-x$ is an automorphism of $A$ of order at
most $2$, so it must be the identity. Thus $2A=0$; in other words, $A$ is a vector space over the two-element field
$\mathbb{F}_2$. If the dimension of $A$ is at most $1$, then $\Aut(A)$ is trivial. Otherwise $A$ has a two-dimensional direct
summand, and $\Aut(A)$ contains a copy of $GL_2(\mathbb{F}_2)\cong S_3$ acting on this summand; in particular, $\Aut(A)$ is not
abelian. In either case we have a contradiction. A structure with automorphism group $\Z_3$ (for example the directed triangle-graph) is not bi-interpretable, effectively or even
in $L_{\omega_1\omega}$, with any abelian group without parameters. Hence the class of abelian groups is not universal for effective
bi-interpretability without parameters.  The result does not survive naming constants in the group:
the stabiliser of the element $3$ in $\Aut(\Z_9)\cong(\Z_9)^\times$ is $\{1,4,7\}\cong \Z_3$, so $(\Z_9;3)$ has automorphism
group $\Z_3$.}
 Some classical universality results do name finitely many constants, and many weaker notions of coding do not preserve automorphism groups at all.
We will return to effective bi-interpretability later. As a consequence of our results, there is a structure not effectively bi-interpretable with any
abelian group with finitely many named constants, but, in contrast with Proposition~\ref{prop:C3}, this fact is certainly non-elementary.

We now turn to weaker notions of coding. Such codings do not have to preserve automorphism groups, and they may use
parameters. All definitions are recalled in Section~\ref{sec:prelim}. Throughout the paper, \emph{rank} always means the
torsion-free rank.

\begin{theoremA}
Every computably categorical abelian group is relatively $\Delta^0_\alpha$-categorical for some computable ordinal $\alpha$.
\end{theoremA}

\begin{theoremB}
Every computable abelian group of finite computable dimension is relatively $\Delta^0_\alpha$-categorical for
some computable ordinal $\alpha$. More generally, if $G$ is a computable abelian group and $\bar c$ is a finite
tuple of $G$ such that the structure $(G,\bar c)$ has finite computable dimension, then $G$ and $(G,\bar c)$ are relatively
$\Delta^0_\alpha$-categorical for some computable ordinal $\alpha$.
\end{theoremB}

We emphasise that in both theorems the ordinal depends on the group; we do not claim any uniform bound (see
Question~\ref{q:uniform}). Of course, Theorem~A is the special case of Theorem~B in which the computable dimension
is~$1$. The first step in the proof of both theorems is a reduction to groups of finite rank. Indeed, a computable abelian group
of infinite rank has computable dimension $\omega$, regardless of whether it is torsion-free or not, and with or without
named constants (Theorem~\ref{thm:infrank}). This is a theorem of Goncharov \cite{Gon80}, whose proof covers mixed groups.
In Appendix~\ref{app:infrank} we recall his argument, and we also give a second proof that uses the metatheorem of
Harrison-Trainor, Melnikov and Montalb\'an \cite{HTM}: its Condition~G was verified for arbitrary abelian groups of
infinite rank by Melnikov \cite{Mel}, and we verify its Condition~B here.

It is natural to ask whether a result such as Theorem~A could hold for arbitrary structures. It does not. Downey,
Kach, Lempp, Lewis-Pye, Montalb\'an and Turetsky \cite{DKLLMT} constructed, for each computable $\alpha$, a \cc\ structure
that is not relatively $\Delta^0_\alpha$-categorical. Moreover, there exist computably categorical structures that are
\emph{not} relatively $\Delta^0_\alpha$-categorical for any computable $\alpha$: Turetsky built a single \cc\ structure
whose Scott rank is not a computable ordinal \cite[Theorem~2]{Tur}, which implies this by \cite[Proposition~1]{Tur}. He
also built a structure of computable dimension $2$ with no hyperarithmetical isomorphism between its two computable
copies \cite[Corollary~3]{Tur}. Combining these results with Theorem~B, we obtain:

\begin{theoremC}
Let $\mathcal S$ be Turetsky's computably categorical structure of non-computable Scott rank \cite[Theorem~2]{Tur}.
There is no map $\Phi$, defined
on a class of computable structures containing $\mathcal S$, such that
\begin{enumerate}[label=\textup{(\roman*)}]
\item each $\Phi(\mathcal A)$ is a computable abelian group, possibly with finitely many named constants;
\item $\Phi(\mathcal A)$ is computably categorical whenever $\mathcal A$ is; and
\item if $\Phi(\mathcal A)$ is relatively $\Delta^0_\alpha$-categorical for some computable ordinal $\alpha$, then $\mathcal A$
is relatively $\Delta^0_\beta$-categorical for some computable ordinal $\beta$.
\end{enumerate}
The same is true if \textup{(ii)} is replaced by: $\Phi(\mathcal A)$ has finite computable dimension whenever
$\mathcal A$ has finite computable dimension.
In particular, the class of abelian groups is not universal for any notion of effective universality whose codings preserve
computable categoricity, or computable dimension, and preserve relative $\Delta^0_\alpha$-categoricity in both directions (even
if the level $\alpha$ is allowed to change).
\end{theoremC}
\noindent Note that we do not need $\Phi$ to be effective. Also, we only use that $\Phi$ \emph{reflects} relative
hyperarithmetical categoricity; forward preservation alone would not suffice. Theorems~A, B and~C are proved in
Sections~\ref{sec:proofs} and~\ref{sec:nonuniv}.

\paragraph{Why the problem is not elementary: two pathological examples.}
One might hope that there is a simple proof which argues prime by prime and uses the well-known classification of
computably categorical abelian $p$-groups. Unfortunately, this does not work. In Section~\ref{sec:examples} we construct
relatively computably categorical groups of rank one in which the torsion part behaves rather badly. In the group $W$
the torsion is an unbounded direct sum of cyclic groups; it is not computably categorical, and it does not split off. In
the group $G_\omega$ the torsion has elements of infinite height. The reduction to primary components works only when
the components are direct summands. We treat this case in Section~\ref{sec:split}, where we obtain the bound
$\Delta^0_3$.

\paragraph{Status and Lean verification details.}
We give complete proofs of all our results, with the following exceptions, which we quote. For the reduction to finite
rank (Section~\ref{subsec:infrank}) we use Goncharov's Theorem on groups of infinite rank \cite{Gon80}; its second proof
(Appendix~\ref{app:infrank}) uses the metatheorem of \cite{HTM}, Melnikov's verification of its Condition~G \cite{Mel}, and Goncharov's Theorem on
$\Delta^0_2$-isomorphic computable copies \cite{Gon80,Gon82}. In Sections~\ref{sec:examples} and~\ref{sec:split}, and only
there, we use the Goncharov--Smith classification of \cc\ abelian $p$-groups \cite{Gon80,Smi81} and the Melnikov--Ng
theorem on torsion groups \cite{MN}. We also quote the results from Turetsky's paper \cite{Tur} collected in
Theorem~\ref{thm:tur}, the facts about bi-interpretability
mentioned above, Kulikov's Theorem on bounded pure subgroups, Rado's Lemma on subgroups of $\Z^m$, and standard
facts of hyperarithmetical theory. Section~\ref{sec:alg} uses the $p$-adic integers, but only
through the elementary facts that we recall in Section~\ref{subsec:scalar}.

A formalisation in Lean~4 \cite{Lean4}, built on Mathlib \cite{Mathlib}, accompanies the paper \cite{LEAN}. It contains
complete formal proofs of the following results; each formal statement was checked against the corresponding statement
in the paper.
\begin{itemize}[leftmargin=1.6em,itemsep=2pt]
\item Theorems~A, B and~C, and Theorem~\ref{thm:main}.
\item Lemma~\ref{lem:std}, except the uniqueness assertion at the end of~(d) (``determined up to isomorphism by its
Ulm invariants''); in the formalisation Kulikov's Theorem is proved, not quoted. Proposition~\ref{prop:bfcat}, for
arbitrary computable structures.
\item Lemma~\ref{lem:pullback}, where (c) is formalised for computable groups ($X=\emptyset$) and without its last
assertion; Lemma~\ref{lem:locglob}; Lemma~\ref{lem:scalar} together with \ref{M:rel} and the description of $M_p(G/A)$
for finite $A$, with $M_p(G)$ defined as the tensor product $\J_p\otimes_\Z G$ (see Proposition~\ref{prop:tensor});
Lemmas~\ref{lem:Mheights}--\ref{lem:onepoint}; Theorem~\ref{thm:ext}; Lemma~\ref{lem:types};
Theorem~\ref{thm:bounded-length} and Corollary~\ref{cor:bounded-length}; Proposition~\ref{prop:selfsim} and
Lemma~\ref{lem:greatest}.
\item Theorem~\ref{thm:selfquot} with Remark~\ref{rem:constSQ}, and Lemmas~\ref{lem:pull}--\ref{lem:met}.
\item Theorem~\ref{thm:finmult} and Proposition~\ref{prop:Dp}.
\item Theorem~\ref{thm:W}, Corollary~\ref{cor:Wcons} and Theorem~\ref{thm:Gomega}.
\item Theorems~\ref{thm:bounded} and~\ref{thm:split} (without the examples in parentheses), and
Remark~\ref{rem:split}.
\end{itemize}
The quoted results that these proofs need, namely Theorem~\ref{thm:infrank}, Theorem~\ref{thm:tur}(a),(b), the
Goncharov--Smith classification (in the form ``the reduced part of a computably categorical $p$-group is bounded''),
\cite[Corollary~1 to Theorem~3]{Gon80}, and the fact that a well-founded relation computable in $\emptyset^{(n)}$ has
rank below $\omega_1^{CK}$, enter the formal statements as explicit hypotheses. Apart from these hypotheses, the formal
proofs use only the three standard axioms of Lean (propositional extensionality, the axiom of choice and the soundness of
quotients). The formal statements differ from ours only in inessential ways. Computable copies have domain $\omega$, so
the formal results concern infinite groups; for finite groups our statements are trivial. The language of groups is
relational, so Lemma~\ref{lem:types} is formalised one back-and-forth level higher, which makes no difference at the
infinite levels used afterwards. Theorem~\ref{thm:bounded} and Proposition~\ref{prop:Dp}(b) are formalised with
different proofs: an effective back-and-forth argument, and a well-founded relation computable in $\emptyset^{(4)}$ in
place of the tree used here. Proposition~\ref{prop:C3}, Corollary~\ref{cor:biconst}, Remark~\ref{rem:Gomegak}, Proposition~\ref{prop:tensor}
and the results of Appendix~\ref{app:infrank} are not formalised.

\section{Preliminaries}\label{sec:prelim}

\subsection{Conventions}\label{subsec:conv}
We assume that the reader is familiar with the basic
notions of abelian group theory; the standard references are Fuchs \cite{Fuchs} and Kaplansky \cite{Kap}. However, the
algebra that we need goes somewhat beyond what is commonly used in computable structure theory, so we review the
relevant notions in some detail. All of these facts and notions can be found in \cite{Fuchs,Kap}.

\paragraph{Notation and basic notions.}
All groups in this paper are countable, additive and abelian.
Let $G$ be a group. For a fixed integer $n>0$, we write $G[n]=\{x:nx=0\}$, where $nx$ is the $n^{th}$ ``additive exponent'' of $x$.
Fix a prime $p$.
\begin{itemize}[leftmargin=1.6em,itemsep=2pt]
\item \emph{Rings and standard groups.} $\Z_n$ is the cyclic group of order $n$; we also regard it as the ring of
residues modulo $n$. The field with $p$ elements is denoted by $\Fp$. Of course, $\Fp$ is the ring $\Z_p$, and we
identify the two; we write $\Fp$ when we use it as a field of scalars, for instance when we view a socle as a vector
space (see below). The ring of $p$-adic integers is denoted by $\J_p$
(Section~\ref{subsec:scalar}); it should not be confused with the cyclic group $\Z_p$. We write $\Z[1/p]$ for the ring of
rationals whose denominator is a power of $p$, and $\Z_{(p)}$ for the ring of rationals whose denominator is coprime to
$p$, that is, for the localisation of $\Z$ at $p$. The \emph{Pr\"ufer} (or \emph{quasi-cyclic}) \emph{$p$-group}
$\Zp=\Z[1/p]/\Z$ is generated by the elements $x_n=p^{-n}+\Z$, $n\ge1$, which satisfy $px_1=0$ and $px_{n+1}=x_n$. It is the
union of the chain of cyclic groups $\gen{x_n}\cong\Z_{p^n}$, and $\Q/\Z=\bigoplus_p\Zp$.
\item \emph{Torsion.} An element is \emph{torsion} if its order is finite. Torsion elements form a subgroup of a group $G$; we write $T(G)$ for the torsion subgroup of $G$. A \emph{$p$-group} is a group in which the
order of every element is a power of $p$. The $p$-primary component $T_p(G)$ consists of all elements of $G$ whose order
is a power of $p$; it is the maximal $p$-subgroup of $G$. Every torsion group splits into the direct sum of its primary
components, so $T(G)=\bigoplus_pT_p(G)$. For a torsion element $x$ we write $x_p$ for its component in $T_p(G)$; note
that $x_p$ is an integer multiple of $x$. The \emph{socle} of a $p$-group $T$ is the subgroup $T[p]$. It can be viewed as
a vector space over $\Fp$, and every non-zero subgroup of $T$ intersects it non-trivially. A group $G$ is \emph{bounded}
if $nG=0$ for some $n\ge1$.
\item \emph{Independence.} A tuple $\bar b$ is (linearly, or Pr\"ufer) \emph{independent} if $\sum_in_ib_i=0$ with
$n_i\in\Z$ implies that $n_i=0$ for all $i$. A maximal independent set is called a \emph{rational basis} of $G$; it is
also called a \emph{Pr\"ufer basis}. All rational bases of $G$ have the same cardinality, the (torsion-free)
\emph{rank} of $G$. Given a rational basis, every element of $G$ has well-defined rational coordinates
(Section~\ref{subsec:pair}). We will often be dealing with the special case when the rank of the group is finite. Note that if a tuple
$\bar b=(b_1,\dots,b_r)$ is a (finite) rational basis of $G$ then $G/\gen{\bar b}$ is a torsion group.
In this case $r$ is the rank of $G$, and $F=\gen{\bar b}\cong\Z^r$, the free abelian group of rank $r$.
\item \emph{Divisible and reduced groups.} A group $G$ is \emph{divisible} if $nG=G$ for all $n\ge1$. The basic examples
are $\Q$ and $\Zp$; in fact, every divisible group splits into a direct sum of copies of $\Q$ and of Pr\"ufer groups. A
$p$-group $T$ is divisible as soon as $pT=T$. A divisible subgroup always detaches as a direct summand. A group is
\emph{reduced} if it has no divisible subgroups other than $0$; for example, $\Z$, all finite groups, and all direct sums
of cyclic groups are reduced. Every $p$-group $T$ has a largest divisible subgroup $D$, and $T=D\oplus R$ for some reduced
$R\cong T/D$. Here $D$ is a direct sum of copies of $\Zp$. While $D$ is uniquely defined as a
subset of $T$, the complement $R$ is unique only up to isomorphism.
We write $D_p=D_p(G)$ for the largest divisible subgroup of $T_p = T_p(G)$. The
factor-group $T_p/D_p$ is called the \emph{reduced primary part} of $G$ at $p$.
\item \emph{Purity.} A subgroup $A\le G$ is \emph{pure} (or \emph{serving}) if $A\cap nG=nA$ for all $n\ge1$; that is,
if an element of $A$ is divisible by $n$ in $G$, then it is divisible by $n$ already in $A$. Direct summands are pure,
$T(G)$ is pure in $G$, and a pure subgroup of a pure subgroup is pure. For a subgroup of a $p$-group, and for a
submodule of a module over $\Z_{(p)}$ or over $\J_p$, it is sufficient to consider $n=p^k$.
\end{itemize}

\paragraph{Heights and Ulm invariants.}
Fix a prime $p$. In a $p$-group, an important property of an element is its $p$-height $h(x) = h_{p}(x)$.
For a finite $n$, $h(x)\ge n$ says that $p^n$ divides $x$, and
$h(x)\ge\omega$ says that every power of $p$ divides $x$.

We shall need the transfinite version
of this notion (and indeed, we shall further extend it to arbitrary groups and, later, to $\J_p$-modules).
We need the transfinite levels because an element of height
$\ge\omega$ does not have to be $p$ times an element of height $\ge\omega$. For example, in the $p$-group
\[\gen{x,y_1,y_2,\dots\mid px=0,\ p^iy_i=x\ (i\ge1)}\] the element $x$ is divisible by every $p^i$, but the group is reduced
and $h(x)=\omega$.
The transfinite version is defined similarly to how one defines transfinite rank for nodes in a tree.
We give details below. Note also that the definitions below do not actually require the group to be a $p$-group, and in fact, they also work for $\J_p$-modules.

For a group (or a $\J_p$-module) $G$
put $p^0G=G$, $p^{\xi+1}G=p(p^\xi G)$, $p^\lambda G=\bigcap_{\xi<\lambda}p^\xi G$ for limit $\lambda$, and
$p^\infty G=\bigcap_\xi p^\xi G$. The (transfinite) \emph{height} $h(x)=h^G_p(x)$ is the ordinal $\xi$ with
$x\in p^\xi G\setminus p^{\xi+1}G$; if there is no such $\xi$, that is, if $x\in p^\infty G$, then we set $h(x)=\infty$. We
agree that $\infty>\xi$ for every ordinal $\xi$. Clearly, $h(x+y)\ge\min(h(x),h(y))$, with equality if $h(x)\ne h(y)$, and
$h(px)>h(x)$ unless $h(x)=\infty$. We shall freely use that $p^{\alpha+\xi}G=p^\xi(p^\alpha G)$. For a $p$-group $T$, define
\[
u_\xi(T)=\dim_{\Fp}\,(p^\xi T)[p]\big/(p^{\xi+1}T)[p]\quad(\xi\text{ an ordinal}),\qquad u_\infty(T)=\dim_{\Fp}(p^\infty T)[p].
\]
The cardinals $u_\xi(T)$ are the \emph{Ulm invariants} of $T$, and $u_\infty(T)$ is the rank of its divisible part; all of
them are at most $\aleph_0$. A reduced $p$-group $R$ has \emph{length} $\le\beta$ if $p^\beta R=0$. Thus, ``$T_p/D_p$ has
length $\le\beta$'' means that $p^\beta T_p=D_p$.
Note that
the subgroup $p^\infty G$ is the largest $p$-divisible subgroup of $G$. So for a $p$-group $T$ it is
the maximal divisible subgroup, and $T$ is reduced iff $p^\infty T=0$.

Ulm's Theorem says that a countable reduced $p$-group is determined, up to isomorphism, by
its Ulm invariants (see below). We will not use Ulm's Theorem itself, but Section~\ref{sec:alg} follows the pattern of its proof; thus, we shall need the following definitions.

The Ulm invariant $u_\xi(T)$ of a (countable) $p$-group $T$ is the
largest number of elements of the socle of height $\xi$ that are linearly independent (over $\Fp$) modulo the elements of the socle of
height greater than $\xi$. In the classical terminology, the subgroups $p^{\omega\cdot\alpha}T$ are obtained by iterating
the operation ``take the subgroup $p^\omega T$ of all elements of height at least $\omega$'' $\alpha$ times (with
intersections at limit stages), and the factor-groups $p^{\omega\cdot\alpha}T/p^{\omega\cdot\alpha+\omega}T$ are the
\emph{Ulm factors} of $T$. Since $T$ is countable, each Ulm factor is a direct sum of cyclic groups, by Pr\"ufer's Theorem (a countable
$p$-group without non-zero elements of infinite height is a direct sum of cyclic groups; see \cite{Fuchs,Kap}), and
$u_{\omega\cdot\alpha+n}(T)$ is the number of cyclic summands of order $p^{n+1}$ in the $\alpha$-th Ulm factor. In
particular, if $T$ is a direct sum of cyclic $p$-groups, then $u_n(T)$ is the number of summands of order $p^{n+1}$, and
$u_\xi(T)=0$ for $\xi\ge\omega$.

We will also need the following standard facts.

\begin{lemma}\label{lem:std}
Let $G$ be an abelian group and $p$ a prime.
\begin{enumerate}[label=\textup{(\alph*)}]
\item\label{std:iso} $p^\xi G\cap T_p=p^\xi T_p$ for every $\xi$; so heights of elements of $T_p$
are the same in $T_p$ and in $G$.
\item\label{std:fq} If $A\le G$ is finite, then $p^\xi(G/A)=(p^\xi G+A)/A$ for every $\xi$
(including $\xi=\infty$). In particular, if $G$ is a reduced $p$-group, so is $G/A$.
\item\label{std:socle} A reduced $p$-group with finite socle is finite. A $p$-group with finite socle is the direct sum of a
divisible group and a finite group.
\item\label{std:kulikov} \textup{(This is usually attributed to Kulikov.)} A bounded pure subgroup is a direct summand; the same holds for bounded pure
submodules of modules over a principal ideal domain \cite[Thm.~27.5]{Fuchs}, \cite[Thm.~7]{Kap}. A bounded countable $p$-group
is a direct sum of cyclic groups and is determined up to isomorphism by its Ulm invariants.
\end{enumerate}
\end{lemma}

\noindent Parts (a)--(c) are proved in Appendix~\ref{app:std}; part (d) is quoted. Regarding (d), recall that a bounded countable $p$-group splits
into a direct sum of cyclic groups of orders $p^k$, $k\ge1$, and that its Ulm invariant $u_{k-1}$ is equal to the number of
summands of order $p^k$. Thus, the last statement of (d) says that such a group is determined by the number of its cyclic
summands of each order.

\subsection{Computability and back-and-forth relations}\label{subsec:bf}
We strongly suspect that the reader is a recursion theorist, and thus we shall keep this subsection very brief indeed.
All notions in this subsection are standard and can be found in \cite{AK}; see also the recent monographs~\cite{DM25,Mon21,Mon26}.

A \emph{computable structure} is one in which the domain is a computable set and the operations and relations are (uniformly) computable.
In particular, a group is \emph{computable} if its domain is $\omega$ and its operation is computable.

Two computable structures may be isomorphic, but not computably so. That is, even if we restrict an isomorphism class of some structure $\mathcal{A}$ to its computable members -- the \emph{computable copies} of $\mathcal{A}$ -- it may still be composed of more than one \emph{computable} isomorphism class.
A computable structure
$\mathcal A$ is \emph{computably categorical} (\cc) if any two computable copies of $\mathcal A$ are computably
isomorphic; that is, the pathology described above does not occur.
More generally, the \emph{computable dimension} of $\mathcal A$ is the number of its computable copies, up to
computable isomorphism. Famously, structures having non-trivial computable dimension $1<n<\omega$ exist \cite{Gon80b}, and indeed, already among 2-step
nilpotent groups \cite{GMR}.
 Examples of computably categorical structures include all computably presented finitely generated structures, but beyond finitely generated structures, computable categoricity appears to be a rather rare property. Indeed, it may be the case that being computably categorical becomes more of a pathology in general.

This motivates the following definition.
We say that $\mathcal A$ is \emph{relatively $\Delta^0_\alpha$-categorical} if for every copy
$\mathcal B$ of $\mathcal A$ (with domain $\omega$) there is an isomorphism $\mathcal A\to\mathcal B$ which is
$\Delta^0_\alpha$ relative to the atomic diagram $D(\mathcal B)$ of $\mathcal B$. Finally, $\mathcal A$ is \emph{relatively
hyperarithmetically categorical} if it is relatively $\Delta^0_\alpha$-categorical for some computable ordinal $\alpha$. As
usual, $X^{(\alpha)}$ denotes the $\alpha$-th jump of a set $X$.

The definition can be traced back to Ash \cite{Ash86,Ash87}, who studied stability and categoricity of computable
structures at the levels of the hyperarithmetical hierarchy. The relativised notion defined above was characterised
syntactically, in terms of Scott families, by Ash, Knight, Manasse and Slaman \cite{AKMS} and, independently, by Chisholm
\cite{Chi90}. Since then, $\Delta^0_\alpha$-categoricity and its relative version have been studied very extensively in
many classes of structures: for instance, in abelian groups \cite{Bar95,CCHM09,DM13,DM14}, Boolean algebras and linear
orders \cite{McC03}, equivalence structures \cite{CCHM06}, trees \cite{LMMS}, and algebraic fields \cite{Mil09,HKMS}. We
refer the reader to \cite{AK,DM25,Mon21,Mon26} for a detailed exposition.

\

Computable structure theory has accumulated a lot of machinery specific to the field, but we shall use only the classical back-and-forth relations, and only as a bookkeeping device.
Indeed, even this technique could be eliminated from the presentation at the cost of making some arguments slightly longer and (arguably) slightly less `clean'.
Back-and-forth relations form a family of equivalence
relations on tuples, indexed by ordinals, and their complexity is `under control'. Proposition~\ref{prop:bfcat} below
converts a bound on the level at which equivalent tuples become automorphic into a bound for relative categoricity. The
algebra will enter only much later, via Lemma~\ref{lem:types} (equivalent tuples satisfy the same linear relations and have the
same heights) and Theorem~\ref{thm:bounded-length}.

For structures $\mathcal A,\mathcal B$ in the same language and tuples $\bar a\in\mathcal A$, $\bar b\in\mathcal B$ of the
same length, we define $(\mathcal A,\bar a)\sim_\gamma(\mathcal B,\bar b)$ by recursion on the ordinal $\gamma$, as follows.
We set $(\mathcal A,\bar a)\sim_0(\mathcal B,\bar b)$ iff $\bar a$ and $\bar b$ satisfy the same atomic formulae. For
$\gamma>0$, we set $(\mathcal A,\bar a)\sim_\gamma(\mathcal B,\bar b)$ iff $(\mathcal A,\bar a)\sim_0(\mathcal B,\bar b)$ and
for every $\delta<\gamma$: for every tuple $\bar c$ in $\mathcal A$ there is $\bar d$ in $\mathcal B$ with
$(\mathcal A,\bar a\bar c)\sim_\delta(\mathcal B,\bar b\bar d)$, and for every $\bar d$ in $\mathcal B$ there is $\bar c$ in
$\mathcal A$ with the same property. It is not hard to see that these relations decrease with $\gamma$, that they are
equivalence relations, and that they are preserved by isomorphisms. For abelian groups, $\sim_0$ says that $\bar a$ and
$\bar b$ satisfy the same integer linear relations. We write $\bar a\sim_\gamma\bar a'$ for tuples of one structure.

\begin{proposition}\label{prop:bfcat}
Let $\mathcal A$ be a computable structure and $\gamma$ a computable ordinal such that any two tuples $\bar a,\bar a'$ of
$\mathcal A$ with $\bar a\sim_\gamma\bar a'$ are automorphic. Then for every copy $\mathcal B$ of $\mathcal A$ there is an
isomorphism $\mathcal A\to\mathcal B$ computable in $D(\mathcal B)^{(2\cdot\gamma+2)}$. In particular, $\mathcal A$ is relatively
hyperarithmetically categorical, at a level that depends only on $\gamma$.
\end{proposition}
\noindent The proof is given in Appendix~\ref{app:bfcat}.

\subsection{Groups of infinite rank}\label{subsec:infrank}
The following theorem of Goncharov allows us to restrict ourselves to groups of finite rank in the proofs of Theorems~A
and~B.

\begin{theorem}[Goncharov {\cite[Section~1: Proposition and Theorem~1]{Gon80}}]\label{thm:infrank}
Let $G$ be a computable abelian group of infinite rank, torsion-free or not. Then $G$ has infinitely many computable copies up
to computable isomorphism, that is, computable dimension $\omega$. The same is true of $(G,\bar c)$ for every finite tuple
$\bar c$ of $G$. In particular, a computably categorical abelian group has finite rank.
\end{theorem}

\noindent For completeness, in Appendix~\ref{app:infrank} we explain how the theorem follows from \cite{Gon80}. Since the
original paper of Goncharov is a bit old-fashioned and not particularly easy to follow, we also give there a proof that
uses the metatheorem of Harrison-Trainor, Melnikov and Montalb\'an \cite{HTM}. As a by-product, we obtain a copy with a
computable basis and a copy without one (Proposition~\ref{prop:malcev}).

\subsection{Outline of the proof of Theorems A and B}
As we have already mentioned, groups of infinite rank have computable dimension $\omega$ by Goncharov's Theorem~\ref{thm:infrank}. So suppose that $G$ has finite rank. Let $T_p$ be the $p$-primary torsion of $G$, and let
$D_p\le T_p$ be the maximal divisible subgroup of $T_p$. The proof splits into three parts.
\begin{enumerate}[label=(\arabic*)]
\item \emph{Algebra} (Section~\ref{sec:alg}). We extend the scalars to the $p$-adic integers. After that, finitely
generated submodules become nice, and we can prove an extension theorem in the style of Kaplansky and Mackey
(Theorem~\ref{thm:ext}). The enlarged module is described explicitly in terms of the pair of Section~\ref{subsec:pair}. The extension theorem has two consequences. First, if the reduced
primary parts $T_p/D_p$ all have length at most $\beta$, then tuples of $G$ that are back-and-forth equivalent at level
$\beta+\omega+1$ are automorphic (Theorem~\ref{thm:bounded-length}); this gives relative hyperarithmetical categoricity
when $\beta$ is computable. Second, if some Ulm invariant $u_\gamma(T_p)$ with $\gamma\ge\omega$ is infinite, then
$G\cong G/\gen a$ for a suitable element $a\in T_p$ whose height is an infinite ordinal (Proposition~\ref{prop:selfsim}).
\item \emph{Diagonalisation} (Section~\ref{sec:diag}). If $G\cong G/\gen a$ for such an $a$, then $G$ has infinite
computable dimension (Theorem~\ref{thm:selfquot}). The point is that the quotient maps provide, without any oracle, a c.e.\
supply of elements whose height is at least the height of $a$, and a computable certificate that an element has smaller
height than $a$. These replace the
non-effective information about heights that a direct construction would need.
\item \emph{Conclusion} (Section~\ref{sec:proofs}). It follows that in a group of finite computable dimension all
$u_\gamma(T_p)$, $\gamma\ge\omega$, are finite. Then $a\in D_p$ iff $a\in p^\omega T_p$ and $G/\gen a\cong G$, and, since the
computable dimension is finite, this is an arithmetical condition. Hence the reduced primary parts are uniformly
arithmetical, their lengths are bounded by a computable ordinal, and (1) applies.
\end{enumerate}

\section{Representing finite rank mixed groups}
In this section we develop the algebraic tools used in the proofs. We begin with a version of the classical pullback construction adapted to groups with a named rational basis, and explain how it will be used in the effective arguments.

\subsection{The pair \texorpdfstring{$(P,\chi)$}{(P, chi)}}\label{subsec:pair}
Unfortunately, an abelian group does not necessarily split into the direct sum of its torsion subgroup and a torsion-free
group. A \emph{mixed group} of finite rank is an extension of a torsion group by a subgroup of $\Q^r$, and in general this
extension does not split. This is rather inconvenient for computable constructions. For instance, a finitely generated
subgroup that contains an element of infinite order is infinite, so $G$ is not a union of finite groups, and we cannot
build $G$ by finite extensions as one does for $p$-groups. On the other hand, we cannot exploit the relatively well-developed machinery of computable torsion-free groups either,
since much of it rests on the assumption that every finitely generated subgroup is free abelian, or that a construction is performed inside a copy of a fixed $\mathbb{Q}$-vector space of suitable dimension.
Luckily, the case of infinite rank mixed groups (whether they split or not) can be disposed of at a relatively low cost, so we will need to worry only about the \emph{finite rank} mixed groups.
For such groups, clever techniques have been accumulated over the years, and we shall exploit them very heavily in this paper; credit will be given where it is due.

\

The idea is to name a (finite) basis $\bar{b}$ of $G$ and consider the free abelian group $F = \langle \bar{b} \rangle \le G$.
Since $\bar{b}$ is maximal independent, the factor-group $P=G/F$ is then a torsion group. As we shall argue formally in Lemma~\ref{lem:pullback}, everything that is lost when we pass to the factor is recorded by a single homomorphism $\chi$ from $P$ to
$(\Q/\Z)^r$, and we will see that $G$ can be recovered from the pair $(P,\chi)$ as a ``pullback''. Intuitively, the generators of the copies of $\Z$ correspond to the fixed basic elements of $G$, and thus the homomorphism $\chi$ records how the torsion elements are ``attached'' to them via divisibility relations. Unlike $G$ itself, the pair $(P,\chi)$ splits into the direct sum of its primary parts (in a suitable sense). The diagonalisation in
Section~\ref{sec:diag} builds a pair using a union of finite groups, and the algebra in Section~\ref{sec:alg} handles one
prime at a time; both rely on this representation and its properties established in this section.
We remark that this approach is a version, with a named basis, of the classical
representation of mixed groups as pullbacks; cf.~Schultz \cite[Section~2]{Sch84}. We will also later establish that, in a certain sense, the presentation is in fact invariant under basis change; this will be discussed (and proved) in due course.

\

We now give formal details.
Let $G$ have finite rank $r$, fix a rational basis $\bar b = ( b_1, \ldots, b_r )$ of $G$, and let $F=\gen{\bar b}$. For every $g\in G$ there are
$n\ge1$ and $m\in\Z^r$ such that $ng=m\cdot\bar b$, where $m\cdot\bar b=\sum_im_ib_i$; put $q(g)=m/n\in\Q^r$. (Note that this includes the case when the element is torsion: simply put $m$ equal to $\bar{0}$ and $n$ to the order of the element.) It is easy to
see that $q\colon G\to\Q^r$ is a well-defined homomorphism with kernel $T(G)$, and that $q(b_i)=e_i$. Let
\[
P=G/F,\qquad \chi\colon P\to(\Q/\Z)^r,\quad \chi(g+F)=q(g)+\Z^r .
\]
Note that $P$ is a torsion group. We call $(P,\chi)$ the \emph{pair} of $(G,\bar b)$, where we call $\chi$ the character of the pair. (The analogy with characters in duality theory is apparent here. Also, note that for a torsion abelian group $T$, its Pontryagin dual is composed of the rational-valued characters $\rho : T \to \mathbb{Q}/\Z$, and this provides further justification for the term.) More generally, a \emph{pair} is a
countable torsion group $P$ together with a character (a homomorphism) $\chi\colon P\to(\Q/\Z)^r$, and an isomorphism of pairs is a
group isomorphism that commutes with the characters. The \emph{pullback} of a pair is the group
$\{(x,v)\in P\times\Q^r:\chi(x)=v+\Z^r\}$ with the rational basis $((0,e_i))_{i\le r}$; note we include every $v$ such that $\chi(x)=v+\Z^r$, not just one. The pullback is the kernel of the homomorphism $P\times\Q^r\to\Q^r/\Z^r$ given by $(x,v)\mapsto\chi(x)-(v+\Z^r)$.

\begin{lemma}\label{lem:pullback}
\begin{enumerate}[label=\textup{(\alph*)}]
\item The map $g\mapsto(g+F,q(g))$ is an isomorphism of $G$ onto the ``pullback'' of its pair. It sends $b_i$ to $(0,e_i)$ and $T(G)$
onto $\ker\chi\times\{0\}$. In particular $T_p(G)\cong\ker\chi\cap P_p$, where $P_p$ is the $p$-component of $P$; every
$z\in\ker\chi$ has a unique \emph{torsion lift} $\tl z\in T(G)$ with $\tl z+F=z$.
\item If $(P',\chi')$ is a pair with pullback $G'$, then every isomorphism of pairs $f\colon(P,\chi)\to(P',\chi')$ lifts to the
isomorphism $(x,v)\mapsto(f(x),v)$ of the pullbacks, which respects the bases; and every isomorphism $G\to G'$ that respects
the bases arises in this way from a unique $f$.
\item If $G$ is computable in $X$, then $F$ is decidable in $X$ and the pair $(P,\chi)$ is $X$-computable. The pullback of an
$X$-computable pair is an $X$-computable group, and the lift in \textup{(b)} is computable from $f$.
\end{enumerate}
\end{lemma}
\begin{proof}
(a) We check that the map is injective. If $g\in F$ and $q(g)=0$, then $g\in F\cap T(G)=0$. To see that it is onto, let
$(x,v)$ be an element of the pullback and pick $g_0\in x$. Then $v-q(g_0)=m\in\Z^r$, and $g_0+m\cdot\bar b$ is a pre-image
of $(x,v)$. The remaining claims of (a) are clear. Part (b) follows from (a). For (c), to decide whether $g\in F$ we
search for $n\ge1$ and $m$ with $ng=m\cdot\bar b$; such $n$ and $m$ exist and will eventually be found. Then $g\in F$ iff
$n\mid m$ and $g=(m/n)\cdot\bar b$. The remaining claims of (c) are now routine.
\end{proof}

\paragraph{One prime at a time.}
Let $(P,\chi)$ be a pair. Recall that the torsion group $P$ splits into the direct sum of its $p$-components $P_p$; we
write $x\mapsto x_p$ for the projection of $P$ onto $P_p$. If $p^kx=0$, then the vectors in the coset $\chi(x)$ have
denominators dividing $p^k$. Thus, the restriction $\chi_p=\chi|_{P_p}$ takes its values in $(\Z[1/p]/\Z)^r$, which is
the $p$-component of $(\Q/\Z)^r$. We call $(P_p,\chi_p)$ the \emph{$p$-primary pair}. Since homomorphisms respect
$p$-components, an isomorphism of pairs $f\colon(P,\chi)\to(P',\chi')$ is the same as a family of isomorphisms
$f_p\colon(P_p,\chi_p)\to(P'_p,\chi'_p)$ of the primary pairs, one for each prime; we have $f=\bigoplus_pf_p$. This is
exactly why pairs are convenient for local arguments: the group $G$ is, in general, not a direct sum of anything, but
its pair is the direct sum of its primary pairs.

\paragraph{Localisation.}
We will also need the localisation of $G$ at a prime $p$. Recall that $\Z_{(p)}$ denotes the subgroup of $\mathbb{Q}$ that contains exactly the
fractions whose denominators are coprime to $p$.
An abelian group $G$ is a $\Z_{(p)}$-module precisely when it is uniquely divisible by every integer coprime to $p$, and thus,
$r \cdot g$ is well-defined for every $g \in G$ and $r \in \Z_{(p)}$.
For example, every $p$-group is a
$\Z_{(p)}$-module, and so is $\Q^r$.
It is well known that every abelian group is contained in its divisible hull. Following the general pattern in commutative algebra, we can generalise this construction as follows.

The \emph{localisation} $G_{(p)}$ of $G$ at $p$ is the group of fractions $x/s$, where
$x\in G$ and $s$ is an integer coprime to $p$. Two fractions $x/s$ and $x'/s'$ are equal iff $t(s'x-sx')=0$ for some
integer $t$ coprime to $p$, and fractions are added in the usual way. (The reader familiar with tensor products will
recognise $\Z_{(p)}\otimes G$.
If the reader is not familiar with this concept, they may treat $\otimes$ as a fancy way of denoting the most general `formal' scalar multiplication that obeys the usual properties expected from scalar multiplication, and only those.) The localisation is a
$\Z_{(p)}$-module, and it comes with the homomorphism $x\mapsto x/1$ from $G$. We will use only the following two
properties.
\begin{enumerate}[label=\textup{(L\arabic*)}]
\item\label{L:gen} Every element of $G_{(p)}$ is of the form $s^{-1}(x/1)$ for some $x\in G$ and some $s$ coprime to $p$.
\item\label{L:ker} $x/1=0$ iff $x$ is a torsion element whose order is coprime to $p$.
\end{enumerate}
In other words, localising at $p$ makes the integers coprime to $p$ invertible and kills exactly the torsion at the other
primes.\footnote{The torsion at the other primes has to vanish once the integers coprime to $p$ are invertible: if $sx=0$
with $s$ coprime to $p$, then $x/1=s^{-1}(sx/1)=0$.} For example, $(\Z\oplus\Z_3\oplus\Z_{25})_{(5)}\cong\Z_{(5)}\oplus\Z_{25}$.

Note that the two properties determine
the localisation. Indeed, suppose $N$ is a $\Z_{(p)}$-module and $\mu\colon G\to N$ is a homomorphism such that every
element of $N$ is of the form $s^{-1}\mu(x)$, and $\ker\mu$ is the set of torsion elements of order coprime to $p$. Then
$x/s\mapsto s^{-1}\mu(x)$ is an isomorphism of $G_{(p)}$ onto $N$. It is additive; it is well-defined and injective
because each of $x/s=x'/s'$ and $s^{-1}\mu(x)={s'}^{-1}\mu(x')$ means that $s'x-sx'$ is a torsion element of order coprime
to $p$; and it is onto by our assumption.

For a group of finite rank with a rational basis, this gives a concrete model of $G_{(p)}$ in terms of the $p$-primary
pair. For $x\in P$ the value $\chi(x)$ is a coset of $\Z^r$ in $\Q^r$, and we write $\chi(x)+\Z_{(p)}^r$ for the coset of
$\Z_{(p)}^r$ that contains it. Recall that $x_p$ denotes the $p$-primary component of $x\in P=G/F$; in particular, $(g+F)_p$ is the $p$-primary component of the coset $g+F$. We claim that
\[
G_{(p)}\ \cong\ \bigl\{(x,v)\in P_p\times\Q^r:\ v\in\chi(x)+\Z_{(p)}^r\bigr\},\qquad
g/1\ \mapsto\ \bigl((g+F)_p,\ q(g)\bigr). \tag{L3}\label{eq:L3}
\]
The point of \eqref{eq:L3} is that localisation has a simple
description in the pullback: replace $P$ by its $p$-primary
summand $P_p$, and allow coefficients from $\Z_{(p)}$ rather
than $\Z$ in the span of the named basis. The rational
coordinates themselves are unchanged.\footnote{To see why \eqref{eq:L3} holds, let $N$ be the set on the right-hand side, and let $\mu(g)=((g+F)_p,q(g))$. First, $N$ is a subgroup of
$P_p\times\Q^r$, and it is closed under division by integers $s$ coprime to $p$: if $(sx_1,sv_1)\in N$, then
$sv_1\in s\chi(x_1)+\Z_{(p)}^r$ and, thus, $v_1\in\chi(x_1)+\Z_{(p)}^r$. So $N$ is a $\Z_{(p)}$-module. Second, $\mu$ maps
$G$ into $N$. Indeed, for $g\in G$ write $g+F=y+y'$, where $y=(g+F)_p$ and the order $n'$ of $y'$ is coprime to $p$. The
vectors in $\chi(y')$ have denominators dividing $n'$, so they lie in $\Z_{(p)}^r$, and
$q(g)\in\chi(g+F)=\chi(y)+\chi(y')\subseteq\chi(y)+\Z_{(p)}^r$. Clearly, $\mu$ is a homomorphism. Third, we calculate its
kernel. We have $\mu(g)=0$ iff $q(g)=0$, that is, $g$ is torsion, and $(g+F)_p=0$. For a torsion $g$ we have
$(g+F)_p=g_p+F$, which is $0$ only if $g_p=0$, because $F\cap T(G)=0$. Thus, $\ker\mu$ is the set of torsion elements of
order coprime to $p$. Finally, let $(y,v)\in N$ and choose $g_0\in G$ with $g_0+F=y$. Then $\mu(g_0)=(y,q(g_0))$ and
$v-q(g_0)\in\Q^r\cap(\Z^r+\Z_{(p)}^r)=\Z_{(p)}^r$, say $v-q(g_0)=m/s$ with $m\in\Z^r$ and $s$ coprime to $p$. It follows that
$s\cdot(y,v)=\mu(sg_0+m\cdot\bar b)$. This proves \eqref{eq:L3}.} Note that in this model the basis elements are
$b_i/1=(0,e_i)$, their $\Z_{(p)}$-span is $F_{(p)}=\{0\}\times\Z_{(p)}^r$, the first coordinate induces an isomorphism
$G_{(p)}/F_{(p)}\cong P_p$, and the second coordinate is the coordinate map of $G_{(p)}$ with respect to the basis.

\begin{lemma}\label{lem:locglob}
Let $(G,\bar b)$ and $(G',\bar b')$ be groups of rank $r$ with rational bases. Suppose that for every prime $p$ there is an
isomorphism $g_p\colon G_{(p)}\to G'_{(p)}$ of the localisations with $g_p(\bar b)=\bar b'$. Then
there is a unique isomorphism $g\colon G\to G'$ with $g(x)/1=g_p(x/1)$ for all $x\in G$ and all $p$; in particular
$g(\bar b)=\bar b'$.
\end{lemma}
\begin{proof}
We identify $G$ and $G'$ with the pullbacks of their pairs (Lemma~\ref{lem:pullback}(a)), and we use the models
\eqref{eq:L3} of their localisations. Thus, for $(x,v)\in G$ the element $(x,v)/1$ of $G_{(p)}$ is $(x_p,v)$.

Fix $p$. The isomorphism $g_p$ commutes with division by integers coprime to $p$, so it is $\Z_{(p)}$-linear. We claim
that $g_p$ preserves the second coordinates. Indeed, every $y\in G_{(p)}$ satisfies $ny=m\cdot\bar b$ for some $n\ge1$ and
$m\in\Z^r$; then the second coordinate of $y$ is $m/n$, and since $ng_p(y)=m\cdot\bar b'$, the second coordinate of
$g_p(y)$ is $m/n$ as well. Furthermore, $g_p(0,v)=(0,v)$ for every $v\in\Z_{(p)}^r$, because $(0,v)=\sum_iv_ib_i$. It
follows that the first coordinate of $g_p(x,v)$ depends only on $x$; that is, there is a map $f_p\colon P_p\to P'_p$ such
that
\[
g_p(x,v)=(f_p(x),v)\qquad\text{for all }(x,v)\in G_{(p)} .
\]
The map $f_p$ is a homomorphism, and it is bijective because $g_p^{-1}$ has the same form. We check that $f_p$ preserves
the characters. For $x\in P_p$ and $v\in\chi(x)$ the pair $(f_p(x),v)$ belongs to $G'_{(p)}$. Thus, the cosets $\chi(x)$ and
$\chi'(f_p(x))$ of $\Z^r$ lie in the same coset of $\Z_{(p)}^r$. Both consist of vectors whose denominators are powers of
$p$, and $\Z[1/p]\cap\Z_{(p)}=\Z$; hence $\chi'(f_p(x))=\chi(x)$. We conclude that $f_p$ is an isomorphism of the
$p$-primary pairs.

Now let $f=\bigoplus_pf_p$. It is an isomorphism of pairs $(P,\chi)\to(P',\chi')$; let $g$ be its lift, $g(x,v)=(f(x),v)$
(Lemma~\ref{lem:pullback}(b)). Then $g(x,v)/1=(f(x)_p,v)=(f_p(x_p),v)=g_p(x_p,v)=g_p((x,v)/1)$, as required. The uniqueness
of $g$ holds because, by \ref{L:ker}, an element $y$ of $G'$ with $y/1=0$ in $G'_{(p)}$ for every $p$ must be $0$.
\end{proof}

\subsection{More algebra: modules of finite rank over the \texorpdfstring{$p$}{p}-adic integers}\label{sec:alg}

The classification theory of mixed groups of finite rank is much smoother over a complete discrete valuation ring. The
reason is that over such a ring finitely generated submodules are \emph{nice}: every coset has an element of maximal
height (Rotman--Yen \cite{RY}; compare \cite{Rot,Meg}). Let us explain why this matters.

Recall that Ulm's Theorem for countable $p$-groups is proved by a back-and-forth argument in which a height-preserving
isomorphism between finite subgroups is extended one element at a time. To adjoin $x$ to the domain $S$, one first
replaces $x$ by an element of the coset $x+S$ of \emph{maximal} height; such an element exists because the coset is
finite. For a mixed group of finite rank the partial maps must be defined on a rational basis. So their domains are
infinite, and then a coset may contain elements of larger and larger height but no element of maximal height. The
example below shows that this does happen. It also shows that the element of maximal height is missing only because its
coordinates would have to be $p$-adic numbers that are not rational.

The idea is therefore to enlarge $G$ to a module $M$ over the ring $\J_p$ of $p$-adic integers, in which the basis
elements can be multiplied by $p$-adic integers. In $M$ the elements of a coset $x+S$ are parametrised by a compact set
of coefficient vectors, and compactness does for us what finiteness does for $p$-groups (Lemma~\ref{lem:nice}). We prove
an extension theorem for such modules (Theorem~\ref{thm:ext}), and then we descend back to $G$. The descent is possible
because an isomorphism of the enlarged modules that respects the named bases maps elements with rational coordinates to
elements with rational coordinates, and these elements form the localisation of $G$ at $p$ (Lemma~\ref{lem:scalar}(d)).

We emphasise that the module $M$ is uncountable (unless $G$ has rank $0$), and that we never use an effective
presentation of it. It serves only
to prove two purely algebraic statements about $G$, namely Theorem~\ref{thm:bounded-length} and
Proposition~\ref{prop:selfsim}. Throughout this section $p$ is a fixed prime.

\subsubsection{Scalar extension}\label{subsec:scalar}

\paragraph{The $p$-adic integers.}
We recall what we need about the ring $\J_p$. All the facts listed below are standard; for details and proofs we refer the
reader to \cite[Chapter~II, \S1]{Serre} or \cite[Chapter~1]{Robert}, where this ring is denoted by $\mathbf{Z}_p$. A $p$-adic
integer is a formal series $c=\sum_{i\ge0}c_ip^i$ with digits $0\le c_i<p$ or, equivalently, a sequence of residues
$c\bmod p^n\in\Z_{p^n}$, $n\ge1$, each of which reduces to the previous one. Addition and multiplication are defined
residue by residue. This makes $\J_p$ a commutative ring without zero divisors that contains $\Z$; its field of
fractions is $\Q_p=\J_p[1/p]$ (the $p$-adics ``proper''). We will use the following facts.
\begin{enumerate}[label=\textup{(J\arabic*)}]
\item\label{O:units} An element $c$ of $\J_p$ is a unit iff $c\not\equiv0\pmod p$; indeed, its inverses modulo $p^n$ exist
and are compatible. Hence every non-zero $c\in \J_p$ is $p^k$ times a unit for a unique $k$, the only ideals of $\J_p$ are $0$
and the $p^k\J_p$, and $\J_p$ is a principal ideal domain. In particular, the integers coprime to $p$ are units of $\J_p$, so
$\Z\subseteq\Z_{(p)}\subseteq\J_p$, and\footnote{To see that $\Q\cap\J_p=\Z_{(p)}$, write $a/b$ in lowest terms. If
$p\nmid b$, then $b$ is a unit in $\J_p$. Conversely, if $c=a/b\in\J_p$ and $p\mid b$, reducing $bc=a$ modulo $p$ gives
$p\mid a$, a contradiction.}
\[
\Q\cap\J_p=\Z_{(p)},\qquad\Z[1/p]\cap\J_p=\Z,\qquad\Q_p=\Z[1/p]+\J_p .
\]
\item\label{O:compact} $\J_p^m$ is compact in the topology in which two vectors are close if they agree modulo a high power of
$p$. A computability theorist will recognise the following picture. The ring $\J_p$ is the inverse limit of the rings
$\Z_{p^k}$, $k\ge1$, and it can be visualised as the set of infinite paths through the complete $p$-branching tree
whose $k$-th level is $\Z_{p^k}$; the immediate predecessor of a residue modulo $p^{k+1}$ is its reduction modulo $p^k$.
The topology is the usual topology on the set of paths, so $\J_p$ is homeomorphic to Cantor space.
Thus, a decreasing family of non-empty closed subsets of $\J_p^m$ has a non-empty intersection. (For a sequence of
closed sets this is K\"onig's Lemma applied to the finitely branching tree of residue vectors modulo $p^n$.) All
$\J_p$-linear maps $\J_p^k\to \J_p^m$ are continuous.
\item\label{O:noeth} Since $\J_p$ is a principal ideal domain, it is Noetherian. More precisely, exactly as for subgroups of
$\Z^m$, every submodule of $\J_p^m$ is generated by at most $m$ elements; see, e.g., \cite[Chapter~III, \S7]{Lang}. (The
proof is by induction on $m$: the projection of the submodule to the last coordinate is an ideal of $\J_p$, so it is
generated by one element, and the kernel of this projection is a submodule of $\J_p^{m-1}$.) Consequently, every submodule
of a finitely generated $\J_p$-module is finitely generated, and every submodule of $\J_p^m$ is closed, being the continuous
image of the compact space $\J_p^k$ for some $k$.
\item\label{O:pgroups} Every $p$-group $A$ is a $\J_p$-module in exactly one way: if $p^kx=0$ and $n$ is an integer with
$n\equiv c\pmod{p^k}$, then $cx=nx$. (Only the first $k$ digits of $c$ matter.) Homomorphisms between $p$-groups are
$\J_p$-linear, and subgroups are submodules. Conversely, the torsion elements of a $\J_p$-module $M$, that is, the elements
annihilated by a non-zero element of $\J_p$, are annihilated by a power of $p$. They form a submodule $T(M)$, which is a
$p$-group.
\end{enumerate}
So multiplying torsion elements by $p$-adic integers gives nothing new. What the enlargement adds are new multiples of
elements of infinite order; we will see in the example below why they are needed. Note the different roles of the two steps
$\Z\subseteq\Z_{(p)}\subseteq\J_p$. Localisation, i.e., the passage from $\Z$ to $\Z_{(p)}$, makes the integers coprime
to $p$ invertible and discards the torsion at the other primes. It is forced on us, since these integers are units of
$\J_p$. Indeed, if $s$ is an integer coprime to $p$ and $a$ is an element of a $\J_p$-module, then $a=s^{-1}(sa)$; so
multiplication by $s$ is a bijection, and $sa=0$ implies $a=0$. Completion, i.e., the passage from $\Z_{(p)}$ to $\J_p$,
supplies the limits that are missing in the following example.

\paragraph{An example illustrating the role of $\J_p$.}
Let $\alpha=\sum_{i\ge0}\alpha_ip^i$, with digits $0\le\alpha_i<p$, be a $p$-adic integer that is not a rational number,
and let $a_n=\sum_{i<n}\alpha_ip^i$ be its truncations. Thus $a_n\in\Z$ and $a_{n+1}=a_n+\alpha_np^n$. Let $G$ be the subgroup
of $\Q^2$ generated by $b_1=(1,0)$, $b_2=(0,1)$ and the elements
\[
x_n=p^{-n}(b_1+a_nb_2)\qquad(n\ge1).
\]
Then $px_{n+1}=x_n+\alpha_nb_2$. It follows that $G$ is the union of the chain of free groups $\gen{x_n,b_2}$, $n\ge1$, and
that $\bar b=(b_1,b_2)$ is a rational basis of $G$. A calculation in $\gen{x_n,b_2}$ for $n\ge N$ shows that, for integers
$u,k$,
\[
ub_1+kb_2\in p^NG\iff k\equiv ua_n\pmod{p^N}\iff k\equiv u\alpha\pmod{p^N}.
\]
Since $\alpha$ is irrational, $k-u\alpha\ne0$ unless $u=k=0$. Thus, every non-zero element of $F=\gen{\bar b}$ has finite
$p$-height. The same is then true of every non-zero element $g$ of $G$, because some multiple $p^ng$ lies in $F$ and
$h(p^ng)\ge h(g)$.

Now consider the coset $b_1+\gen{b_2}$. Its elements $b_1+a_nb_2=p^nx_n$ have height at least $n$. So the heights that occur
in this coset are unbounded, and they are all finite: the coset has no element of maximal height. The same is true in
the localisation $G_{(p)}$, where $k$ ranges over $\Z_{(p)}$. The element that ought to have maximal height is
$b_1+\alpha b_2$. It does not exist in $G$. However, if we allow the coefficient $\alpha$, then
\[
b_1+\alpha b_2=p^nx_n+(\alpha-a_n)b_2
\]
is divisible by $p^n$ for every $n$, because $\alpha-a_n\in p^n\J_p$.

\

For a group $G$ of finite rank $r$ with rational basis $\bar b$, we now define a $\J_p$-module $M=M_p(G)$ together with a
homomorphism $\iota\colon G\to M$. Informally, the elements of $M$ are sums of formal expressions of the form $j \cdot g$, where $j \in \J_p$ and $g \in G$, which obey the natural properties expected from an ``abstract scalar product'', and $\iota(g)=1\cdot g$. We shall not make this precise.
 Instead, we define $M$, $\iota$ and the coordinate map $q_M$ explicitly in terms of the pair $(P,\chi)$ of
$(G,\bar b)$. (The reader familiar with tensor products will recognise $\J_p\otimes_\Z G$; we show in
Appendix~\ref{app:tensor} that our definition agrees with the tensor product. Tensor products are not used in our
proofs.)

\paragraph{The definition of $M$.} The idea is that $M$ is obtained from $G$ by extending the scalars from $\Z$ to $\J_p$.
As in \eqref{eq:L3}, for $x\in P$ we write $\chi(x)+\J_p^r$ for the coset of $\J_p^r$ in $\Q_p^r$ that
contains the coset $\chi(x)$ of $\Z^r$. Put
\[
M=\bigl\{(x,v)\in P_p\times\Q_p^r:\ v\in\chi(x)+\J_p^r\bigr\},\qquad
\iota(g)=\bigl((g+F)_p,\ q(g)\bigr),\qquad q_M(x,v)=v . \tag{$*$}\label{eq:M}
\]
Compare this with Lemma~\ref{lem:pullback}(a) and \eqref{eq:L3}. The group $G$ is the pullback of the character $\chi$,
and $G_{(p)}$ and $M$ are pullbacks of its $p$-primary part $\chi_p$; the coefficients of the basis elements range over
$\Z$, over $\Z_{(p)}$ and over $\J_p$, respectively. Since $\Q\cap\J_p=\Z_{(p)}$, the model (or the code) \eqref{eq:L3} of $G_{(p)}$ is
the set of all $(x,v)\in M$ with $v\in\Q^r$, and $\iota$ is the map $g\mapsto g/1$ followed by the inclusion:
\[
G\ \longrightarrow\ G_{(p)}=\{(x,v)\in M:v\in\Q^r\}\ \subseteq\ M .
\]
We check that $M$ is a $\J_p$-submodule of $P_p\times\Q_p^r$. It is closed under addition because $\chi$ is a homomorphism.
Let $(x,v)\in M$ and $c\in \J_p$. Choose $k$ with $p^kx=0$ and an integer $n\equiv c\pmod{p^k}$, so that $cx=nx$, and write
$v=w+z$ with $w\in\chi(x)$ and $z\in\J_p^r$. Then $p^kw\in\Z^r$, and therefore $cv-nw=(c-n)w+cz\in\J_p^r$. Since
$nw\in\chi(nx)$, we get $(cx,cv)\in M$. We write $b_i$ also for $\iota(b_i)=(0,e_i)$.

The map $q_M$ is called the \emph{coordinate map} of $M$. It extends $q$ linearly: $q_M(c\,\iota(g))=c\,q(g)$ for
all $c\in\J_p$ and $g\in G$.

For example, for $G=\Z\oplus\Z_3\oplus\Z_{25}$ and $p=5$ we get $M=\J_5\oplus\Z_{25}$. For the group $G$ of the example
above, $M$ contains the element $(0,(1,\alpha))$, which is $b_1+\alpha b_2$. %

\begin{lemma}\label{lem:scalar}
\begin{enumerate}[label=\textup{(\alph*)}]
\item The kernel of $\iota$ is $\bigoplus_{q\ne p}T_q(G)$, and $\iota$ induces an embedding of $G_{(p)}$ into $M$. We identify
$G_{(p)}$ with its image.

\item The torsion submodule of $M$ is $T(M)=\iota(T_p(G))\cong T_p(G)$.
\item $\J_pF:=\sum_i\J_p\,b_i$ is a free $\J_p$-module with basis $\bar b$, and $M/\J_pF\cong(G/F)_p$ is a $p$-group. The coordinate map
$q_M\colon M\to\Q_p^r$ is a $\J_p$-homomorphism with kernel $T(M)$, extending $q$ on $G_{(p)}$.
\item $G_{(p)}=\{x\in M:q_M(x)\in\Q^r\}$. Consequently, if $(G',\bar b')$ is another group with a rational
basis and $\Phi\colon M_p(G)\to M_p(G')$ is a $\J_p$-isomorphism with $\Phi(\bar b)=\bar b'$, then $\Phi$ restricts to an
isomorphism $G_{(p)}\to G'_{(p)}$.
\end{enumerate}
\end{lemma}
\begin{proof}
We use the description \eqref{eq:M} and the model \eqref{eq:L3} of $G_{(p)}$.

(a) By the calculation that we did for \eqref{eq:L3}, $\iota(g)\in G_{(p)}\subseteq M$ for all $g\in G$, and $\iota$ is the
map $g\mapsto g/1$ followed by the inclusion of $G_{(p)}$ into $M$. Thus, $\iota$ induces an embedding of $G_{(p)}$. By
\ref{L:ker}, its kernel consists of the torsion elements of order coprime to $p$, that is,
$\ker\iota=\bigoplus_{q\ne p}T_q(G)$.

(b) Since $\Q_p^r$ is torsion-free and $P_p$ is a $p$-group, $(x,v)\in M$ is a torsion element iff $v=0$. Now $(x,0)\in M$
iff $\chi(x)\subseteq\J_p^r$. Since the vectors in $\chi(x)$ lie in $\Z[1/p]^r$ and $\Z[1/p]\cap\J_p=\Z$, this means that
$\chi(x)=0$. Thus $T(M)=(\ker\chi\cap P_p)\times\{0\}$. By Lemma~\ref{lem:pullback}(a) this is $\iota(T_p(G))$, and $\iota$
is injective on $T_p(G)$ by (a).

(c) Since $\iota(b_i)=(0,e_i)$, we have $\J_pF=\{0\}\times\J_p^r$, which is free on $\bar b$. The first coordinate
$(x,v)\mapsto x$ maps $M$ onto $P_p=(G/F)_p$ (given $x\in P_p$, take any $v\in\chi(x)$), and its kernel is $\J_pF$. The second
coordinate $q_M$ is $\J_p$-linear, its kernel is $T(M)$ by the proof of (b), and $q_M(\iota(g))=q(g)$ for $g\in G$. Hence
$q_M(s^{-1}\iota(g))=q(g)/s$, which is the coordinate vector of $g/s$.

(d) The equality was noted after \eqref{eq:M}. For the consequence (in which $G'$ necessarily has the same rank $r$),
observe that $q_M$ is determined by the $\J_p$-module $M$ and the basis $\bar b$. Indeed, for $y\in M$ there is $k$ with
$p^ky\in \J_pF$, by (c), say $p^ky=\sum_ic_ib_i$; then $q_M(y)=p^{-k}(c_1,\dots,c_r)$. It follows that $q_{M'}\circ\Phi=q_M$, and
therefore $\Phi$ maps $\{y:q_M(y)\in\Q^r\}$ onto $\{y':q_{M'}(y')\in\Q^r\}$.
\end{proof}

\paragraph{Generators, relations and the universal property.}
We will need three further properties of $M$. Together they say that $M$ is the $\J_p$-module generated by a copy of $G$ in
which the only relations are those that already hold in $G$. This is the precise sense in which $M$ is `$G$ with
$p$-adic coefficients'.
\begin{enumerate}[label=\textup{(M\arabic*)}]
\item\label{M:gen} $M=\iota(G)+\J_pF$. In particular $M$ is generated as a $\J_p$-module by $\iota(G)$, and it is countably
generated.
\item\label{M:rel} Let $g_1,\dots,g_m\in G$ and $c\in \J_p^m$. Then $\sum_jc_j\iota(g_j)=0$ iff $c$ lies in the $\J_p$-submodule
of $\J_p^m$ generated by the integer relations of $\bar g$, that is, by the vectors $n\in\Z^m$ with $\sum_jn_jg_j=0$.
\item\label{M:univ} For every $\J_p$-module $N$ and every homomorphism $\varphi\colon G\to N$ there is a unique $\J_p$-linear map
$\hat\varphi\colon M\to N$ with $\hat\varphi\circ\iota=\varphi$.
\end{enumerate}
\emph{Proof of \ref{M:gen}.} Let $(x,v)\in M$ and choose $g_0\in G$ with $g_0+F=x$. Then $\iota(g_0)=(x,q(g_0))$ and
$q(g_0)\in\chi(x)$. Hence $(x,v)-\iota(g_0)=(0,v-q(g_0))$ with $v-q(g_0)\in\J_p^r$, and this element lies in $\J_pF$.

\emph{Proof of \ref{M:rel}.} One direction is clear. For the other direction, let $R\le\Z^m$ be the group of integer
relations of $\bar g$. By Rado's Lemma \cite{Rado} (see also \cite[Section~15]{Fuchs}), applied to $R\le\Z^m$, there are
a basis
$\varepsilon_1,\dots,\varepsilon_m$ of $\Z^m$ and integers $d_1,\dots,d_m\ge0$ such that $R$ is generated by the vectors
$d_k\varepsilon_k$. Put $h_k=\sum_j(\varepsilon_k)_jg_j$. Then $\sum_kn_kh_k=0$ iff $d_k\mid n_k$ for all $k$ (which means
$n_k=0$ when $d_k=0$). Thus, the sum of the cyclic groups $\gen{h_k}$ is direct, and $h_k$ has order $d_k$, or infinite
order if $d_k=0$.

The vectors $\varepsilon_k$ also form a basis of the $\J_p$-module $\J_p^m$. Write $c=\sum_k\gamma_k\varepsilon_k$ with
$\gamma_k\in \J_p$, so that $\sum_jc_j\iota(g_j)=\sum_k\gamma_k\iota(h_k)$, and suppose that this element is $0$. We need to
show that $\gamma_k\in d_k\J_p$ for every $k$.

We first deal with the elements of infinite order. Applying $q_M$ we get $\sum_{d_k=0}\gamma_kq(h_k)=0$. The elements $h_k$
with $d_k=0$ form a basis of a free group, so no non-trivial integer combination of them is torsion. Hence the vectors
$q(h_k)$ with $d_k=0$ are linearly independent over $\Q$ and, therefore, also over $\Q_p$. Thus $\gamma_k=0$ whenever
$d_k=0$.

Now let $I$ be the set of $k$ with $d_k>0$. For $k\in I$ write $d_k=p^{e_k}d'_k$ with $p\nmid d'_k$, and let
$h'_k=d'_kh_k$; this is an element of $T_p(G)$ of order $p^{e_k}$. Since $d'_k$ is a unit of $\J_p$, we have
$\gamma_k\iota(h_k)=(\gamma_k/d'_k)\iota(h'_k)=\iota(n_kh'_k)$ for any integer $n_k$ that is congruent to $\gamma_k/d'_k$
modulo $p^{e_k}$, by \ref{O:pgroups}. Hence $\iota(\sum_{k\in I}n_kh'_k)=0$, and $\sum_{k\in I}n_kh'_k=0$ because $\iota$ is
injective on $T_p(G)$. Since the sum is direct, $p^{e_k}\mid n_k$ for each $k\in I$. Thus $\gamma_k\in p^{e_k}\J_p=d_k\J_p$, and
$c=\sum_{k\in I}(\gamma_k/d_k)\,d_k\varepsilon_k$ lies in the $\J_p$-span of $R$.

\emph{Proof of \ref{M:univ}.} The uniqueness follows from \ref{M:gen}. For the existence, put
$\hat\varphi(\sum_jc_j\iota(g_j))=\sum_jc_j\varphi(g_j)$. We check that this is well-defined. If
$\sum_jc_j\iota(g_j)=\sum_jc'_j\iota(g'_j)$, then by \ref{M:rel} the vector $(c,-c')$ is a $\J_p$-linear combination of integer
relations of the tuple $\bar g\bar g'$. Each of these relations is satisfied by the images of $\bar g\bar g'$ under the
homomorphism $\varphi$, and hence so is $(c,-c')$.

\smallskip
These properties have the following consequences.

\emph{Independence of the basis.} Let $\bar b^*$ be another rational basis of $G$, and define $M^*$ and $\iota^*$ from it.
By \ref{M:univ}, applied to both modules, there are $\J_p$-linear maps $M\to M^*$ and $M^*\to M$ that commute with $\iota$ and
$\iota^*$, and by the uniqueness clause they are inverse to each other. We identify $M^*$ with $M$ via this canonical
isomorphism. Thus, the module $M=M_p(G)$ with the map $\iota$ depends only on $G$, and so do the heights in $M$, the
torsion $T(M)$ and the submodule $G_{(p)}$ (which is the $\Z_{(p)}$-span of $\iota(G)$). In particular,
Lemma~\ref{lem:scalar} holds in one and the same module $M$ for every rational basis of $G$. Of course, the submodule $\J_pF$
and the coordinate map $q_M$ do depend on the basis.

\emph{Finite quotients.} Let $A\le T_p(G)$ be a finite subgroup. Then $\bar b+A$ is a rational basis of $G/A$, and
\[
M_p(G/A)=M/\iota(A),\qquad\iota_{G/A}(g+A)=\iota(g)+\iota(A).
\]
Indeed, the pair of $(G/A,\bar b+A)$ is $(P/\bar A,\bar\chi)$, where $\bar A=(A+F)/F\le\ker\chi\cap P_p$ and $\bar\chi$ is
induced by $\chi$. So $M_p(G/A)$ consists of the pairs $(x+\bar A,v)$ with $x\in P_p$ and $v\in\chi(x)+\J_p^r$, and the map
$(x,v)\mapsto(x+\bar A,v)$ sends $M$ onto it with kernel $\bar A\times\{0\}=\iota(A)$.

\emph{Heights.} The heights of elements of $G_{(p)}$ are the same in $G_{(p)}$ and in $M$. Indeed, by induction on $\xi$
we have $p^\xi M\cap G_{(p)}=p^\xi G_{(p)}$, because a $p$-th root in $M$ of an element with rational coordinates has
rational coordinates and, thus, lies in $G_{(p)}$ by Lemma~\ref{lem:scalar}(d). (We will not use this fact. It shows that
the passage to $M$ does not change the invariants of $G$ in which we are interested.)

\subsubsection{Heights, maximal representatives and relative invariants}
Let $M$ be a $\J_p$-module. Heights $h=h_M$ are defined as in Section~\ref{subsec:conv}; note that multiplication by a unit
of $\J_p$ does not change heights. Put $V_\xi=V_\xi(M)=(p^\xi M)[p]$. Homomorphisms and isomorphisms between $\J_p$-modules are
always assumed to be $\J_p$-linear.

\begin{lemma}\label{lem:Mheights}
Let $M$ be a $\J_p$-module with torsion submodule $T=T(M)$.
\begin{enumerate}[label=\textup{(\alph*)}]
\item $p^\xi M\cap T=p^\xi T$ for all $\xi$. Hence $V_\xi(M)=(p^\xi T)[p]$, $\dim V_\xi/V_{\xi+1}=u_\xi(T)$ and
$\dim(p^\infty M)[p]=u_\infty(T)$.
\item If $A\le M$ is a finite submodule, then $p^\xi(M/A)=(p^\xi M+A)/A$ for all $\xi$, including $\xi=\infty$.
\item If $p^\beta T$ is divisible, then $p^{\beta+\omega}M=p^\infty M$. So all heights in $M$ lie in $(\beta+\omega)\cup\{\infty\}$.
\end{enumerate}
\end{lemma}
\begin{proof}
Parts (a) and (b) are proved in the same way as Lemma~\ref{lem:std}\ref{std:iso},\ref{std:fq}; note that a $p$-th root of
a torsion element is torsion.

(c) Let $L=p^\beta M$. Then $T(L)=L\cap T=p^\beta T$ is divisible, so $T(L)=p^nT(L)\subseteq p^nL$ for all $n$; that is,
$T(L)\subseteq p^\omega L$. We claim that $p^\omega L$ is $p$-divisible. Let $x\in p^\omega L$, and for each $n$ choose
$y_n\in L$ with $p^ny_n=x$. Then $p(y_1-p^{n-1}y_n)=0$, so $y_1\in p^{n-1}L+T(L)\subseteq p^{n-1}L$ for every $n$. Thus
$y_1\in p^\omega L$ and $py_1=x$. This proves the claim, and (c) follows because $p^\omega L=p^{\beta+\omega}M$.
\end{proof}

The next lemma is the reason why we work over $\J_p$. In the example of Section~\ref{subsec:scalar}, with $S=\J_pb_2$ and
$x=b_1$, the coset $x+S$ now contains $b_1+\alpha b_2$, which has height $\infty$. In general, the elements of $x+S$ are
parametrised by the coefficient vectors in the compact space $\J_p^m$, and the largest height is attained for the same
reason that a continuous function on a compact space attains its maximum.

\begin{lemma}\label{lem:nice}
Let $S\le M$ be a finitely generated submodule and $x\in M$. Then the coset $x+S$ contains an element of maximal height.
\end{lemma}
\begin{proof}
Let $S=\sum_{i\le m}\J_ps_i$ and, for an ordinal $\xi$, let $C_\xi=\{c\in \J_p^m:x+\sum_ic_is_i\in p^\xi M\}$. Each non-empty
$C_\xi$ is a coset of a submodule of $\J_p^m$. Submodules of $\J_p^m$ are finitely generated, hence continuous images of some
$\J_p^k$, hence compact and closed in the compact space $\J_p^m$; see \ref{O:compact} and \ref{O:noeth}. Thus, the $C_\xi$ form
a decreasing family of closed sets. If $C_\xi\ne\emptyset$ for all $\xi$, then $x+S$ meets $p^\infty M$ and there is
nothing to prove. Otherwise, let $\lambda$ be the least ordinal with $C_\lambda=\emptyset$. By compactness, $\lambda$ is
not a limit ordinal, because $C_\lambda=\bigcap_{\xi<\lambda}C_\xi$ for limit $\lambda$; and clearly $\lambda\ne0$. So
$\lambda=\mu+1$, and any $c\in C_\mu$ gives an element of $x+S$ of height $\mu$, which is the maximum.
\end{proof}

Recall that in the proof of Ulm's Theorem, when we extend a partial isomorphism $S\to S'$ by an element of height $\xi$,
we sometimes need a \emph{new} element of the socle of height $\xi$ on the other side, one that is not yet accounted for
by $S'$. The following invariants count how many such elements are left. They are the relative Ulm invariants of
Kaplansky and Mackey \cite{KM}.

For a submodule $S\le M$ and an ordinal $\xi$ put
\begin{gather*}
S(\xi)=S\cap p^\xi M,\qquad S^*(\xi)=\{s\in S(\xi):ps\in p^{\xi+2}M\},\qquad g_\xi(S)=\dim_{\Fp}S^*(\xi)/S(\xi+1),\\
W_\xi(S)=(S+p^{\xi+1}M)\cap V_\xi,\qquad f_\xi(M,S)=\dim_{\Fp}V_\xi/W_\xi(S).
\end{gather*}
Note that $V_{\xi+1}\subseteq W_\xi(S)$ and $pS^*(\xi)\subseteq S(\xi+1)\subseteq S^*(\xi)$. The numbers $f_\xi(M,S)$ are
the \emph{relative Ulm invariants}: they count the elements of the socle of height $\xi$ that are ``not accounted for by
$S$''.

\begin{lemma}\label{lem:ugf}
For every submodule $S\le M$ and ordinal $\xi$, $u_\xi(T(M))=g_\xi(S)+f_\xi(M,S)$. If $S$ is finitely generated, then
$g_\xi(S)$ is finite. Consequently, if $\varphi\colon S\to S'$ is a height-preserving isomorphism between finitely generated
submodules of $M$ and $M'$, and $u_\xi(T(M))=u_\xi(T(M'))$, then $f_\xi(M,S)=f_\xi(M',S')$.
\end{lemma}
\begin{proof}
For $s\in S^*(\xi)$ choose $w\in p^{\xi+1}M$ with $pw=ps$, and put $\mu(s)=s-w+V_{\xi+1}\in V_\xi/V_{\xi+1}$. This is
well-defined, since $w$ is unique modulo $V_{\xi+1}$, and it is a homomorphism with kernel $S(\xi+1)$. We claim that its
image is $W_\xi(S)/V_{\xi+1}$. Clearly, $s-w\in W_\xi(S)$. Conversely, if $u=s+z\in V_\xi$ with $s\in S$ and
$z\in p^{\xi+1}M$, then $s\in S(\xi)$, $ps=p(-z)\in p^{\xi+2}M$, and $\mu(s)=u+V_{\xi+1}$. This proves the claim. Counting
dimensions in $V_{\xi+1}\le W_\xi(S)\le V_\xi$, we obtain the equation.

If $S$ is finitely generated, then so is $S^*(\xi)$. Since $S^*(\xi)/S(\xi+1)$ is killed by $p$, it is finite. Finally, a
height-preserving isomorphism maps $S(\xi)$, $S^*(\xi)$ and $S(\xi+1)$ onto the corresponding subgroups of $S'$, so
$g_\xi(S)=g_\xi(S')$ is one finite number. Subtracting it from the common value of $u_\xi$ (finite or infinite), we get
the last statement.
\end{proof}

The next lemma is the one-step extension; it is the heart of this section. The idea is as follows. Given $x$ with
$px\in S$, we replace $x$ by a representative $x_0$ of maximal height $\xi$ in its coset (Lemma~\ref{lem:nice}). We then
look for an element $y$ on the other side that has the same height, is again of maximal height in its coset, and
satisfies $py=\varphi(px_0)$. If every element $x_1$ of the coset of height $\xi$ satisfies $h(px_1)=\xi+1$, then any
$p$-th root of $\varphi(px_0)$ of height $\xi$ will do. If $h(px_1)>\xi+1$ for some such $x_1$ (we call this a `gap'), or
if $\xi=\infty$, then $y$ has to be corrected by an element of the socle of height $\xi$ that is independent of $S'$. The equality of the Ulm invariants, via Lemma~\ref{lem:ugf}, guarantees that
such an element exists.

\begin{lemma}[one-point extension]\label{lem:onepoint}
Let $M,M'$ be $\J_p$-modules with $u_\xi(T(M))=u_\xi(T(M'))$ for all ordinals $\xi$ and for $\xi=\infty$. Let
$\varphi\colon S\to S'$ be a height-preserving isomorphism between finitely generated submodules $S\le M$, $S'\le M'$, and let
$x\in M\setminus S$ with $px\in S$. Then $\varphi$ extends to a height-preserving isomorphism $S+\J_px\to S'+\J_py$ for some $y\in M'$.
\end{lemma}
\begin{proof}
By Lemma~\ref{lem:nice}, choose $x_0\in x+S$ of maximal height $\xi$. Then $S+\J_px=S+\J_px_0$, $x_0\notin S$ and $px_0\in S$.
We need to find $y\in M'$ with
\begin{equation}\label{eq:y}
py=\varphi(px_0),\qquad h(y)=\xi,\qquad h(y+s')\le\xi\ \text{ for all }s'\in S',\qquad y\notin S'.
\end{equation}

\emph{This suffices.} Define $\varphi^+(s+jx_0)=\varphi(s)+jy$ for $s\in S$ and $j\in \J_p$. We check that $\varphi^+$ is as
required. Note that $jx_0\in S$ iff $p\mid j$, and in this case $\varphi(jx_0)=(j/p)\varphi(px_0)=jy$. Thus, the map is
well-defined. It is injective because $y\notin S'$. To see that it preserves heights, first suppose that $j$ is a unit.
Then $h(s+jx_0)=h(j^{-1}s+x_0)$. For $s\in S$ we have $h(s+x_0)=\min(h(s),\xi)$: this is clear if $h(s)\ne\xi$, and if
$h(s)=\xi$ then $\xi\le h(s+x_0)\le\xi$ by the maximality of $\xi$. The same calculation applies to $\varphi(s)+y$ by
\eqref{eq:y}, and $h(\varphi(s))=h(s)$. If $p\mid j$, then the element lies in $S$. So $\varphi^+$ preserves heights.

It remains to find $y$. There are three cases.

\emph{Case $\xi=\infty$.} The solutions $y\in p^\infty M'$ of $py=\varphi(px_0)$ form a coset $y_0+V'_\infty$, where
$V'_\infty=(p^\infty M')[p]$; the coset is non-empty because $h(\varphi(px_0))=\infty$. The second and the third clauses
of \eqref{eq:y} are then automatic, so we only need to find a solution outside $S'$. Suppose, towards a contradiction,
that the whole coset lies in $S'$. Then $V'_\infty\subseteq S'$. Since $\varphi$ preserves heights, it follows that
$u_\infty(T(M'))=\dim(S'\cap V'_\infty)=\dim(S\cap V_\infty)$; this number is finite because $S$ is finitely generated.
Moreover, $y_0=\varphi(s)$ for some $s\in S$ with $h(s)=\infty$ and $ps=px_0$. Then $x_0-s\in V_\infty\setminus S$,
and therefore $u_\infty(T(M))>\dim(S\cap V_\infty)$. This contradicts our hypothesis. We conclude that some $y$ in the
coset is outside $S'$.

\emph{Case $\xi<\infty$, with a gap}; that is, some element of $x+S$ of height $\xi$ is mapped into $p^{\xi+2}M$ by
multiplication by $p$. Since $x_0$ was an arbitrary element of $x+S$ of height $\xi$, we may assume that $x_0$ itself has
this property: $px_0\in p^{\xi+2}M$. Write $px_0=pw$ with $w\in p^{\xi+1}M$, and put $t=x_0-w\in V_\xi$. We claim that $t\notin W_\xi(S)$. Indeed,
otherwise $x_0=t+w\in S+p^{\xi+1}M$, contradicting the maximality of $\xi$. Thus $f_\xi(M,S)\ge1$, and hence
$f_\xi(M',S')\ge1$ by Lemma~\ref{lem:ugf}. Pick $t'\in V'_\xi\setminus W_\xi(S')$ and $y_0\in p^{\xi+1}M'$ with
$py_0=\varphi(px_0)$; the latter is possible since $h(\varphi(px_0))\ge\xi+2$. Let $y=y_0+t'$. Then $py=\varphi(px_0)$ and
$h(y)=h(t')=\xi$. If we had $h(y+s')\ge\xi+1$ for some $s'\in S'$, then $t'=(y+s')-y_0-s'$ would lie in $S'+p^{\xi+1}M'$,
which is not the case. In particular, $y\notin S'$.

\emph{Case $\xi<\infty$, no gap}; that is, every $x_1\in x+S$ of height $\xi$ has $h(px_1)=\xi+1$. Take any
$y\in p^\xi M'$ with $py=\varphi(px_0)$. It exists because $h(\varphi(px_0))=\xi+1$, and $h(y)=\xi$ because
$h(py)=\xi+1$. Suppose that $h(y+s')\ge\xi+1$, where $s'=\varphi(s)$. Then $h(s)=h(s')=\xi$, so $x_0+s$ is an element of
$x+S$ of height $\xi$, while $h(p(x_0+s))=h(p(y+s'))\ge\xi+2$. This is a gap, contrary to the assumption of this case. As
before, $y\notin S'$ follows.
\end{proof}

We are ready to prove the main algebraic result of this section.

\begin{theorem}[extension theorem]\label{thm:ext}
Let $M,M'$ be countably generated $\J_p$-modules with $u_\xi(T(M))=u_\xi(T(M'))$ for all ordinals $\xi$ and for $\xi=\infty$. Let
$S\le M$ and $S'\le M'$ be finitely generated submodules such that $M/S$ and $M'/S'$ are torsion modules. Then every
height-preserving isomorphism $\varphi\colon S\to S'$ extends to an isomorphism $M\to M'$.
\end{theorem}
\begin{proof}
We use a back-and-forth argument over countable generating sets. Suppose we have already defined
$\varphi_k\colon S_k\to S'_k$, and we need to put a generator $m$ of $M$ into the domain. Take $n$ with $p^nm\in S_k$, and
adjoin $p^{n-1}m,p^{n-2}m,\dots,m$ one at a time using Lemma~\ref{lem:onepoint} (we skip those that are already in the
domain). Generators of $M'$ are treated symmetrically, using $\varphi_k^{-1}$. The union of the $\varphi_k$ is an
isomorphism $M\to M'$.
\end{proof}

\begin{remark}
For reduced modules of finite rank over a complete discrete valuation ring this is essentially the Rotman--Yen
classification \cite{RY}. We need the version above, which allows divisible torsion, an arbitrary finitely generated $S$ of
full rank and all ordinal heights. The completeness of $\J_p$ enters only through Lemma~\ref{lem:nice}; over the incomplete ring
$\Z_{(p)}$ cosets of finitely generated submodules need not have elements of maximal height (compare \cite{Rot}), which is why
we extend scalars.
\end{remark}

\subsubsection{Bounded length gives bounded back-and-forth rank}
For a tuple $\bar a\in G^m$ and a prime $p$ (now variable), with $M_p=M_p(G)$ and $a_i$ standing for $\iota(a_i)$, let
\[
\mathrm{Rel}_p(\bar a)=\Bigl\{c\in\J_p^m:\sum_ic_ia_i=0\Bigr\},\qquad
L^p_\xi(\bar a)=\Bigl\{c\in\J_p^m:\sum_ic_ia_i\in p^\xi M_p\Bigr\}.
\]
\noindent These sets record the $\J_p$-linear relations satisfied by $\bar a$ in $M_p$ and the heights of all $\J_p$-linear
combinations of $\bar a$. Here, as everywhere in this section, all groups ($G$, and $G'$ in the next lemma) have finite
rank, since $M_p$ was defined for such groups. Recall from Section~\ref{subsec:scalar} that the sets do not depend on the
rational basis that we use to describe $M_p$. If two tuples have the same sets $\mathrm{Rel}_p$ and $L^p_\xi$, for all
$\xi$, then they generate submodules that correspond under a height-preserving isomorphism, which is exactly the input
of Theorem~\ref{thm:ext}. The next lemma shows that the back-and-forth relations control these sets. This is the only
place where the relations $\sim_\xi$ meet the algebra.

\begin{lemma}\label{lem:types}
Let $G,G'$ be abelian groups, $\bar a\in G^m$, $\bar a'\in G'^m$, and suppose $(G,\bar a)\sim_\xi(G',\bar a')$. Then for every
prime $p$, $\mathrm{Rel}_p(\bar a)=\mathrm{Rel}_p(\bar a')$ and $L^p_\eta(\bar a)=L^p_\eta(\bar a')$ for all $\eta\le\xi$.
\end{lemma}
\begin{proof}
By \ref{M:rel}, $\mathrm{Rel}_p(\bar a)$ is the $\J_p$-span of the integer relations of $\bar a$, and these are determined
by the $\sim_0$-class of $\bar a$. For the sets $L^p_\eta$ we use induction on $\xi$. We have $L^p_0=\J_p^m$, and at limit
stages we take intersections. For the successor step, suppose $(G,\bar a)\sim_{\xi+1}(G',\bar a')$, and let
$c\in L^p_{\xi+1}(\bar a)$. Then $\sum_ic_ia_i=py$ for some $y\in p^\xi M_p$. Write $y=\sum_jw_jd_j$, where $\bar d$ is a
tuple from $G$ and $w_j\in\J_p$; this is possible by \ref{M:gen}. Then $w\in L^p_\xi(\bar d)$ and
$(c,-pw)\in\mathrm{Rel}_p(\bar a\bar d)$. Choose $\bar d'$ in $G'$ with $(G,\bar a\bar d)\sim_\xi(G',\bar a'\bar d')$. By the
inductive hypothesis, $\mathrm{Rel}_p(\bar a\bar d)=\mathrm{Rel}_p(\bar a'\bar d')$ and
$L^p_\xi(\bar a\bar d)=L^p_\xi(\bar a'\bar d')$. The latter gives $L^p_\xi(\bar d)=L^p_\xi(\bar d')$; to see this, set the
first $m$ coordinates to $0$. Hence $\sum_ic_ia'_i=p\sum_jw_jd'_j\in p^{\xi+1}M_p(G')$, i.e., $c\in L^p_{\xi+1}(\bar a')$.
The converse inclusion is symmetric.
\end{proof}

\begin{theorem}\label{thm:bounded-length}
Let $G$ be a countable abelian group of finite rank and $\beta$ an ordinal such that $p^\beta T_p(G)$ is divisible for every
prime $p$. If $\bar a,\bar a'\in G^m$ and $\bar a\sim_{\beta+\omega+1}\bar a'$, then some automorphism of $G$ maps $\bar a$ to
$\bar a'$.
\end{theorem}
\begin{proof}
Fix a rational basis $\bar b$ of $G$ and choose $\bar b'$ with $\bar a\bar b\sim_{\beta+\omega}\bar a'\bar b'$. Since
$\bar b'$ satisfies the same integer relations as $\bar b$, it is independent and, hence, a rational basis. Fix $p$, let
$M=M_p(G)$, and let $S$, $S'$ be the $\J_p$-submodules generated by $\bar a\bar b$ and by $\bar a'\bar b'$, respectively.
(Recall from Section~\ref{subsec:scalar} that $M$ does not depend on the rational basis, so Lemma~\ref{lem:scalar} is
available in $M$ both for $\bar b$ and for $\bar b'$.)

By Lemma~\ref{lem:types} the two tuples have the same relation module, so $\sum c_ix_i\mapsto\sum c_ix'_i$ is a
well-defined isomorphism $\varphi_p\colon S\to S'$. Also, the two tuples have the same sets $L^p_\eta$ for
$\eta\le\beta+\omega$. By Lemma~\ref{lem:Mheights}(c) (and Lemma~\ref{lem:scalar}(b)) these sets determine all heights in
$M$, and thus $\varphi_p$ preserves heights. Furthermore, $M/S$ and $M/S'$ are torsion by Lemma~\ref{lem:scalar}(c). By
Theorem~\ref{thm:ext} (with $M'=M$), $\varphi_p$ extends to an automorphism of $M$. By Lemma~\ref{lem:scalar}(d), applied
to $(G,\bar b)$ and $(G,\bar b')$, this automorphism restricts to an automorphism $g_p$ of $G_{(p)}$ with
$g_p(\bar a\bar b)=\bar a'\bar b'$. (For either basis, $G_{(p)}$ is the set of elements of $M$ with rational coordinates.)

We now apply Lemma~\ref{lem:locglob} to $(G,\bar b)$ and $(G,\bar b')$. It gives an automorphism $g$ of $G$ with
$g(x)/1=g_p(x/1)$ for all $p$. Then $g(a_i)$ and $a'_i$ have the same image in every $G_{(p)}$, and therefore
$g(\bar a)=\bar a'$.
\end{proof}

\begin{corollary}\label{cor:bounded-length}
Let $G$ be a computable abelian group of finite rank and $\beta$ a computable ordinal such that $p^\beta T_p(G)=D_p(G)$ for every
prime $p$. Then $G$ is relatively hyperarithmetically categorical: for every copy $B$ there is an isomorphism $G\to B$
computable in $D(B)^{(\delta)}$, where $\delta=2\cdot(\beta+\omega+1)+2$. The level depends only on $\beta$, not on the rank.
\end{corollary}
\begin{proof}
Apply Theorem~\ref{thm:bounded-length} and Proposition~\ref{prop:bfcat} with $\gamma=\beta+\omega+1$.
\end{proof}
\noindent We make no attempt to optimise the level. For instance, when all $T_p/D_p$ are bounded the level
$\Delta^0_3$ suffices (Theorem~\ref{thm:bounded}).

\subsubsection{Self-similar finite quotients}
The diagonalisation of Section~\ref{sec:diag} needs a finite cyclic subgroup $A$, generated by an element whose height
is an infinite ordinal, such that $G/A\cong G$. We will see that infinite Ulm invariants at transfinite levels provide
such a subgroup, and that finite ones exclude it. The idea is simple. Among infinitely many independent elements of the
socle of the same height, one can be discarded without changing the isomorphism type, just as $(\Z_{p^{n+1}})^{(\omega)}$ (the countably infinite direct power of $\Z_{p^{n+1}}$)
is isomorphic to its quotient by one summand. The challenge is to do this inside the mixed group while keeping finitely many
named elements fixed, and this is where we use the extension theorem.

\begin{proposition}\label{prop:selfsim}
Let $G$ be a countable abelian group of finite rank, $p$ a prime, $\alpha\ge\omega$ a limit ordinal and $n<\omega$. If
$u_{\alpha+n}(T_p)$ is infinite, then there is $a\in T_p$ of order $p^{n+1}$ and of height exactly $\alpha$ such that
$G/\gen a\cong G$. Moreover, for any given finite tuple $\bar c$ of $G$ the element $a$ can be chosen so that there is an
isomorphism $G/\gen a\to G$ sending $\bar c+\gen a$ to $\bar c$.
\end{proposition}
\begin{proof}
Let $\bar c$ be given. Enlarging it if necessary, we may assume that it contains a rational basis $\bar b$. Let
$M=M_p(G)$ and $T=T(M)=T_p$; here we identify $T_p(G)$ with $T(M)$ via $\iota$ (Lemma~\ref{lem:scalar}(b)), and we write
$c$ for $\iota(c)$ when $c\in G$. Let $B=p^\alpha M$ and $U=T(B)=p^\alpha T$ (Lemma~\ref{lem:Mheights}(a)), and let $S\le M$
be the $\J_p$-submodule generated by $\bar c$. Note that $S$ is finitely generated and $M/S$ is torsion.

\emph{Choice of $A$.} Since $u_n(U)=u_{\alpha+n}(T)$ is infinite, we can choose $s_0,s_1,\ldots\in(p^nU)[p]$ that are
linearly independent modulo $(p^{n+1}U)[p]$, and $e_i\in U$ with $p^ne_i=s_i$. Let $C=\sum_i\gen{e_i}$. Consider a
combination $x=\sum_im_ie_i$ in which some $m_i\not\equiv0\pmod{p^{n+1}}$, and let $v\le n$ be the least $p$-adic
valuation of the $m_i$. Then $p^{n-v}x=\sum_i(m_ip^{-v})s_i$, which is a non-trivial combination of the $s_i$ modulo $p$.
So $p^{n-v}x\notin p^{n+1}U$, whence $x\ne0$ and $h_U(x)=v$. It follows that $C=\bigoplus_i\gen{e_i}$, that each $e_i$ has
order $p^{n+1}$, and that $C$ is pure in $U$. Since $U$ is pure in $B$, $C$ is a bounded pure submodule of $B$, and
therefore $B=C\oplus B_1$ for some $B_1$ (Lemma~\ref{lem:std}\ref{std:kulikov}). The finitely generated module $S\cap B$
projects into $\bigoplus_{i<k}\gen{e_i}$ for some $k$. Put
\[
a=e_k,\qquad A=\gen a,\qquad B_3=\bigoplus_{i\ne k}\gen{e_i}\oplus B_1,\qquad\text{so}\quad B=A\oplus B_3,\quad S\cap B\subseteq B_3 .
\]
By purity $a\notin pU$, and thus $h(a)=\alpha$ in $T$ and in $G$. Also, $A\cap S=0$.

\emph{Ulm invariants of $M/A$.} The torsion of $M/A$ is $T/A$. We claim that $T/A$ has the same Ulm invariants as $T$. We
have $U=A\oplus U_3$, where $U_3=U\cap B_3=\bigoplus_{i\ne k}\gen{e_i}\oplus T(B_1)$. Since
$A\oplus\bigoplus_{i\ne k}\gen{e_i}\cong\bigoplus_{i\ne k}\gen{e_i}$, we get $p^\alpha(T/A)=U/A\cong U_3\cong U$
(Lemma~\ref{lem:std}\ref{std:fq}). Hence $u_\xi(T/A)=u_\xi(T)$ for all $\xi\ge\alpha$ and for $\xi=\infty$.

Now let $\xi<\alpha$; then also $\xi+1<\alpha$. Since $A\subseteq p^\alpha T$, we have $p^\xi(T/A)=p^\xi T/A$ and
$E_\xi:=V_\xi(T/A)=\{x+A:x\in p^\xi T,\ px\in A\}$. The map $\pi_\xi\colon x+A\mapsto px+pA$ is a homomorphism
$E_\xi\to A/pA$. It is onto because $a\in p^{\xi+1}T$, and its kernel is $N_\xi=(V_\xi(T)+A)/A$ (if $px=pa'$ with $a'\in A$,
then $x-a'\in V_\xi(T)$). The same holds for $\xi+1$, and $\pi_{\xi+1}$ is the restriction of $\pi_\xi$ to
$E_{\xi+1}\subseteq E_\xi$. Since $\pi_{\xi+1}$ is onto, $E_\xi=N_\xi+E_{\xi+1}$; and $N_\xi\cap E_{\xi+1}=N_{\xi+1}$. Hence
\[
E_\xi/E_{\xi+1}\cong N_\xi/N_{\xi+1}=(V_\xi(T)+A)/(V_{\xi+1}(T)+A)\cong V_\xi(T)/V_{\xi+1}(T),
\]
where the last isomorphism holds because $V_\xi(T)\cap(V_{\xi+1}(T)+A)=V_{\xi+1}(T)+A[p]=V_{\xi+1}(T)$. Thus
$u_\xi(T/A)=u_\xi(T)$ for every $\xi$, as claimed.

\emph{Heights of $S$ in $M/A$.} We claim that $h_{M/A}(f+A)=h_M(f)$ for all $f\in S$. Let $f\in S$. By
Lemma~\ref{lem:Mheights}(b), $f+A\in p^\xi(M/A)$ iff $f\in p^\xi M+A$. For $\xi\le\alpha$ this means that $f\in p^\xi M$,
since $A\subseteq p^\xi M$. Now let $\xi=\alpha+\xi'>\alpha$ (or $\xi=\infty$). Then
$p^\xi M=p^{\xi'}B=p^{\xi'}A\oplus p^{\xi'}B_3$. If $f=y+a'$ with $y\in p^{\xi'}B$ and $a'\in A$, then
$f\in S\cap B\subseteq B_3$. So the $A$-component of $y$ is $-a'$, and $f$ is the $B_3$-component of $y$, which lies in
$p^{\xi'}B_3\subseteq p^\xi M$. This proves the claim.

\emph{Conclusion.} The map $(S+A)/A\to S$, $f+A\mapsto f$, is a height-preserving isomorphism between finitely generated
submodules of $M/A$ and of $M$ with torsion quotients. By Theorem~\ref{thm:ext} it extends to an isomorphism
$\Phi\colon M/A\to M$. Now $M/A=M_p(G/A)$ and $\bar b+A$ is a rational basis of $G/A$ (Section~\ref{subsec:scalar}, finite
quotients), and $\Phi(c+A)=c$ for every entry $c$ of $\bar c$. By Lemma~\ref{lem:scalar}(d), $\Phi$ restricts to an
isomorphism $(G/A)_{(p)}\to G_{(p)}$ that respects the bases and sends $\bar c+A$ to $\bar c$. For primes $q\ne p$ the
quotient map induces an isomorphism $G_{(q)}\to(G/A)_{(q)}$ with the same properties. Indeed, the map $x\mapsto(x+A)/1$
from $G$ to $(G/A)_{(q)}$ has the two properties \ref{L:gen} and \ref{L:ker} that determine the localisation of $G$ at
$q$, because $A$ is a finite $p$-group. Finally, Lemma~\ref{lem:locglob} gives an isomorphism $G/A\to G$, and it sends
$\bar c+A$ to $\bar c$ because this holds in every localisation.
\end{proof}

We now turn to the converse: finite Ulm invariants at transfinite levels exclude quotients of this kind, apart from the
trivial ones that come from the divisible part. Recall that $D_p=D_p(G)$ denotes the maximal divisible subgroup of the
$p$-primary component $T_p=T_p(G)$ (Section~\ref{subsec:conv}); equivalently, $D_p=p^\infty T_p$.

\begin{lemma}\label{lem:greatest}
Let $G$ be an abelian group and $p$ a prime such that $u_\gamma(T_p)$ is finite for every ordinal $\gamma\ge\omega$. Then for
$a\in p^\omega T_p$:
\[
G/\gen a\cong G\quad\Longleftrightarrow\quad a\in D_p .
\]
\end{lemma}
\begin{proof}
($\Leftarrow$) Let $0\ne a\in D_p$. Then $a$ lies in a subgroup $C\cong\Zp$ of $D_p$, and $G=C\oplus G_1$ for some $G_1$,
since $C$ is divisible. Since $C/\gen a\cong C$, we get $G/\gen a\cong G$.

($\Rightarrow$) Write $T_p=D_p\oplus R$ and $a=d+r$, and suppose that $r\ne0$. We show that $G/\gen a\not\cong G$. The
$p$-component of $T(G/\gen a)$ is $T_p/\gen a$. The image of $D_p$ in it is divisible, and the quotient by this image is
$R/\gen r$, which is reduced by Lemma~\ref{lem:std}\ref{std:fq}. Thus, the reduced primary part of $G/\gen a$ at $p$ is
$R/B$, where $B=\gen r\subseteq p^\omega R$, and it is sufficient to show that $R/B\not\cong R$.

Let $\gamma$ be the largest height in $R$ of a non-zero element of $B$; then $\omega\le\gamma<\infty$. An element
$b_0\in B$ of height $\gamma$ has order $p$, for otherwise $pb_0$ would have a larger height. Thus $B[p]=\gen{b_0}$ and
$B\cap p^{\gamma+1}R=0$. By Lemma~\ref{lem:std}\ref{std:fq}, for $\xi\in\{\gamma,\gamma+1\}$ the socle of $p^\xi(R/B)$
consists of the cosets $x+B$ with $x\in p^\xi R$ and $px\in B\cap p^{\gamma+1}R=0$; so it is the image of $(p^\xi R)[p]$.
The quotient map is injective on $(p^{\gamma+1}R)[p]$, and on $(p^\gamma R)[p]$ it has kernel $\gen{b_0}$, where
$b_0\notin(p^{\gamma+1}R)[p]$. Therefore $u_\gamma(R/B)=u_\gamma(R)-1$. Since $u_\gamma(R)=u_\gamma(T_p)$ is finite, we
conclude that $R/B\not\cong R$.
\end{proof}

\section{The diagonalisation}\label{sec:diag}

\begin{theorem}\label{thm:selfquot}
Let $G$ be a computable abelian group of finite rank. Suppose that for some prime $p$ there is $a\in T_p(G)$ of height exactly
$\alpha$, for some ordinal $\alpha\ge\omega$, such that $G/\gen a\cong G$. Then $G$ has infinite computable dimension. In
particular, $G$ is not computably categorical.
\end{theorem}

The rest of this section is devoted to the proof of Theorem~\ref{thm:selfquot}. Suppose, towards a contradiction, that
$G$ has only finitely many computable copies up to computable isomorphism, and let $G_0,\dots,G_{d-1}$ be a complete list
of representatives. We build a computable copy $B$ of $G$ that is not computably isomorphic to any $G_i$. In other words,
we need to build a computable $B\cong G$ to meet the requirements
\[
\varphi_e\text{ is not an isomorphism from }G_i\text{ onto }B\qquad(i<d,\ e\in\omega).
\]
The reader who is interested only in computable categoricity may take $d=1$; then the ``cycle'' below is a single
computable surjection of $G$ onto itself with kernel $\gen a$.

\paragraph{Idea.}
It is instructive to explain the idea first in the computably categorical case, that is, for $d=1$ and $G_0=G$. At the
end we indicate what has to be added for finite computable dimension. The discussion in this paragraph is informal, and
it is not used in the proofs; the corresponding statements for the general case are
Lemmas~\ref{lem:pull}--\ref{lem:swap} below.

Recall that the prime $p$ and the ordinal $\alpha\ge\omega$ are fixed by Theorem~\ref{thm:selfquot}: the element
$a\in T_p(G)$ has height exactly $\alpha$, that is, $a\in p^\alpha T_p(G)\setminus p^{\alpha+1}T_p(G)$
(Section~\ref{subsec:conv}), and $G/\gen a\cong G$. Put
\[
A=\gen a\qquad\text{and}\qquad U=p^\alpha T_p(G).
\]
Throughout this section, we call an element of $T_p(G)$ \emph{deep} if it belongs to $U$, that is, if its height is at
least $\alpha$. We emphasise that this means more than having infinite height. An element of $T_p(G)$ that is not deep
has height strictly below $\alpha$, but if $\alpha>\omega$ then its height may still be an infinite ordinal. The
diagonalisation distinguishes elements only relative to the threshold $\alpha$; we will never need to know the exact
height of an element.

To make $B\cong G$, we will build an isomorphism of $G$ onto $B$ as a limit of finite partial maps. If we merely copied
$G$, we would have no control over $\varphi_e$. So, as usual, we wait until $\varphi_e$ has committed itself on a
suitable element of $G$, and then we try to change $B$, without changing its isomorphism type, so that this element and
its image visibly differ. Our strategy is to make $\varphi_e$ send a deep element to an element that is not deep. The
difficulty, of course, is that $U$ does not have to be c.e.\ or co-c.e. We need an effective supply of elements that are
\emph{known} to be deep and, in the other direction, a way to \emph{certify} that certain elements are not deep. The key
observation is that the assumption $G/\gen a\cong G$ provides both, without any oracle.

\smallskip
\noindent\emph{The computable self-surjection.}
Since $A$ is finite, the factor-group $G/A$ is a computable group, and it is isomorphic to $G$. By computable
categoricity, there is a computable isomorphism of $G/A$ onto $G$. Composing the quotient map $G\to G/A$ with this
isomorphism, we obtain a computable surjective homomorphism
\[
f\colon G\to G,\qquad\ker f=A .
\]
Everything below rests on the fact that
\[
f^{-1}(U)=U ;
\]
in other words, an element is deep iff its image under $f$ is deep. To see this, note that $A$ is a finite subgroup of
$U$, so $p^\alpha\bigl(T_p(G)/A\bigr)=U/A$ by Lemma~\ref{lem:std}\ref{std:fq}. Here $T_p(G)/A$ is the $p$-primary
component of $G/A$, because $A$ is a finite $p$-group. The isomorphism of $G/A$ onto $G$ maps $U/A$ onto $U$, since
isomorphisms preserve the subgroups $p^\alpha T_p$. Thus, for $x\in G$, we have $f(x)\in U$ iff $x+A\in U/A$ iff
$x\in U$. (In the general case this is Lemma~\ref{lem:pull}.) We exploit this fact in two rather different ways.

\smallskip
\noindent\emph{An effective supply of deep elements.}
Let
\[
H=\bigcup_{n\ge1}\ker f^n
\]
be the subgroup of all elements that are killed by some iterate of $f$. Since $0\in U$ and $f^{-1}(U)=U$, we have
$H\subseteq U$. For instance, if $f^3(x)=0$, then successive applications of the equality $f^{-1}(U)=U$ give
$f^2(x)\in U$, $f(x)\in U$ and, finally, $x\in U$. Thus, every element of $H$ is known to be deep, although we have not
computed its height. Moreover, $H$ is c.e., because $f$ is computable.

We claim that the socle $H[p]$ is infinite. Suppose not. Then $H=D\oplus E$, where $D$ is the divisible part of $H$ and
$E$ is finite (Lemma~\ref{lem:std}\ref{std:socle}). Note that $f(H)=H$. Indeed, $f(H)\subseteq H$ is clear; and if
$f^n(x)=0$ and $f(y)=x$, then $f^{n+1}(y)=0$, so every pre-image of an element of $H$ belongs to $H$. Furthermore,
$f(D)\subseteq D$, because the image of a divisible group is divisible. Hence $f$ induces a surjection of the finite
group $H/D$ onto itself, and this surjection must be injective. On the other hand, every element of $H/D$ is killed by
some iterate of it. This is possible only if $H/D=0$, i.e., $H$ is divisible. But $a\in\ker f\subseteq H$, so $a=px$ for
some $x\in H\subseteq U$. Then $a\in pU=p^{\alpha+1}T_p(G)$, which contradicts the fact that the height of $a$ is
exactly $\alpha$. This proves the claim.

It follows that we can effectively list as many linearly independent elements of order $p$ as we wish, all of which are
known to be deep; we never have to test their heights. These elements will be our witnesses
(Lemma~\ref{lem:witness}).

\smallskip
\noindent\emph{A certificate of non-deepness.}
The second use of $f$ is less obvious. Let $z\in T_p(G)[p]$, and let $y$ be a pre-image of $z$ under $f$. Since
$f(py)=pz=0$, we have $py\in A$. Now suppose that $z$ is deep. Then $y$ is deep as well, because $f^{-1}(U)=U$, and
consequently
\[
py\in A\cap pU=pA .
\]
The last equality follows from the choice of $a$. Indeed, $pA\subseteq pU$ because $a\in U$. Conversely, if $ka\in pU$
for an integer $k$ coprime to $p$, then $a\in pU$, since $a$ is a multiple of $ka$; this contradicts the fact that the
height of $a$ is exactly $\alpha$. Taking the contrapositive, we see that if $py\notin pA$, then $z$ is not deep. This
leads us to the map
\[
\lambda\colon T_p(G)[p]\to A/pA,\qquad\lambda(z)=py+pA,\quad\text{where }f(y)=z .
\]
The value $\lambda(z)$ does not depend on the choice of $y$: any two pre-images of $z$ differ by an element of $A$, so
their $p$-multiples differ by an element of $pA$. Clearly, $\lambda$ is a homomorphism. It is computable, because a
pre-image of $z$ can be found by search and $A$ is finite. A non-zero value $\lambda(z)$ \emph{certifies} that $z$ is
not deep. We emphasise that the certificate works in one direction only: $\lambda(z)=0$ does not imply that $z$ is deep,
and we have not obtained a decision procedure for $U$ (see Lemma~\ref{lem:cert}(a)).

\smallskip
\noindent\emph{Certified elements with many roots.}
For the diagonalisation, it is not enough to find some element with a non-zero certificate. We need such elements in
$p^hT_p(G)$ for arbitrarily large finite $h$, because a diagonalisation move has to respect the relations that are
already recorded in the finite part of the construction (see below). This is where the assumption $\alpha\ge\omega$ is
used. The trick is to start with a suitable root of $a$ and to apply $f$ to it.

Fix a finite $h$. Since the height of $a$ is at least $\omega$, there is $w$ with $p^{h+1}w=a$, and such a $w$ can be
found by search. Put $y=p^hw$ and $t_0=f(y)$. We make three observations. First, $pt_0=f(py)=f(a)=0$, so $t_0$ lies in
the socle. Second, $t_0=f(p^hw)=p^hf(w)$, so $t_0\in p^hT_p(G)$. Third, $y$ is a pre-image of $t_0$ and $py=a$, and
therefore
\[
\lambda(t_0)=a+pA\ne0 .
\]
In particular, $t_0\ne0$. Thus, we have effectively obtained an element of order $p$ whose height is at least $h$ but
strictly below $\alpha$. Since $h$ was arbitrary, we can prescribe any finite lower bound on the height. Note that we do
not compute the height of $t_0$, and that it does not have to be finite when $\alpha>\omega$. All we know, and all we
need, is that it is at least $h$ and less than $\alpha$.

We also need such elements outside any given finite set. Every $\eta\in H[p]$ is deep, so $\lambda(\eta)=0$ and
$\eta\in p^hT_p(G)$. Consequently, every element of the infinite coset
\[
t_0+H[p]
\]
has the same non-zero certificate as $t_0$ and belongs to $p^hT_p(G)$. Since $H[p]$ is infinite and c.e., we can
effectively find such an element outside any prescribed finite set (Lemma~\ref{lem:cert}(b)).

\smallskip
\noindent\emph{The diagonalisation.}
We now have the two ingredients of a diagonalisation in the style of Smith \cite{Smi81}: arbitrarily many independent
deep witnesses, and an effective supply of elements of order $p$ that are certified not to be deep, lie outside any
prescribed finite set, and belong to $p^hT_p(G)$ for any prescribed finite $h$.

We work with the pair $(P,\chi)$ of $G$ (Section~\ref{subsec:pair}) rather than with the mixed group itself, so that the
pieces of the construction are finite groups. Recall that $T_p(G)$ is identified with the subgroup $\ker\chi\cap P_p$ of
$P$ (Lemma~\ref{lem:pullback}(a)), so $\lambda$ can be applied to the elements of order $p$ of this subgroup. The pair
of $B$ is built as a union of finite groups, and at every stage the finite group built so far is identified with a
finite subgroup of $P$ by an isomorphism that respects the characters. If this identification never changed, then $B$
would merely copy $G$. Now suppose that $\varphi_e$ has sent a deep witness to an element of $B$ that lies in the finite
part built so far and is currently identified with $z\in P$. The element of $B$ cannot be changed, but we are free to
change its representative in $P$, as long as all the relations of the finite part remain true. If $\lambda(z)\ne0$, then
we simply protect the representative $z$. Otherwise, we change the identification so that the same element of $B$ is
represented by $z+t$, where $t$ is one of the certified elements found above. Since $\lambda$ is additive,
\[
\lambda(z+t)=\lambda(z)+\lambda(t)=\lambda(t)\ne0,
\]
and the new representative is certified not to be deep. In either case, as long as the representative is preserved,
$\varphi_e$ sends a deep element to an element that is not deep, and so it is not an isomorphism.

Of course, we cannot move $z$ in isolation. For instance, if the finite part contains an element $x$ with $p^mx=z$, then
$x$ has to be moved to $x+u$ for some $u$ with $p^mu=t$, and this requires that $t$ has a $p^m$-th root. This is why we
need certified elements in $p^hT_p(G)$ for large $h$. It is also why finite $h$ suffice: at every stage only finitely
many relations have to be respected, so there is no need for elements of large transfinite height that are not deep.
The swap (Lemma~\ref{lem:swap}) performs all the necessary adjustments simultaneously. It preserves the group structure
of the finite part and the character, and it fixes a given finite subgroup $S$, which contains everything that the
requirements of higher priority want to keep. For this, $z$ must lie outside $S$, and $t$ must lie outside the finite
part built so far. This is the reason why we use not a single witness but a sufficiently large tuple of independent
witnesses: if $\varphi_e$ is an isomorphism, then at least one non-zero linear combination of the witnesses must be sent
to an element whose representative lies outside $S$. The usual finite injury bookkeeping ensures that the identification
converges, so that $B\cong G$, while every $\varphi_e$ is defeated.

\smallskip
\noindent\emph{Finite computable dimension.}
In the general case we may not have a computable isomorphism of the factor-group $G/\gen a$ back onto the same copy of
$G$. However, each $G_i/\gen{a_i}$ is computably isomorphic to one of the finitely many copies $G_j$, and this gives
computable surjections $q_i\colon G_i\to G_{j(i)}$ with finite kernels. Following these maps until a copy repeats, we
find a cycle, and the composition $f_c\colon G_c\to G_c$ once around the cycle plays the role of $f$. The mechanism is
the same, but some additional work is needed. The kernel $L$ of $f_c$ is finite, but it does not have to be cyclic. It
replaces $A$, and the certificate takes its values in $L/(L\cap pU)$; the element $a_c$ still has a non-zero class in
this group, which is what the calculation with $t_0$ needs (Lemma~\ref{lem:cert}). Deep witnesses are needed in every
copy $G_i$, and not only in the copies that lie on a cycle; we obtain them by pulling the subgroup $H$ back along the
maps $q_i$ (Lemma~\ref{lem:witness}). Finally, a single construction, which works with the pair of one fixed copy $G_c$
on a cycle, diagonalises against all the copies $G_i$ at once. We now turn to the details. (Beginning with
Section~\ref{subsec:frame}, the letter $f$ is used for the isomorphism that we build, and not for the map above.)

\subsection{Quotient maps, a cycle, and witnesses of infinite height}
We begin with the maps. For each $i<d$, non-uniformly fix an element $a_i\in G_i$ that corresponds to $a$ under some
isomorphism $G\to G_i$. Since the subgroup $\gen{a_i}$ is finite, the factor-group $G_i/\gen{a_i}$ is a computable group.
It is isomorphic to $G$, and therefore it is computably isomorphic to $G_{j(i)}$ for some $j(i)<d$. Composing this
computable isomorphism with the quotient map, we obtain a \emph{computable} surjective homomorphism
\[
q_i\colon G_i\to G_{j(i)},\qquad\ker q_i=\gen{a_i}.
\]
Note that we make only finitely many non-uniform choices here. We write $U_i=p^\alpha T_p(G_i)$; these are the ``deep''
elements of $G_i$.

\begin{lemma}\label{lem:pull}
Let $g\colon G_i\to G_j$ be a composition of maps $q_{i_0},q_{i_1},\dots$ along the graph $i\mapsto j(i)$. Then $g$ is a
computable surjection with finite kernel, $\ker g\subseteq U_i$, and $g^{-1}(U_j)=U_i$.
\end{lemma}
\begin{proof}
It is sufficient to prove the lemma for $g=q_i$. Indeed, if the lemma holds for $g_1\colon G_i\to G_m$ and for
$g_2\colon G_m\to G_j$, then $\ker(g_2g_1)=g_1^{-1}(\ker g_2)$ is finite and is contained in $g_1^{-1}(U_m)=U_i$, and
$(g_2g_1)^{-1}(U_j)=g_1^{-1}(U_m)=U_i$. For the identity map there is nothing to prove.

So let $g=q_i$. Since $\gen{a_i}\subseteq U_i$, Lemma~\ref{lem:std}\ref{std:fq} gives
$p^\alpha\bigl(T_p(G_i)/\gen{a_i}\bigr)=U_i/\gen{a_i}$, and the isomorphism $G_i/\gen{a_i}\to G_{j(i)}$ maps this subgroup
onto $U_{j(i)}$. It remains to note that a pre-image of a $p$-torsion element under a map with a finite $p$-primary
kernel is $p$-torsion.
\end{proof}

The map $i\mapsto j(i)$ on the finite set $\{0,\dots,d-1\}$ has a cycle. For each $i$ follow the edges from $i$ to the
first vertex $c(i)$ that lies on a cycle, and let $g_i\colon G_i\to G_{c(i)}$ be the composition along this path (the
identity if $i$ is on a cycle). For a vertex $c$ on a cycle let $f_c\colon G_c\to G_c$ be the composition once around the
cycle, starting with $q_c$. Put
\[
H_c=\bigcup_{m\ge1}\ker f_c^m,\qquad W_i=g_i^{-1}(H_{c(i)}).
\]
The elements of $W_i$ will serve as witnesses. The next lemma says that they are deep, that they can be enumerated, and
that there are enough of them.

\begin{lemma}\label{lem:witness}
For every $i<d$, $W_i$ is a c.e.\ subgroup of $U_i=p^\alpha T_p(G_i)$ and its socle $W_i[p]$ is infinite.
\end{lemma}
\begin{proof}
We first consider a vertex $c$ on a cycle. By Lemma~\ref{lem:pull}, $\ker f_c^m\subseteq U_c$ for all $m$, so $H_c$ is a
c.e.\ subgroup of $U_c$. Since $f_c$ is onto, $f_c(H_c)=H_c$; and every element of $H_c$ is killed by a power of $f_c$. We
claim that $H_c[p]$ is infinite. Suppose not. Then $H_c=D(H_c)\oplus E$, where $D(H_c)$ is divisible and $E$ is finite
(Lemma~\ref{lem:std}\ref{std:socle}). Clearly, $f_c(D(H_c))\subseteq D(H_c)$. So $f_c$ induces a surjective, hence
bijective, endomorphism of the finite group $H_c/D(H_c)$, and this endomorphism is also locally nilpotent. This is
possible only if $H_c=D(H_c)$, i.e., $H_c$ is divisible. But $a_c\in\ker q_c\subseteq H_c$, and then
$a_c\in pH_c\subseteq pU_c=p^{\alpha+1}T_p(G_c)$, contradicting $h(a_c)=\alpha$. This proves the claim.

Now let $i$ be arbitrary, and let $g=g_i$, $c=c(i)$ and $N=\ker g$; recall that $N$ is finite. Clearly, $W_i$ is c.e., and
$W_i\subseteq U_i$ by Lemma~\ref{lem:pull}. It remains to show that $W_i[p]$ is infinite. For $z\in H_c[p]$ and any $y$ with
$g(y)=z$ we have $py\in N$, and $z\mapsto py+pN$ is a well-defined homomorphism $H_c[p]\to N/pN$. If $z$ is in its
kernel, then $py=pk$ for some $k\in N$, and $y-k\in W_i[p]$ maps to $z$. Thus, $g(W_i[p])$ has finite index in the
infinite group $H_c[p]$, and therefore $W_i[p]$ is infinite.
\end{proof}

\subsection{A computable certificate for ``height below \texorpdfstring{$\alpha$}{alpha}''}
Fix a vertex $c$ on a cycle, and write $C=G_c$, $U=U_c$, $H=H_c$, $L=\ker f_c$ and $a_C=a_c$. Thus, $L$ is a finite
subgroup of $U$, $f_c^{-1}(U)=U$, and $a_C\in L\setminus pU$. For $z\in T_p(C)[p]$ define
\[
\lambda(z)=py+(L\cap pU)\in L/(L\cap pU),\qquad\text{where }f_c(y)=z .
\]

\begin{lemma}\label{lem:cert}
\begin{enumerate}[label=\textup{(\alph*)}]
\item $\lambda$ is a well-defined computable homomorphism, and $\lambda(z)=0$ for all $z\in U[p]$. Thus $\lambda(z)\ne0$ certifies
that $z\notin p^\alpha T_p(C)$.
\item For every $h<\omega$ and every finite set $E\subseteq C$ there is $t\in T_p(C)[p]\setminus E$ with $\lambda(t)\ne0$ and
$t\in p^hT_p(C)$.
\end{enumerate}
\end{lemma}
\begin{proof}
(a) The element $y$ is unique modulo $L$, so $py$ is unique modulo $pL\subseteq L\cap pU$. Also, $py\in L$ because
$f_c(py)=pz=0$. Thus $\lambda$ is well-defined, and it is clearly a homomorphism. To compute $\lambda(z)$, we search for
$y$; the finite set $L\cap pU$ is a fixed parameter. Finally, if $z\in U$, then $y\in f_c^{-1}(U)=U$ and $py\in L\cap pU$.

(b) Since $a_C\in p^\omega T_p(C)$, we can choose $w$ with $p^{h+1}w=a_C$. Let $t_0=f_c(p^hw)$. Then $pt_0=f_c(a_C)=0$ and
$t_0\in p^hT_p(C)$. Also, $\lambda(t_0)=a_C+(L\cap pU)\ne0$ because $a_C\notin pU$. For $\eta\in H[p]$ the element $t_0+\eta$
has the same properties, since $H\subseteq U\subseteq p^hT_p(C)$ and $\lambda(\eta)=0$. Recall that $H[p]$ is infinite
(Lemma~\ref{lem:witness}). Thus, some $t_0+\eta$ lies outside $E$.
\end{proof}
\noindent We emphasise that we never test membership in $p^\alpha T_p$, and that we do not need to know $\alpha$.
Deep sources come from the c.e.\ sets $W_i[p]$, and targets of height below $\alpha$ are certified by $\lambda$.

\subsection{The frame}\label{subsec:frame}
We now describe what we build. Fix a rational basis $\bar b$ of $C$, and let $(P,\chi)$ be the pair of $(C,\bar b)$; it
is a computable pair (Lemma~\ref{lem:pullback}). Let $K=\ker\chi\cap P_p$. The torsion lift is a computable isomorphism
$K\to T_p(C)$, $z\mapsto\tl z$, and we write $\lambda(z)$ for $\lambda(\tl z)$ when $z\in K[p]$. Fix an enumeration
$x_0,x_1,\dots$ of $P$.

We build a computable pair $(P',\chi')$ with domain $\omega$ as the union of finite groups $P'_0\le P'_1\le\cdots$. To
make $(P',\chi')\cong(P,\chi)$ we also build finite subgroups $D_s\le P$ and isomorphisms $f_s\colon D_s\to P'_s$ with
$\chi'\circ f_s=\chi$; in the end, $f=\lim_sf_s$ will be an isomorphism of pairs. The group $B$ is the pullback of
$(P',\chi')$; it is a computable group. Each stage consists of at most one \emph{action} followed by one
\emph{expansion step}.
\begin{itemize}
\item An \emph{action} is given by an injective homomorphism $g\colon D_s\to P$ with $\chi\circ g=\chi$. It replaces
$D_s$ by $g(D_s)$ and $f_s$ by $f_s\circ g^{-1}$. Thus, $P'_s$ and $\chi'$ do not change; only the identification of $P'_s$
with a subgroup of $P$ changes.
\item The \emph{expansion step} adjoins the least $x_m$ that is not in the current domain $D$. That is,
$D_{s+1}=D+\gen{x_m}$, the new elements receive the least unused numbers as images, and the operation and $\chi'$ are
extended so that $f_{s+1}$ is an isomorphism with $\chi'\circ f_{s+1}=\chi$.
\end{itemize}
If we performed only expansion steps, then $B$ would merely copy $C$. It is the actions that allow us to ``move'' the
isomorphism in order to meet the requirements. The next lemma supplies the actions that we will use.

\begin{lemma}[the swap]\label{lem:swap}
Let $S\le D\le P$ be finite subgroups and $z\in(K\cap D)\setminus S$ with $pz=0$. Let $\psi\colon D/S\to\Q/\Z$ be a homomorphism
with $\psi(z+S)=1/p+\Z$, and let $p^M$ be the order of the image of its $p$-primary part $\psi_p$ (so $M\ge1$). Let $t\in K$
with $pt=0$, $t\in p^{M-1}K$ and $t\notin D$. Then there is an injective homomorphism $g\colon D\to P$ with $\chi\circ g=\chi$
which is the identity on $S$ and has $g(z)=z+t$.
\end{lemma}
\begin{proof}
Such a $\psi$ exists because $\Q/\Z$ is injective. Choose $u\in K$ with $p^{M-1}u=t$. Then $p^Mu=0$, so
$\theta(p^{-M}+\Z)=u$ defines a homomorphism from the image of $\psi_p$ to $K$. Let $\delta$ be the composition of the
quotient map $D\to D/S$, $\psi_p$ and $\theta$, and let $g=\mathrm{id}+\delta$. We check that $g$ is as required. The map
$\delta$ takes its values in $K\subseteq\ker\chi$ and vanishes on $S$, and
$\delta(z)=\theta(1/p+\Z)=p^{M-1}u=t$. To see that $g$ is injective, suppose $g(x)=0$. Then
$x=-\delta(x)\in\gen u\cap D$. The group $\gen u$ is cyclic of order $p^M$, and each of its non-zero subgroups contains
$p^{M-1}u=t\notin D$. Thus $x=0$.
\end{proof}

\paragraph{The requirements.}
Recall that we need to meet, for every $k=\langle i,e\rangle$ with $i<d$, the requirement
\[
R_k:\quad\varphi_e\text{ is not an isomorphism from }G_i\text{ onto }B .
\]
We make no assumption on how $\varphi_e$ treats a basis. The priority ordering is $R_0,R_1,\dots$. (If $k$ is not of the
form $\langle i,e\rangle$ with $i<d$, then $R_k$ is an empty requirement, which never acts.)

\paragraph{Restraints and initialisation.}
To make sure that $\lim_sf_s$ exists, and that the work done for a requirement is not destroyed by requirements of lower priority, we
proceed
as follows. Each $R_k$ has a finite \emph{restraint} $\mathrm{Res}(k)\subseteq P$, which is initially empty. The subgroup
\emph{protected from $R_k$} at stage $s$ is
\[
S(k,s)=\Bigl\langle\{x_j:j\le k,\ x_j\in D_s\}\cup\{f_s^{-1}(j):j\le k,\ j\in P'_s\}\cup\bigcup_{j<k}\mathrm{Res}(j)\Bigr\rangle\le D_s,
\]
and $R_k$ is only allowed actions $g$ that are the identity on $S(k,s)$. We \emph{initialise} $R_k$ (that is, we discard
its witnesses and its restraint, and we declare it unsatisfied) whenever some $R_j$ with $j<k$ acts or changes its
restraint, or $S(k,s)$ changes. Note that $S(k,s)\cup\mathrm{Res}(k)\subseteq S(k',s)$ for $k<k'$. Hence the actions of
$R_{k'}$ fix $S(k,s)$ and $\mathrm{Res}(k)$ pointwise.

\paragraph{The strategy for a single $R_k$, $k=\langle i,e\rangle$.}
Clearly, we need to do nothing unless $\varphi_e$ looks like an isomorphism, so we monitor the behaviour of $\varphi_e$
on finitely many deep elements of $G_i$. When $R_k$ is unsatisfied and has no witnesses, let $S=S(k,s)$ and
$N=1+\dim_{\Fp}S[p]$, and let $w_1,\dots,w_N$ be the first $N$ linearly independent elements in a fixed enumeration of
$W_i[p]$ (Lemma~\ref{lem:witness}). These are the \emph{witnesses} of $R_k$. For $0\ne\epsilon\in\Fp^N$ let
$w_\epsilon=\sum_j\epsilon_jw_j\in G_i$. Then we wait for a stage $s$ at which all $\varphi_e(w_\epsilon)$ have converged to
elements $(y_\epsilon,v_\epsilon)$ of $B$ with $y_\epsilon\in P'_s$. If such a stage never occurs (and $R_k$ is not
initialised in the meantime), then some $\varphi_e(w_\epsilon)$ is undefined; so $\varphi_e$ is not total, and we win.
Otherwise there are two cases.
\begin{enumerate}[label=(\arabic*)]
\item If the values violate $v_\epsilon=0$, $y_\epsilon\ne0$, $py_\epsilon=0$, or additivity
($y_{\epsilon+\epsilon'}=y_\epsilon+y_{\epsilon'}$ whenever defined), then $\varphi_e$ is not an isomorphism, and we win.
Declare $R_k$ satisfied (until it is next initialised).
\item Otherwise $z_\epsilon=f_s^{-1}(y_\epsilon)$ defines an injective linear map $\epsilon\mapsto z_\epsilon$ from $\Fp^N$
into $K[p]\cap D_s$ (with $z_0=0$; the instances $\epsilon'=-\epsilon$ of additivity, which are not among those tested,
follow from the others and from $py_\epsilon=0$). Its image has dimension $N>\dim S[p]$, so we can fix $\epsilon$ with
$z=z_\epsilon\notin S$. We want the element named by $y_\epsilon$ to have a certificate.
\begin{enumerate}[label=(\alph*)]
\item If $\lambda(z)\ne0$, then it already has one. Set $\mathrm{Res}(k)=\{z\}$.
\item If $\lambda(z)=0$, choose $\psi\colon D_s/S\to\Q/\Z$ with $\psi(z+S)=1/p+\Z$, let $M$ be as in Lemma~\ref{lem:swap},
and search for $t\in K[p]\setminus D_s$ with $\lambda(t)\ne0$ and for $u\in K$ with $p^{M-1}u=t$. Such $t$ and $u$ exist by
Lemma~\ref{lem:cert}(b) with $h=M-1$, and thus they will eventually be found. Act with the map $g$ of
Lemma~\ref{lem:swap} and set $\mathrm{Res}(k)=\{z+t\}$.
\end{enumerate}
In both cases declare $R_k$ satisfied (until it is next initialised).
\end{enumerate}
We will see that, as long as the restraint is respected, in case (2) the map $\varphi_e$ sends the deep element
$w_\epsilon$ to an element that is certified not to be deep, and we win again.

\paragraph{Construction.}
At stage $s$ we consider only the requirements $R_k$ with $k<s$. Only these requirements choose witnesses (by a search
that terminates, since $W_i[p]$ is an infinite c.e.\ set), and ``converged'' means converged within $s$ steps. The least
such $R_k$ that is ready to do (1) or (2) does so. Then we perform the expansion step. Thus, each stage is a finite
computation. This concludes the construction.

\subsection{Verification}
\begin{lemma}\label{lem:fin}
Every $R_k$ is initialised only finitely often, and acts only finitely often.
\end{lemma}
\begin{proof}
By induction on $k$. Let $s_0$ be a stage after which no $R_j$, $j<k$, acts or changes its restraint. Thus, every action
after $s_0$ is by some $R_{k'}$ with $k'\ge k$, and such an action is the identity on $S(k,s)$. After $s_0$ each element
$x_j$, $j\le k$, enters the domain, by an expansion step at the latest. (It may also enter earlier, as a new element of
$g(D_s)$ for an action $g$.) After $s_0$, once $x_j$ is in the domain, it is never removed, because every later action
fixes it. Similarly, every number $j\le k$ eventually enters $P'_s$ (each expansion step adds new elements, and they
receive the least unused numbers), and after $s_0$ the element $f_s^{-1}(j)$, once defined, never changes, for the same
reason. It follows that after $s_0$ the group $S(k,s)$ changes only finitely often, and $R_k$ is not initialised after its
last change. From then on $R_k$ passes through (1) or (2) at most once. In particular, $R_k$ also changes its restraint
only finitely often, which is what the induction needs.
\end{proof}

\begin{lemma}\label{lem:conv}
The limit $f=\lim_sf_s$ exists and is an isomorphism of pairs $(P,\chi)\to(P',\chi')$. Hence $B\cong C\cong G$.
\end{lemma}
\begin{proof}
An action $g$ changes $f_s(x)$ or $f_s^{-1}(y)$ only if $g$ moves $x$ or $f_s^{-1}(y)$, respectively. By the proof of
Lemma~\ref{lem:fin}, for each $j$ the values $f_s(x_j)$ and $f_s^{-1}(j)$ are defined and constant from some stage on.
Thus, $f$ is a total map on $P$. It is an injective homomorphism, because any finitely many elements are handled by a
single injective homomorphism $f_s$ at late stages. It is onto, because $f(\lim_sf_s^{-1}(j))=j$. Finally,
$\chi'\circ f=\chi$. It remains to lift $f$ using Lemma~\ref{lem:pullback}.
\end{proof}

\begin{lemma}\label{lem:met}
Every requirement $R_k$ is met.
\end{lemma}
\begin{proof}
Let $k=\langle i,e\rangle$, and suppose, towards a contradiction, that $\varphi_e\colon G_i\to B$ is an isomorphism.
Consider $R_k$ after its last initialisation. Its witnesses exist, and all $\varphi_e(w_\epsilon)$ converge. They are
elements of order $p$ of $B$ (so $v_\epsilon=0$ and $py_\epsilon=0\ne y_\epsilon$), and they are additive. Therefore $R_k$
reaches (2) at some stage $s$. (It may have to wait while requirements of higher priority take their turn, but by
Lemma~\ref{lem:fin} this happens only finitely often.) Let $\epsilon$ be the vector chosen there, and let $z^*$ be the
unique element of $\mathrm{Res}(k)$; that is, $z^*=z_\epsilon$ in case (a) and $z^*=g(z_\epsilon)=z_\epsilon+t$ in case
(b). In both cases $f_{s+1}^{-1}(y_\epsilon)=z^*$ and $\lambda(z^*)\ne0$. No later action moves $z^*$, and therefore
$f^{-1}(y_\epsilon)=z^*$.

Let $\Phi\colon C\to B$ be the lift of $f$. Then $\Phi^{-1}\varphi_e\colon G_i\to C$ is an isomorphism that sends
$w_\epsilon$ to the torsion element whose image in $P$ is $z^*$, that is, to $\tl z^*$. But
$w_\epsilon\in W_i\subseteq p^\alpha T_p(G_i)$, while $\lambda(\tl z^*)\ne0$ shows that $\tl z^*\notin p^\alpha T_p(C)$
(Lemma~\ref{lem:cert}(a)). This is a contradiction, because isomorphisms preserve $p^\alpha T_p$.
\end{proof}

\begin{proof}[Proof of Theorem~\ref{thm:selfquot}]
By Lemmas~\ref{lem:conv} and~\ref{lem:met}, $B$ is a computable copy of $G$ that is not computably isomorphic to any of
$G_0,\dots,G_{d-1}$. This contradicts the choice of the list. Thus, no finite list of computable copies is complete.
\end{proof}

\begin{remark}[named constants]\label{rem:constSQ}
The proof gives more. Let $\bar c$ be a finite tuple of $G$ and suppose that there is an isomorphism $G/\gen a\to G$ sending
$\bar c+\gen a$ to $\bar c$ (with $a$ as in the theorem). Then the structure $(G,\bar c)$ has infinite computable dimension.
Indeed, let $(G_i,\bar c_i)_{i<d}$ be a complete list of computable copies of $(G,\bar c)$. The maps $q_i$ exist as before (they
now also send $\bar c_i$ to $\bar c_{j(i)}$), the construction is unchanged, and $(B,\Phi(\bar c_c))$ is a computable copy of
$(G,\bar c)$ such that there is not even a computable \emph{group} isomorphism from any $G_i$ onto $B$.
\end{remark}
\noindent In Remark~\ref{rem:constSQ} the element $a_i\in G_i$ is understood to be the image of $a$ under an isomorphism
$(G,\bar c)\to(G_i,\bar c_i)$, so that $(G_i/\gen{a_i},\bar c_i+\gen{a_i})$ is again a computable copy of $(G,\bar c)$.

\section{Proofs of Theorems A and B}\label{sec:proofs}

Throughout this section, $G$ is a computable abelian group and $\bar c$ is a finite (possibly empty) tuple of elements of
$G$ such that the structure $(G,\bar c)$ has finite computable dimension $d$. By Theorem~\ref{thm:infrank}, $G$ has finite
rank, so the results of Sections~\ref{sec:alg} and~\ref{sec:diag} apply. We fix a complete list $(G_i,\bar c_i)_{i<d}$ of
computable copies of $(G,\bar c)$ up to computable isomorphism, with $(G_0,\bar c_0)=(G,\bar c)$.

\begin{theorem}[finite multiplicities at transfinite levels]\label{thm:finmult}
For every prime $p$ and every ordinal $\gamma\ge\omega$, the Ulm invariant $u_\gamma(T_p(G))$ is finite.
\end{theorem}
\begin{proof}
Write $\gamma=\alpha+n$, where $\alpha\ge\omega$ is a limit ordinal and $n<\omega$. Suppose, towards a contradiction, that
$u_\gamma(T_p)$ is infinite. Then Proposition~\ref{prop:selfsim} gives an element $a\in T_p$ of height exactly $\alpha$
and an isomorphism $G/\gen a\to G$ that sends $\bar c+\gen a$ to $\bar c$. By Theorem~\ref{thm:selfquot} and
Remark~\ref{rem:constSQ}, $(G,\bar c)$ has infinite computable dimension, contrary to our assumption.
\end{proof}

Our next goal is a computable bound on the lengths of the reduced primary parts. The difficulty is the following. The
subgroup $D_p$ is defined by a $\Sigma^1_1$ condition (the existence of an infinite chain of $p$-th roots), whereas a
bound that is a computable ordinal requires hyperarithmetical information. The idea is that finite computable dimension
makes $D_p$ arithmetical. Indeed, by Theorem~\ref{thm:finmult} and Lemma~\ref{lem:greatest}, an element
$a\in p^\omega T_p$ lies in $D_p$ iff $G/\gen a\cong G$, and this holds iff $G/\gen a$, with the constants suitably placed,
is \emph{computably} isomorphic to one of the finitely many copies $(G_i,\bar c_i)$. Once $D_p$ is arithmetical, the
statement that $T_p/D_p$ is reduced says that a certain hyperarithmetical tree of chains of $p$-th roots modulo $D_p$ is
well-founded, and the rank of the tree bounds the length. To obtain one bound for all primes at once, we use a single tree
in which the prime is chosen at the first level. This tree is still well-founded and hyperarithmetical, so its rank is a
computable ordinal, and it bounds the ranks of the subtrees above the nodes $(p)$ for all primes $p$ simultaneously.

\begin{proposition}\label{prop:Dp}
\begin{enumerate}[label=\textup{(\alph*)}]
\item For every prime $p$ and $a\in T_p(G)$:
\[
a\in D_p\iff a\in p^\omega T_p\ \text{ and }\ \exists i<d\ \exists\bar e\ \bigl[(G/\gen a,\bar e+\gen a)\text{ is computably
isomorphic to }(G_i,\bar c_i)\bigr].
\]
Consequently the set $\{(p,a):a\in D_p(G)\}$ is $\Delta^0_4$.
\item There is a computable ordinal $\beta$ such that $p^\beta T_p(G)=D_p(G)$ for every prime $p$.
\end{enumerate}
\end{proposition}
\begin{proof}
(a) By Theorem~\ref{thm:finmult}, Lemma~\ref{lem:greatest} applies at every prime. Suppose that the right-hand side holds.
Then $G/\gen a\cong G$ and $a\in p^\omega T_p$, and thus $a\in D_p$. Conversely, let $a\in D_p$. Then $a\in p^\omega T_p$,
and there is an isomorphism $\sigma\colon G/\gen a\to G$. Choose $\bar e$ with $\sigma(\bar e+\gen a)=\bar c$. Since
$\gen a$ is finite, $(G/\gen a,\bar e+\gen a)$ is a computable copy of $(G,\bar c)$, and therefore it is computably
isomorphic to some $(G_i,\bar c_i)$.

It remains to calculate the complexity. The condition ``$a\in p^\omega T_p$'' is $\Pi^0_2$. The statement ``$\varphi_k$ is
an isomorphism of the computable structure $(G/\gen a,\bar e+\gen a)$ onto $(G_i,\bar c_i)$'' is $\Pi^0_2$ uniformly in
$a,\bar e,i,k$, and so the second conjunct is $\Sigma^0_3$.

(b) By (a), the set $Z=\emptyset^{(3)}$ decides $D_p$ uniformly in $p$. Let $\mathcal T$ be the tree of all finite sequences
$(p,x_0,\dots,x_n)$, where $p$ is a prime, $x_i\in T_p$, $x_0\notin D_p$, $px_0\in D_p$ and $px_{i+1}-x_i\in D_p$ for $i<n$,
together with the empty sequence and the sequences $(p)$. Clearly, $\mathcal T$ is $Z$-computable. We claim that
$\mathcal T$ is well-founded. Indeed, an infinite path would give elements $\bar x_i=x_i+D_p$ of $T_p/D_p$ with
$\bar x_0\ne0$, $p\bar x_0=0$ and $p\bar x_{i+1}=\bar x_i$. These elements generate a non-zero divisible subgroup of
$T_p/D_p$, which is impossible because $T_p/D_p$ is reduced.

A well-founded tree that is computable in the hyperarithmetical set $Z$ has rank below $\omega_1^Z=\omega_1^{CK}$. Let
$\beta$ be a computable ordinal greater than the ranks of all its nodes. By induction on $\xi$, a node
$(p,x_0,\dots,x_n)$ with $x_n+D_p\in p^\xi(T_p/D_p)$ has rank at least $\xi$: for $\xi=\eta+1$ we extend the node by a
$p$-th root of $x_n+D_p$ in $p^\eta(T_p/D_p)$, and at limit stages we take suprema. It follows that $p^\beta(T_p/D_p)$ has
trivial socle, and hence it is $0$.
\end{proof}
\noindent Note that the proof of (a) gives slightly more than is stated: the set $\{(p,a):a\in D_p(G)\}$ is $\Sigma^0_3$.

\begin{theorem}\label{thm:main}
Let $G$ be a computable abelian group and $\bar c$ a finite tuple of $G$ such that $(G,\bar c)$ has finite
computable dimension. Then $G$ has finite rank, and $G$ and $(G,\bar c)$ are relatively $\Delta^0_\alpha$-categorical for some
computable ordinal $\alpha$.
\end{theorem}
\begin{proof}
Let $\beta$ be as in Proposition~\ref{prop:Dp}(b), and let $\gamma=\beta+\omega+1$. By Theorem~\ref{thm:bounded-length},
tuples of $G$ that are $\sim_\gamma$-equivalent are automorphic. Applying this to tuples of the form $\bar c\bar a$, we
see that tuples of $(G,\bar c)$ that are $\sim_\gamma$-equivalent in $(G,\bar c)$ are automorphic over $\bar c$. Thus,
Proposition~\ref{prop:bfcat} applies to both structures.
\end{proof}

\begin{proof}[Proof of Theorems A and B]
Theorem~B is Theorem~\ref{thm:main}. Theorem~A is the special case of computable dimension $1$ and empty $\bar c$.
\end{proof}

\begin{remark}[what the ordinal depends on]\label{rem:dep}
The level $\alpha$ is determined by $\beta$, and $\beta$ is the rank of a tree that is computable in $\emptyset^{(3)}$ from an
index of $G$ and indices for the finite list $(G_i,\bar c_i)$, and that is correct only under the promise that this list is
complete. The argument gives no bound on $\beta$ that
is uniform in $G$, and finiteness of all transfinite Ulm invariants does not bound the length of $T_p/D_p$ algebraically.
\end{remark}

\section{Non-universality}\label{sec:nonuniv}

\begin{theorem}\label{thm:tur}
\begin{enumerate}[label=\textup{(\alph*)}]
\item \textup{(Turetsky \cite[Theorem~2]{Tur})} There is a computably categorical structure $\mathcal S$ whose Scott rank is not a
computable ordinal.
\item \textup{(\cite[Proposition~1]{Tur}, which collects published results and folklore)} For a computable
structure $\mathcal A$ the following are equivalent: $\mathcal A$ is
relatively $\Delta^1_1$-categorical; $\mathcal A$ is relatively $\Delta^0_\alpha$-categorical for some computable ordinal
$\alpha$; the Scott rank of $\mathcal A$ is a computable ordinal.
\item \textup{(Turetsky \cite[Corollary~3]{Tur}; see also \cite{CR})} There is a computable structure $\mathcal S_2$ of computable
dimension $2$ with no hyperarithmetical isomorphism between its two computable copies.
\end{enumerate}
\end{theorem}
\noindent Thus, $\mathcal S$ is computably categorical but not relatively $\Delta^0_\alpha$-categorical for any computable
$\alpha$. Similarly, $\mathcal S_2$ has computable dimension $2$ and is not relatively $\Delta^0_\alpha$-categorical for any
computable $\alpha$, because relative $\Delta^0_\alpha$-categoricity yields a $\Delta^0_\alpha$ isomorphism between any two
computable copies.

\begin{proof}[Proof of Theorem C]
Suppose that $\Phi$ satisfies (i)--(iii) and is defined at $\mathcal S$. By (ii), $\Phi(\mathcal S)$ is computably
categorical. By Theorem~\ref{thm:main}, $\Phi(\mathcal S)$ is relatively $\Delta^0_\alpha$-categorical for some computable
$\alpha$. By (iii), so is $\mathcal S$, which contradicts Theorem~\ref{thm:tur}(a),(b). The variant of (ii) for finite
computable dimension is proved in the same way, since $\mathcal S$ has computable dimension $1$. If $\Phi$ is defined at
$\mathcal S_2$, then we can use $\mathcal S_2$ instead of $\mathcal S$; the argument then uses only that $\mathcal S_2$ has
finite computable dimension and is not relatively $\Delta^0_\alpha$-categorical for any computable $\alpha$.
\end{proof}

\begin{corollary}\label{cor:biconst}
Turetsky's structure $\mathcal S$ is not effectively bi-interpretable with $(A,\bar c)$ for any abelian group $A$ and any
finite tuple $\bar c$ of $A$.
\end{corollary}
\begin{proof}
Effective bi-interpretability preserves computable categoricity and the Scott rank \cite[Lemma~5.3]{Mon}, \cite{HTMM}.
Thus, $(A,\bar c)$ would have a computable copy that is \cc\ and whose Scott rank is not a computable ordinal. This
contradicts Theorems~\ref{thm:main} and~\ref{thm:tur}(b).
\end{proof}

\begin{remark}
Theorem~C is deliberately stated without reference to a particular formalism: it covers every notion of coding under which
computable categoricity (or finite computable dimension) is preserved and relative hyperarithmetical categoricity is
reflected. Corollary~\ref{cor:biconst} is the instance for effective bi-interpretability with constants. What Theorem~C does
\emph{not} rule out is a transformation that preserves and reflects computable categoricity alone; in particular it gives no
bound on the complexity of the index set of computably categorical abelian groups (Question~\ref{q:index}).
\end{remark}

\section{Examples: primary components of computably categorical mixed groups}\label{sec:examples}

Recall that, by the Goncharov--Smith classification \cite[Theorem~3]{Gon80}, \cite{Smi81}, a computable abelian $p$-group
is \cc\ iff it is isomorphic to $\Zp^{\,l}\oplus E$ with $l\le\omega$ and $E$ finite, or to
$\Zp^{\,n}\oplus E\oplus(\Z_{p^k})^{(\omega)}$ with $n,k<\omega$ and $E$ finite. In particular, the reduced part of a \cc\
$p$-group is bounded. One might expect that the primary components of a \cc\ mixed group are restricted in a similar way.
The two examples below show that this is not the case, already in rank one. Both examples use the pair $(P,\chi)$ of
Section~\ref{subsec:pair}.

\subsection{Unbounded torsion that does not split: the group \texorpdfstring{$W$}{W}}
\begin{theorem}\label{thm:W}
Let $p$ be a prime and
\[
W=\langle b,y_1,y_2,\dots\mid p^{2i}y_i=p^ib\ \ (i\ge1)\rangle .
\]
\begin{enumerate}[label=\textup{(\alph*)}]
\item $W$ is a computable group of rank one and $W/T(W)\cong\Z[1/p]$.
\item $T(W)\cong\bigoplus_{i\ge1}\Z_{p^{2i-1}}$; it is reduced and unbounded.
\item $h_p(p^jb)=2j$ for all $j$; hence $T(W)$ is not a direct summand of $W$.
\item $W$ is relatively computably categorical, with $b$ as the only parameter.
\end{enumerate}
\end{theorem}
\begin{proof}
\emph{The model.} Let $P=\bigoplus_{i\ge1}\Z_{p^{2i}}\,\bar y_i$ and $\chi(\bar y_i)=p^{-i}+\Z\in\Z[1/p]/\Z$. We claim that
$W$ is the pullback of $(P,\chi)$. The pullback contains the elements $b=(0,1)$ and $y_i=(\bar y_i,p^{-i})$, which satisfy
the defining relations and generate it. Modulo $\gen b$, both the pullback and the presented group are equal to $P$, and
$b$ has infinite order in both. The claim follows. Every element has a normal form $kb+\sum_ic_iy_i$ with
$0\le c_i<p^{2i}$, and thus $W$ is computable.

(a) The second coordinate is a homomorphism of $W$ onto $\Z[1/p]$ with kernel $T(W)\cong\ker\chi$.

(b) Let $k_0=p\bar y_1$ and $k_i=\bar y_i-p\bar y_{i+1}$ for $i\ge1$. Then $\chi(k_i)=0$, the element $k_0$ has order
$p$, and $k_i$ has order $p^{2i+1}$. We check that these elements are independent. In a relation
$\sum_{i\le N}c_ik_i=0$ the $\bar y_{N+1}$-coordinate is $-pc_N$; so $c_Nk_N=0$, and we proceed by induction. We now check
that they generate $\ker\chi$. The factor-group $P/\gen{k_i:i\ge0}$ is generated by the $\bar y_i$ with the relations
$p\bar y_1=0$ and $p\bar y_{i+1}=\bar y_i$, so it is $\Zp$, and $\chi$ induces an isomorphism of it onto $\Zp$.

(c) We have $p^jb=p^n(x,v)$ iff $p^nx=0$ and $\chi(x)=p^{j-n}+\Z$. Now $\chi(P[p^n])$ is the subgroup of $\Zp$ of order
$p^{\lfloor n/2\rfloor}$. Indeed, it is generated by $\chi(\bar y_i)=p^{-i}$ for $2i\le n$ and by
$\chi(p^{2i-n}\bar y_i)=p^{i-n}$ for $2i>n$, where the latter has order $p^{\max(0,n-i)}\le p^{\lfloor n/2\rfloor}$. Thus,
$p^jb\in p^nW$ iff $n\le j$ or $n-j\le\lfloor n/2\rfloor$, i.e., iff $n\le2j$. Now suppose that $W=T(W)\oplus C$. Then
$C\cong\Z[1/p]$ is $p$-divisible. Write $b=t+c$ with $p^Nt=0$. Then $p^Nb=p^Nc$ has infinite height, a contradiction.

(d) We say that $w\in P$ is \emph{admissible of index $j$} if $p^{2j}w=0$ and $\chi(w)=p^{-j}+\Z$. For instance,
$\bar y_j$ is admissible of index $j$.

\emph{Rigidity.} We claim that if $w=\sum_l\lambda_l\bar y_l$ is admissible of index $j$, then $\lambda_j\equiv1\pmod p$
and $p^{2(l-j)}\mid\lambda_l$ for $l>j$. Indeed, $p^{2j}w=0$ gives the divisibility. Write $\lambda_l=p^{2(l-j)}\mu_l$ for
$l>j$. Then $\chi(w)=\sum_{l<j}\lambda_lp^{-l}+\lambda_jp^{-j}+\sum_{l>j}\mu_lp^{l-2j}$, and every term with $l\ne j$ has
order at most $p^{j-1}$. Thus, $\chi(w)=p^{-j}$ forces $\lambda_j\equiv1\pmod p$.

\emph{Extension.} Suppose that $w_i$ is admissible of index $i$ for each $i\le j$. We claim that
$\bar y_i\mapsto w_i$ ($i\le j$), $\bar y_l\mapsto\bar y_l$ ($l>j$) defines an automorphism $\theta$ of $(P,\chi)$.
Clearly, $\theta$ is a well-defined $\chi$-preserving endomorphism. Write $P=P_{\le j}\oplus P_{>j}$. Then $\theta$ is the
identity on $P_{>j}$, and on $P_{\le j}$ it has the form $u\mapsto A(u)+\tau(u)$, where $A$ is an endomorphism of the finite
$p$-group $P_{\le j}$ and $\tau(u)\in P_{>j}$. By rigidity, the matrix of $A$ modulo $p$ is unitriangular. Thus $A$ is onto
modulo $p$, hence onto, hence bijective. It follows that $\theta$ is bijective.

\emph{The algorithm.} Let $W'$ be a copy of $W$, let $X=D(W')$, and let $b'$ be the image of $b$ under some isomorphism.
The pair $(P',\chi')$ of $(W',b')$ is $X$-computable; fix an enumeration $P'=\{x_0,x_1,\dots\}$. At stage $s$ we have
admissible elements $w'_1,\dots,w'_j$ of $P'$ (of indices $1,\dots,j$) such that some isomorphism
$\eta\colon(P,\chi)\to(P',\chi')$ has $\eta(\bar y_i)=w'_i$ for $i\le j$. We search for $N\ge j$, admissible
$w'_{j+1},\dots,w'_N$ and integers $c_i$ with $x_s=\sum_{i\le N}c_iw'_i$. The search is $X$-effective, and it halts because
$w'_i=\eta(\bar y_i)$ is a solution. For any solution, the elements $\eta^{-1}(w'_i)$, $i\le N$, are admissible. By the
extension property, there is an automorphism $\theta$ with $\eta\theta(\bar y_i)=w'_i$ for $i\le N$; that is, the invariant
is preserved. Note that $N$ tends to infinity with $s$, because $P'$ is not finitely generated. In the limit,
$\bar y_i\mapsto w'_i$ is a $\chi$-preserving homomorphism $P\to P'$. It is injective, because on each $P_{\le N}$ it agrees
with an isomorphism, and it is onto, because every $x_s$ is in its range. It is $X$-computable, and it lifts to an
$X$-computable isomorphism $W\to W'$ by Lemma~\ref{lem:pullback}.
\end{proof}

\begin{corollary}\label{cor:Wcons}
\begin{enumerate}[label=\textup{(\alph*)}]
\item A primary component of a computably categorical group of finite rank need not be computably categorical, and its
reduced part need not be bounded: $T_p(W)=T(W)\cong\bigoplus_i\Z_{p^{2i-1}}$ is not \cc, while $W$ is.
\item Computable categoricity of $G$ is not determined by the pair $(T(G),G/T(G))$: the group $T(W)\oplus\Z[1/p]$ has the
same torsion subgroup and the same torsion-free quotient as $W$, and it is not \cc\ (Theorem~\ref{thm:split}).
\end{enumerate}
\end{corollary}
\noindent The mechanism is as follows. Every element of the socle of $T(W)$ is tied to $b$: an element of the socle of
height $2i$ is congruent to a unit multiple of $p^ib$ modulo $p^{2i+1}W$. If we gave it a further $p$-th root, as one does
to diagonalise in $\bigoplus_i\Z_{p^{2i-1}}$, then this would raise $h_p(p^ib)$, which is an invariant of $(W,b)$.

\subsection{Torsion with elements of infinite height: the group \texorpdfstring{$G_\omega$}{G-omega}}
\begin{theorem}\label{thm:Gomega}
Let
\[
G_\omega=\langle b,a,y_1,y_2,\dots\mid pa=0,\ \ p^{2i}y_i=p^ib+a\ \ (i\ge1)\rangle .
\]
Then $G_\omega$ is a computable group of rank one; its torsion subgroup $T$ is a reduced $p$-group with
$p^\omega T=\gen a\cong\Z_p$ and $T/\gen a\cong\bigoplus_{i\ge1}\Z_{p^{2i-1}}$, so $T$ has length $\omega+1$ and is not a direct sum
of cyclic groups; and $G_\omega$ is relatively computably categorical, with parameters $b$ and $a$.
\end{theorem}
\begin{proof}
The assignment $b\mapsto1$, $a\mapsto0$, $y_i\mapsto p^{-i}$ respects the relations, so it defines a homomorphism
$q\colon G_\omega\to\Q$. Thus $b$ has infinite order and the rank is one. As for $W$, the group $G_\omega$ is the pullback
of its pair $(P,\chi)$, where
\[
P=G_\omega/\gen b=\langle a,\bar y_i\mid pa=0,\ p^{2i}\bar y_i=a\rangle,\qquad\chi(\bar y_i)=p^{-i}+\Z,\quad\chi(a)=0 .
\]
Eliminating $a=p^2\bar y_1$, we see that $P\cong\bigl(\bigoplus_{i\ge1}\Z_{p^{2i+1}}\,u_i\bigr)/N$, where $N$ is spanned by
the elements $p^{2i}u_i-p^2u_1$ of the socle, and $a$ is the class of $p^2u_1$. The functional ``sum of the coefficients''
on the socle $\bigoplus_i\Fp\,p^{2i}u_i$ vanishes on $N$ but not on $p^2u_1$, and therefore $a\ne0$. Normal forms give a
computable presentation.

The factor-group $P/\gen a=\bigoplus_i\Z_{p^{2i}}\,\bar y_i$ is the group $P$ of $W$, with the same character. Elements of
infinite height in $P$ map to $0$ in this direct sum of cyclic groups, so $p^\omega P\subseteq\gen a$; and
$a=p^{2i}\bar y_i$ for all $i$. Thus $p^\omega P=\gen a$, and $P$ is reduced. Now $T\cong K=\ker\chi$. The elements
$k_i=y_i-py_{i+1}$ of $G_\omega$ are torsion, since $q(k_i)=0$, and
\[
p^{2i+1}k_i=p(p^ib+a)-(p^{i+1}b+a)=-a .
\]
Hence $a\in p^\omega T$, and $\gen a\subseteq p^\omega K\subseteq p^\omega P=\gen a$. Moreover, $K/\gen a$ is the kernel of
the induced character on $P/\gen a$, that is, $T(W)\cong\bigoplus_i\Z_{p^{2i-1}}$ (Theorem~\ref{thm:W}(b)).

For relative computable categoricity, we say that $w\in P$ is admissible of index $i$ if $p^{2i}w=a$ and
$\chi(w)=p^{-i}+\Z$. For admissible $w_1,\dots,w_j$, the assignment $\bar y_i\mapsto w_i$ ($i\le j$),
$\bar y_l\mapsto\bar y_l$ ($l>j$), $a\mapsto a$ respects the relations of $P$, and so it defines a $\chi$-preserving
endomorphism $\theta$. It is the identity on $\gen a$, and on $P/\gen a$ it induces a map of the kind that was shown to be
an automorphism in the proof of Theorem~\ref{thm:W}(d). We claim that $\theta$ is an automorphism. If $\theta(x)=0$, then
$x\in\gen a$ because the induced map is injective, and so $x=\theta(x)=0$. Also, $\theta(P)+\gen a=P$ because the induced
map is onto, while $\gen a=\theta(\gen a)\subseteq\theta(P)$. This proves the claim. Now the algorithm of
Theorem~\ref{thm:W}(d) applies verbatim in a copy in which the images $b',a'$ of $b,a$ are named, with the condition
``$p^{2i}w'=a'$'' in place of ``$p^{2i}w'=0$''. (Note that $a=p^2\bar y_1$, so $P$ is generated by the $\bar y_i$.)
\end{proof}

\begin{remark}\label{rem:Gomegak}
Replacing the relation $pa=0$ by $p^ka=0$ gives, by the same proof (now $p^{2i+1}k_i=(p-1)a$), a relatively \cc\ group of
rank one with $p^\omega T=\gen a\cong\Z_{p^k}$. So the first Ulm subgroup of the torsion of a \cc\ group of rank one can be any
finite cyclic $p$-group. By Theorem~\ref{thm:finmult} its Ulm invariants are always finite; whether $p^\omega(T_p/D_p)$ must be finite, and
whether the length of $T_p/D_p$ is bounded for \cc\ groups, is open (Questions~\ref{q:ulm} and~\ref{q:uniform}).
\end{remark}

\section{The case of split primary components}\label{sec:split}

In this section we consider the case when the primary components detach as direct summands. In this case the naive
reduction to $p$-groups works, and the bound is $\Delta^0_3$.

\begin{theorem}\label{thm:bounded}
Let $G$ be a computable abelian group of finite rank such that for every prime $p$ the reduced primary part $T_p/D_p$ is
bounded (no uniform bound is assumed). Then $G$ is relatively $\Delta^0_3$-categorical.
\end{theorem}

\begin{theorem}\label{thm:split}
Let $G$ be a computable, computably categorical abelian group of finite rank such that every primary component $T_p$ is a
direct summand of $G$ (for instance, $T(G)$ is a direct summand, or $G/T(G)$ is finitely generated). Then every $T_p$ is
computably categorical, every $T_p/D_p$ is bounded, and $G$ is relatively $\Delta^0_3$-categorical.
\end{theorem}
\begin{proof}[Proof of Theorem~\ref{thm:split} from Theorem~\ref{thm:bounded}]
Fix $p$ and a rational basis. We may assume that $T_p$ is infinite, because a finite group is computably categorical and
bounded. Note that $T_p$ is a decidable subgroup of $G$ (to decide whether $g\in T_p$, compute $q(g)$ and the order of $g$).
Thus $G/T_p$ has a computable copy $Q$, and $Q$ has no $p$-torsion. Let $A_1,A_2$ be computable copies of $T_p$. Since $T_p$
is a direct summand, $A_1\oplus Q$ and $A_2\oplus Q$ are computable copies of $G$. Computable isomorphisms from $G$ onto
them restrict to computable isomorphisms from $T_p(G)$ onto $A_1$ and onto $A_2$. Thus $T_p$ is \cc, and by the
Goncharov--Smith classification its reduced part is bounded. It remains to apply Theorem~\ref{thm:bounded}.
\end{proof}

\begin{remark}\label{rem:split}
The same argument shows: if $G$ has finite computable dimension and every $T_p$ is a direct summand, then
every $T_p$ has finite computable dimension, hence is \cc\ by \cite[Corollary~1 to Theorem~3]{Gon80} (for torsion groups in
general see \cite[Theorem~1.5]{MN}), and $G$ is relatively
$\Delta^0_3$-categorical. By Corollary~\ref{cor:Wcons}, the hypothesis that the components split cannot be dropped from the
first two conclusions of Theorem~\ref{thm:split}. Whether the bound $\Delta^0_3$ holds for all \cc\ abelian groups is open.
\end{remark}

\begin{proof}[Proof of Theorem~\ref{thm:bounded}]
Let $G'$ be a copy of $G$, and let $X=D(G')$; note that $X$ computes $G$ as well. Fix an isomorphism $\Psi\colon G\to G'$
and a rational basis $\bar b$ of $G$, and let $\bar b'=\Psi(\bar b)$; the tuple $\bar b'$ is the only non-uniform datum. We
write $q,q'$ for the coordinate maps; note that $q(G)=q'(G')$. We build an isomorphism $G\to G'$ that is computable in
$X''$. Everything below is uniform in the prime $p$, and is done in both groups.

\emph{Step 1: the divisible part.} Let $\ell_p$ be the least $\ell$ with $p^\ell T_p=p^{\ell+1}T_p$. This is a
$\Pi^0_2(X)$ condition on $\ell$, so $X''$ computes $\ell_p$; the value is the same in $G'$. Then $D_p=p^{\ell_p}T_p$, and
therefore $D=\bigoplus_pD_p$ is decidable in $X''$. We build a homomorphism $d\colon G\to D$ that is the identity on $D$
and zero on $F=\gen{\bar b}$. Starting with $D\oplus F$, we adjoin the elements $g_0,g_1,\dots$ of $G$ one at a time. Let
$n$ be the order of $g_k$ modulo the subgroup $G_k=D+F+\gen{g_0,\dots,g_{k-1}}$ (which is decidable in $X''$, being a
finite union of cosets of $D+F$). We choose $d(g_k)\in D$ with $n\,d(g_k)=d(ng_k)$; this is possible because $D$ is
divisible. Let $K=\ker d$. Then $G=D\oplus K$, $F\le K$, $K$ is decidable in $X''$, $T_p(K)\cong T_p/D_p$ is killed by
$p^{\ell_p}$, and $q(K)=q(G)$. We define $d'$ and $K'$ in $G'$ in the same way. An isomorphism $w\colon D\to D'$ is obtained
prime by prime: we choose a basis of the socle $D_p[p]$ greedily, choose for each basis element a chain of successive
$p$-th roots in $D_p$, do the same in $D'_p$, and match the chains. Finally, $\Psi$ induces an isomorphism
$\Psi_K\colon K\to K'$ with $\Psi_K(\bar b)=\bar b'$ (compose $\Psi|_K$ with the projection of $G'$ onto $K'$).

\emph{Step 2: the local invariant.} Fix $p$, and let $\ell=\ell_p$ and $T^\circ=T_p(K)$. Let
\[
U=K/p^\ell K,\quad\kappa\colon T^\circ\to U\ \text{the natural map},\qquad V=q(K)/p^\ell q(K),\quad\rho\colon U\to V\ \text{induced by }q .
\]
We check the following four properties. The map $\kappa$ is injective: if $t=p^\ell z$ with $t\in T^\circ$, then $z$ is
torsion and its $p$-component $z_p\in T^\circ$ satisfies $t=p^\ell z_p=0$. The image of $\kappa$ is pure in $U$: if
$t=p^jx+p^\ell z$ with $j\le\ell$, then $t=p^j(x+p^{\ell-j}z)$, and the $p$-component of the torsion element
$x+p^{\ell-j}z$ is a $p^j$-th root of $t$ in $T^\circ$. We have $\ker\rho=\kappa(T^\circ)$, because
$T(K)\subseteq T^\circ+p^\ell K$. Finally, $V$ is finite, of order at most $p^{\ell r}$, because $q(K)$ is a torsion-free
group of rank $r$. We define $U',\kappa',\rho'$ for $K'$ in the same way; the group $V$ is the same. Let $\mathcal I_p$ be
the set of isomorphisms $g\colon U\to U'$ with $\rho'g=\rho$ and $g(b_i+p^\ell K)=b'_i+p^\ell K'$ for all $i$. Note that the
map induced by $\Psi_K$ belongs to $\mathcal I_p$.

\emph{Step 3: gluing.} Suppose that $g_p\in\mathcal I_p$ is given for every $p$. For $x\in K$ and $y\in K'$ with
$q'(y)=q(x)$, let $\tau_p(x,y)$ be the unique $t\in T_p(K')$ with $\kappa'(t)=g_p(x+p^\ell K)-(y+p^\ell K')$; it exists
because the right-hand side lies in $\ker\rho'$. If $nx=m\cdot\bar b$ and $t_0=ny-m\cdot\bar b'\in T(K')$, then
$n\,\tau_p(x,y)$ is minus the $p$-component of $t_0$. Hence $\tau_p(x,y)=0$ unless $p$ divides $n$ or the order of $t_0$.
Put
\[
f(x)=y+\sum_p\tau_p(x,y).
\]
This does not depend on the choice of $y$: replacing $y$ by $y+t$ with $t\in T(K')$ changes $\tau_p$ by the $p$-component
of $-t$. The map $f$ is additive, $f(\bar b)=\bar b'$, $q'f=q$, and $f(x)+p^{\ell_p}K'=g_p(x+p^{\ell_p}K)$ for every $p$. The
map $f^-\colon K'\to K$ that is defined in the same way from the $g_p^{-1}$ satisfies $f^-f=\mathrm{id}$. Indeed, for
$x\in K$ the element $f^-f(x)-x$ is torsion, and its $p$-component lies in $T_p(K)\cap p^{\ell_p}K=0$ for every $p$.
Similarly, $ff^-=\mathrm{id}$. Thus, $f\colon K\to K'$ is an isomorphism, and $x\mapsto w(d(x))+f(x-d(x))$ is an isomorphism
$G\to G'$.

\emph{Step 4: computing some $g_p\in\mathcal I_p$ in $X''$.} (i) Equality in $U$ is decidable in $X''$, since
$p^\ell K=K\cap p^\ell G$. Equality in $V$ of the classes of $x,x'\in K$ means that $x-x'\in T(G)+p^\ell G$, which is a
$\Sigma^0_1(X)$ condition. Thus, $X''$ can find a complete irredundant list of representatives of $V$ (since $q(K)=q(G)$, a
list $r_1,\dots,r_m\in K$ is complete iff $(\forall x\in G)(\exists i\le m)\ x-r_i\in T(G)+p^\ell G$, which is a
$\Pi^0_2(X)$ condition), and then $\rho$ and the group $V$ are computable. The same is done in $K'$; the class of $x\in K$
and the class of $y\in K'$ are the same element of $V$ iff $q(x)-q'(y)\in p^\ell q(K)$, which is again a $\Sigma^0_1(X)$
condition.

(ii) Since $\kappa(T^\circ)$ is a pure subgroup of the bounded group $U$, it is a direct summand. So there is a
homomorphism $\sigma\colon V\to U$ with $\rho\sigma=\mathrm{id}$, and $X''$ finds one by search. Similarly, we find
$\sigma'\colon V\to U'$. Write $b_i+p^\ell K=\kappa(s_i)+\sigma(v_i)$ and $b'_i+p^\ell K'=\kappa'(s'_i)+\sigma'(v_i)$, where
$v_i$ is the class of $e_i$.

(iii) Every $g\in\mathcal I_p$ has the form
\[
g\bigl(\kappa(s)+\sigma(v)\bigr)=\kappa'\bigl(\theta(s)+c(v)\bigr)+\sigma'(v)
\]
for an isomorphism $\theta\colon T^\circ\to T^{\circ\prime}$ and a homomorphism $c\colon V\to T^{\circ\prime}$ with
$\theta(s_i)+c(v_i)=s'_i$ for all $i$; and conversely, every such pair $(\theta,c)$ defines an element of $\mathcal I_p$.
Since $\mathcal I_p\ne\emptyset$, there are a homomorphism $c$, finite pure subgroups $S_0\le T^\circ$ and
$S'_0\le T^{\circ\prime}$ and an isomorphism $\theta_0\colon S_0\to S'_0$ with $s_i\in S_0$ and
$\theta_0(s_i)=s'_i-c(v_i)$ (every finite subset of a bounded $p$-group lies in a finite direct summand). The oracle $X''$ finds such
data by search: a finite subgroup $S_0$ is pure in $T^\circ$ iff every $x\in S_0\cap p^jG$ lies in $p^jS_0$ for $j<\ell$,
which is decidable in $X'$ (note that $T^\circ\cap p^jG=p^jT^\circ$, because $T_p(G)=D_p\oplus T^\circ$ and $D\cap K=0$).

(iv) Any isomorphism between finite pure subgroups of $T^\circ$ and $T^{\circ\prime}$ extends to an isomorphism
$T^\circ\to T^{\circ\prime}$, because the complements are bounded countable $p$-groups with equal Ulm invariants
(Lemma~\ref{lem:std}\ref{std:kulikov}). Thus, $\theta_0$ extends to an $X''$-computable isomorphism $\theta$ by a
back-and-forth argument through isomorphisms of finite pure subgroups, where each extension is found by search.

(v) The pair $(\theta,c)$ defines $g_p\in\mathcal I_p$, computable in $X''$ uniformly in $p$.

With these $g_p$, the map $f$ of Step~3 is computable in $X''$: for $x\in K$ we find $n,m$, an element $y\in K'$ with
$q'(y)=q(x)$, the finitely many relevant primes, and the elements $\tau_p(x,y)$ by search. Hence the isomorphism $G\to G'$
is computable in $X''=D(G')''$.
\end{proof}

\section{Open questions}\label{sec:questions}

We finish the paper with several open questions, some of which have already been discussed in the introduction. We begin
with the classical problem that motivated this work.

\begin{question}[Mal'cev]\label{q:malcev}
Describe the computably categorical abelian groups.
\end{question}

\noindent The problem goes back to Mal'cev \cite{Mal61,Mal62}. It is often attributed to Goncharov, who was perhaps the
first to advertise it outside the USSR; see \cite[Section~1]{MN} and \cite[Section~9.3.2]{DM25}. Purely algebraic
descriptions are known for torsion-free groups \cite{Nur74} and for $p$-groups \cite{Gon80,Smi81}, but already for
torsion groups the index set of the computably categorical groups is $\Pi^0_4$-complete \cite{MN}. By
Theorem~\ref{thm:infrank} it suffices to consider groups of finite rank, and by Theorem~A every computably categorical
abelian group is relatively $\Delta^0_\alpha$-categorical for some computable ordinal $\alpha$. On the other hand, one
cannot argue prime by prime: the primary components of a computably categorical group of rank one need not be
computably categorical, and computable categoricity is not determined by the torsion subgroup and the torsion-free
quotient (Corollary~\ref{cor:Wcons}). The next three questions isolate more specific problems suggested by our results.

\begin{question}\label{q:uniform}
Is there a single computable ordinal $\alpha$ such that every computably categorical abelian group is relatively
$\Delta^0_\alpha$-categorical?
\end{question}

\noindent By Corollary~\ref{cor:bounded-length} it suffices to bound the lengths of the reduced primary parts $T_p/D_p$
of \cc\ groups of finite rank by one computable ordinal. The proof of Proposition~\ref{prop:Dp} bounds them group by
group only (Remark~\ref{rem:dep}). In all known examples the level is $\Delta^0_3$ or lower, and the length is below
$\omega\cdot2$.

\begin{question}\label{q:index}
Is the index set of computably categorical abelian groups hyperarithmetical?
\end{question}

\noindent For arbitrary structures it is $\Pi^1_1$-complete \cite{DKLLMT}. A positive answer to
Question~\ref{q:uniform} would give a positive answer here, via a routine argument.

\begin{question}\label{q:ulm}
If $G$ is a computably categorical group of finite rank, is $p^\omega(T_p/D_p)$ finite for every prime $p$?
\end{question}

\noindent By Theorem~\ref{thm:finmult} its Ulm invariants are finite, so it is finite as soon as it is bounded.
Remark~\ref{rem:Gomegak} shows that it can be any finite cyclic $p$-group.

\begin{question}[Goncharov]\label{q:goncharov}
Is the computable dimension of every computable abelian group either $1$ or $\omega$?
\end{question}

\noindent Goncharov \cite{Gon81} conjectured that every computable abelian group that is not computably categorical has
infinitely many computable copies up to computable isomorphism; see \cite[Section~1.2]{MN} for a detailed discussion. The
answer is positive for torsion-free groups and for $p$-groups \cite{Gon80}, for torsion groups \cite{MN}, and for groups
of infinite rank (Theorem~\ref{thm:infrank}). The open case is thus that of mixed groups of finite rank. For such groups,
Theorem~\ref{thm:selfquot} gives dimension $\omega$ whenever $G\cong G/\gen a$ for a suitable element $a$ whose height is
an infinite ordinal, and by Theorem~B a counterexample would have to be relatively hyperarithmetically categorical. The
general case needs a different idea.

\begin{question}\label{q:aut}
Which groups are of the form $\Aut(A,\bar c)$ for an abelian group $A$ and a finite tuple $\bar c$?
\end{question}

\noindent A natural structure not bi-interpretable with any $(A,\bar c)$ would extend Proposition~\ref{prop:C3} to codings
with parameters without appeal to Theorem~\ref{thm:main}.

\appendix
\section{Proofs for the preliminaries}\label{app:prelim}

In this appendix we give the proofs that were deferred in Section~\ref{sec:prelim}.

\subsection{The standard facts}\label{app:std}
\begin{proof}[Proof of Lemma~\ref{lem:std}\textup{(a)--(c)}]
\ref{std:iso} The inclusion $p^\xi T_p\subseteq p^\xi G\cap T_p$ is clear. We prove the other inclusion by induction on
$\xi$. At limit stages we take intersections, so there is nothing to prove. For the successor step, suppose
$x=py\in T_p$, where $y\in p^\xi G$. Then $y\in T_p$ as well, because $p^nx=0$ implies $p^{n+1}y=0$. By the inductive
hypothesis, $y\in p^\xi G\cap T_p=p^\xi T_p$, and thus $x\in p^{\xi+1}T_p$.

\ref{std:fq} Again, we use induction on $\xi$. For the successor step, note that
$p\bigl((p^\xi G+A)/A\bigr)=(p^{\xi+1}G+pA+A)/A=(p^{\xi+1}G+A)/A$. Now let $\lambda$ be a limit ordinal, and suppose that
for every $\xi<\lambda$ there is $a_\xi\in A$ such that $x-a_\xi\in p^\xi G$. Since $A$ is finite, some $a\in A$ serves as
$a_\xi$ for cofinally many $\xi<\lambda$ and, hence, for all $\xi<\lambda$. It follows that $x-a\in p^\lambda G$. The case
$\xi=\infty$ is the case of a sufficiently large ordinal. The last statement of (b) follows, since a $p$-group $R$ is
reduced iff $p^\infty R=0$.

\ref{std:socle} Let $R$ be a reduced $p$-group with $R[p]$ finite. The groups $(p^nR)[p]$ form a decreasing sequence of
finite groups, so there is $n_0$ such that $(p^nR)[p]=(p^{n_0}R)[p]$ for all $n\ge n_0$. We claim that $(p^{n_0}R)[p]=0$.
Let $x\in(p^{n_0}R)[p]$, and consider the tree of all finite sequences $(x_0,\dots,x_k)$ with $x_0=x$ and $px_{i+1}=x_i$.
The tree is finitely branching, because the solutions of $py=x_i$ form a coset of $R[p]$. It has nodes of every finite
length, because $x\in p^nR$ for every $n$. By K\"onig's Lemma, the tree has an infinite path. The elements of this path
generate a divisible subgroup of $R$; since $R$ is reduced, we must have $x=0$. This proves the claim. It follows that
$p^{n_0}R=0$, and a bounded group with a finite socle is finite. The second statement follows by splitting off the
divisible part.
\end{proof}

\subsection{Back-and-forth relations}\label{app:bfcat}
\begin{proof}[Proof of Proposition~\ref{prop:bfcat}]
Fix an isomorphism $f\colon\mathcal A\to\mathcal B$, and let
$I=\{(\bar a,\bar b):(\mathcal A,\bar a)\sim_\gamma(\mathcal B,\bar b)\}$. Clearly, $(\emptyset,\emptyset)\in I$. We claim that
$I$ has the back-and-forth property. Suppose $(\bar a,\bar b)\in I$. Then $\bar a\sim_\gamma f^{-1}(\bar b)$ in
$\mathcal A$, so by our hypothesis there is an automorphism $\sigma$ of $\mathcal A$ with $\sigma(\bar a)=f^{-1}(\bar b)$.
Given $c\in\mathcal A$, let $d=f\sigma(c)$. Then $(\bar ac,\bar bd)\in I$, because $f\sigma$ is an isomorphism. The case of
an element $d\in\mathcal B$ is symmetric. This proves the claim. Note also that the members of $I$ are partial
isomorphisms. It follows that if a sequence $(\bar a_s,\bar b_s)\in I$ of successive one-point extensions alternately
covers the least new element of $\mathcal A$ and the least new element of $\mathcal B$, then its union is an isomorphism.
Such a sequence can be found by a search that uses an oracle for $I$.

It remains to estimate the complexity of $I$. Let $X=D(\mathcal B)$; note that $X$ computes $D(\mathcal A)$ as well. Using
effective transfinite recursion along a notation for $\gamma$, one shows that $\sim_\delta$ is $\Pi^0_{2\cdot\delta+1}(X)$
uniformly in $\delta\le\gamma$. Indeed, $\sim_0$ is $\Pi^0_1$, each step adds a universal and an existential number
quantifier, and limit steps are effective conjunctions, which stay within the stated bound (compare the analysis of the
standard back-and-forth relations in \cite[Ch.~15]{AK}). Hence $I$ is computable in $X^{(2\cdot\gamma+2)}$. (At infinite
levels we use the convention of \cite{AK}, in which $\Sigma^0_\alpha(X)$ means c.e.\ in $X^{(\alpha)}$; under the
convention that shifts the infinite levels by one, the same bounds hold a fortiori.)
\end{proof}

\subsection{Groups of infinite rank}\label{app:infrank}
We give two proofs of Theorem~\ref{thm:infrank}.

\paragraph{Goncharov's proof sketch.}
In \cite[Section~1]{Gon80} a computable structure
is called \emph{unbounded} relative to a computable family $\psi=\{\psi_{ij}\}$ of quantifier-free formulae if it has a
computable copy, presented as a computable union of finite partial substructures $M_0\subseteq M_1\subseteq\cdots$, with
the following property: for every $t_0$ and every unbounded non-decreasing computable function $g$ there are $t\ge t_0$
and an embedding of $M_t$ into $M_{t+1}$ which is the identity on $M_{t_0}$ and which sends some tuple of elements below
$g(t)$ that satisfies $\bigwedge_{j\le t+1}\psi_{ij}$ in $M_{t+1}$, for some $i\le t$, to a tuple that does not. (Here the
$M_t$ are finite subsets with the restriction of the atomic diagram; for a group with an element of infinite order they
are not subgroups.) The Proposition of that section shows, by a finite injury construction, that an unbounded structure
has a computable sequence of computable copies such that for $i\ne j$ no computable map from the $i$-th copy to the
$j$-th is a homomorphism preserving the truth and the falsity of the formulae of $\psi$. Moreover, given any computable
class of computable structures, one can construct a copy with no such computable map into any member of the class.
Theorem~1 of \cite{Gon80} states that every computable abelian group of infinite rank is unbounded, for formulae
$\psi_{ij}$ saying that a tuple satisfies no non-trivial linear relation with coefficients bounded by $j$. Its proof is
written for arbitrary abelian groups, not only for torsion-free ones: it fixes an element of infinite order and, in a
finitely generated subgroup, splits off a pure subgroup containing the elements already present, and then the torsion
part of a complement. (Only the torsion-free case is recorded there as a corollary, with a reference to Nurtazin.) Since
a computable isomorphism preserves all formulae, the copies obtained in this way are pairwise not computably isomorphic
as groups. This gives the theorem for $G$. For $(G,\bar c)$, we name the images of $\bar c$ in each copy.

\paragraph{A second proof, by the metatheorem.}
We first recall the setting of \cite{HTM}.
A \emph{pregeometry} on a set $X$ is an operator $\mathrm{cl}$ on the subsets of $X$ such that
(1)~$A\subseteq\mathrm{cl}(A)$ and $\mathrm{cl}(\mathrm{cl}(A))=\mathrm{cl}(A)$;
(2)~$A\subseteq B$ implies $\mathrm{cl}(A)\subseteq\mathrm{cl}(B)$;
(3)~(finite character) $\mathrm{cl}(A)$ is the union of the sets $\mathrm{cl}(B)$ with $B\subseteq A$ finite; and
(4)~(exchange) if $a\in\mathrm{cl}(A\cup\{b\})$ and $a\notin\mathrm{cl}(A)$, then $b\in\mathrm{cl}(A\cup\{a\})$.
One should think of $\mathrm{cl}(A)$ as the ``span'' of $A$; the model example is the linear span in a vector space. A
set is \emph{independent} if none of its elements lies in the closure of the others, a \emph{basis} is a maximal
independent set, and all bases have the same cardinality, the \emph{dimension}. A pregeometry on a structure $M$ is
\emph{relatively intrinsically c.e.}\ if in every copy of $M$ the relations $x\in\mathrm{cl}(y_1,\dots,y_n)$ are
c.e.\ relative to the atomic diagram of the copy, uniformly in $n$ \cite[Definition~2.1]{HTM}. This is the case when
these relations are defined in $M$, uniformly in $n$, by computable infinitary existential formulae.

For an abelian group $G$ and $A\subseteq G$ let
\[
\mathrm{cl}(A)=\{x\in G:\ nx\in\gen A\ \text{for some integer }n\ne0\}.
\]
Thus $x\in\mathrm{cl}(A)$ iff the image of $x$ in the torsion-free group $G/T(G)$ depends linearly on the image of $A$
(in the divisible hull of $G/T(G)$, which is a vector space over $\Q$). So $\mathrm{cl}$ is a pregeometry on $G$; this
is, of course, linear (Pr\"ufer) independence over $\Z$. Here $\mathrm{cl}(\emptyset)=T(G)$, the dimension is the rank of
$G$, and a \emph{basis} is a maximal $\Z$-independent set. A tuple $\bar u$ is \emph{independent over} $\bar c$ if
$\sum_in_iu_i\in\mathrm{cl}(\bar c)$ only when all $n_i=0$. The relations $x\in\mathrm{cl}(y_1,\dots,y_n)$ are defined by
computable infinitary existential formulae (effective disjunctions of the equations $kx=\sum_im_iy_i$ with $k\ne0$), so
$\mathrm{cl}$ is relatively intrinsically c.e. The two conditions of \cite{HTM} read as follows for a computable structure
$M$ with such a pregeometry.
\begin{description}[leftmargin=1.6cm,style=nextline]
\item[Condition G] (i) Independent tuples are \emph{locally indistinguishable}: for every tuple $\bar c$, all tuples
$\bar u,\bar v$ of the same length that are independent over $\bar c$, and every existential formula $\varphi$ with
$M\models\varphi(\bar c,\bar u)$, there is $\bar w$ independent over $\bar c$ with $M\models\varphi(\bar c,\bar w)$ and
$w_i\in\mathrm{cl}(\bar c,v_1,\dots,v_i)$ for all $i$. (ii) The set of existential formulae $\varphi(\bar c,\bar x)$ that are
satisfied by some tuple independent over $\bar c$ is c.e., uniformly in $\bar c$.
\item[Condition B] Dependent elements are dense: there is $m$ such that whenever $\bar c$ contains at least $m$ independent
elements, $\psi$ is quantifier-free, $a\in M$ and $M\models\exists\bar y\,\psi(\bar c,\bar y,a)$, there is
$b\in\mathrm{cl}(\bar c)$ with $M\models\exists\bar y\,\psi(\bar c,\bar y,b)$.
\end{description}
\noindent Let us explain the intuition behind the two conditions. Condition~G says that independent tuples cannot be
told apart by existential formulae: whatever such a formula says about one independent tuple is also true of independent
witnesses that can be found inside the closure of any other independent tuple. This is what allows us to build a copy
while keeping a basis under control. Condition~B says that no existential formula can force an element to be independent
of $\bar c$. So a construction can always replace an element that was meant to be independent by a dependent one, and
this is how one builds a copy without a computable basis. In the terminology of \cite{HTM}, the conclusion of the next
theorem says that $M$ has the \emph{Mal'cev property}.

\begin{theorem}[metatheorem; {\cite[Theorem~1.2, Propositions~3.1 and~3.4]{HTM}}]\label{thm:meta}
Let $M$ be a computable structure with a relatively intrinsically c.e.\ pregeometry of infinite dimension. If $M$ satisfies
Conditions~G and~B, then $M$ has a computable copy $\mathcal G$ with a computable basis and a computable copy $\mathcal B$
with no computable basis, and there is a $\Delta^0_2$ isomorphism $\mathcal G\to\mathcal B$.
\end{theorem}

\noindent We remark that Condition~G is a property of the given computable presentation of $M$, and not only of its
isomorphism type \cite[Remark~3.3]{HTM}. This causes no difficulty below, because Proposition~\ref{prop:condG} holds for
every computable presentation. The copy $\mathcal B$ is obtained in \cite[Proposition~3.4]{HTM} from a copy with a
computable basis by a finite injury construction, which is only sketched there.

\begin{proposition}[Melnikov {\cite[Lemmas~3.11 and~3.12]{Mel}}]\label{prop:condG}
Every computable abelian group of infinite rank, torsion-free or not, satisfies Condition~G.
\end{proposition}
\noindent For torsion-free groups both conditions are verified in \cite[Section~4.4]{HTM}. The existence of $\mathcal G$
is Dobritsa's Theorem \cite{Dob83}; see \cite[Proposition~3.10]{Mel}. Condition~B for arbitrary abelian groups is not
stated in these sources, so we verify it.

\begin{lemma}\label{lem:condB}
Every abelian group $G$ satisfies Condition~B with $m=1$.
\end{lemma}
\begin{proof}
Suppose $\bar c$ contains an element $u$ of infinite order, and suppose $G\models\psi(\bar c,\bar w,a)$, where $\psi$ is
quantifier-free. Replacing $\psi$ by a true disjunct of its disjunctive normal form, we may assume that $\psi$ is a
conjunction of equations $t_i(\bar c,\bar w,a)=0$ and inequations $s_j(\bar c,\bar w,a)\ne0$, where the $t_i,s_j$ are
$\Z$-linear terms. We need to find $b\in\mathrm{cl}(\bar c)$ and $\bar w'$ such that $G\models\psi(\bar c,\bar w',b)$.

Let $X$ be the subgroup generated by $\bar c,\bar w,a$, and let $C=X\cap\mathrm{cl}(\bar c)$. Then $X/C$ is finitely
generated and torsion-free, hence free. Therefore $X=C\oplus W$, where $W$ is free on some $h_1,\dots,h_k$. The idea is
to map the generators $h_l$ into $C$ without destroying the inequations. More formally, we define a homomorphism
$\tau\colon X\to C$ that is the identity on $C$ and has $\tau(h_l)=m_lu$ for suitable integers $m_l$, so that
$\tau(x_j)\ne0$ for each of the finitely many non-zero elements $x_j=s_j(\bar c,\bar w,a)$.

The integers $m_l$ are chosen for $l=k,k-1,\dots,1$ in turn. Suppose we replace $h_k$ by $m_ku$ and keep the other
generators. An element $x=g+\sum_{l\le k}n_lh_l\ne0$, where $g\in C$, is sent to $(g+n_km_ku)+\sum_{l<k}n_lh_l$. The latter
can be zero only if $n_l=0$ for all $l<k$, $n_k\ne0$ and $n_km_ku=-g$. Since $u$ has infinite order, this excludes at most
one value of $m_k$ for each $x_j$. Choose $m_k$ that avoids these finitely many values. Then continue in the same way with
$h_{k-1}$ and the images of the $x_j$, and so on.

Now put $b=\tau(a)$ and $\bar w'=\tau(\bar w)$. Since $\tau$ is a homomorphism that fixes $\bar c$, the equations
$t_i(\bar c,\bar w',b)=\tau(t_i(\bar c,\bar w,a))=0$ hold, and the inequations hold by the choice of $\tau$. Thus
$G\models\psi(\bar c,\bar w',b)$, and $b\in C\subseteq\mathrm{cl}(\bar c)$.
\end{proof}

\begin{proposition}\label{prop:malcev}
Let $G$ be a computable abelian group of infinite rank. Then $G$ has a computable copy $\mathcal G$ with a computable basis
and a computable copy $\mathcal B$ with no computable basis, and there is a $\Delta^0_2$ isomorphism $\mathcal G\to\mathcal B$.
\end{proposition}
\begin{proof}
This follows from Theorem~\ref{thm:meta}, Proposition~\ref{prop:condG} and Lemma~\ref{lem:condB}.
\end{proof}

\begin{proof}[Second proof of Theorem~\ref{thm:infrank}]
Let $\mathcal G,\mathcal B$ be as in Proposition~\ref{prop:malcev}, and let $\tau\colon\mathcal G\to\mathcal B$ be a
$\Delta^0_2$ isomorphism. Let $\bar c_{\mathcal G}$ be the image of $\bar c$ under some isomorphism $G\to\mathcal G$. Then
$(\mathcal G,\bar c_{\mathcal G})$ and $(\mathcal B,\tau(\bar c_{\mathcal G}))$ are computable copies of $(G,\bar c)$ that
are $\Delta^0_2$-isomorphic. We claim that they are not computably isomorphic. Indeed, a computable group isomorphism
$\mathcal G\to\mathcal B$ would carry the computable basis of $\mathcal G$ to a computable basis of $\mathcal B$, which is
impossible. It remains to apply another theorem of Goncharov, stated in \cite[Section~1]{Gon80} and proved in
\cite{Gon82}: a structure with two computable copies that are $\Delta^0_2$-isomorphic but not computably isomorphic has
computable dimension $\omega$.
\end{proof}

\section{The module \texorpdfstring{$M_p(G)$}{M\_p(G)} and the tensor product}\label{app:tensor}

This appendix is for the reader who wishes to compare the explicit definition of $M_p(G)$ in
Section~\ref{subsec:scalar} with the tensor product $\J_p\otimes_\Z G$; nothing in the paper depends on it. Recall that,
for an abelian group $G$, the tensor product $\J_p\otimes_\Z G$ is a $\J_p$-module generated by elements $c\otimes g$
($c\in \J_p$, $g\in G$) which are additive in each argument and satisfy $c'(c\otimes g)=c'c\otimes g$. It is characterised by
the following property: for every $\J_p$-module $N$ and every homomorphism $\varphi\colon G\to N$ there is a unique
$\J_p$-linear map $\J_p\otimes_\Z G\to N$ sending $1\otimes g$ to $\varphi(g)$ for all $g$ (namely,
$c\otimes g\mapsto c\varphi(g)$).

\begin{proposition}\label{prop:tensor}
Let $G$ be a group of finite rank with a rational basis $\bar b$, and let $M$, $\iota$ and $q_M$ be defined by
\eqref{eq:M}. There is a unique $\J_p$-linear map $\Theta\colon\J_p\otimes_\Z G\to M$ with $\Theta(1\otimes g)=\iota(g)$ for
all $g\in G$, and $\Theta$ is an isomorphism. Moreover $q_M\circ\Theta=\mathrm{id}\otimes q$, where $\J_p\otimes_\Z\Q^r$ is
identified with $\Q_p^r$ by $c\otimes v\mapsto cv$; and $\Theta$ maps the image of $\Z_{(p)}\otimes_\Z G$ onto
$G_{(p)}=\{y\in M:q_M(y)\in\Q^r\}$.
\end{proposition}
\begin{proof}
By \ref{M:univ}, the pair $(M,\iota)$ has the property that characterises $\J_p\otimes_\Z G$ together with the map
$g\mapsto1\otimes g$. Thus, there are unique $\J_p$-linear maps $\Theta\colon\J_p\otimes_\Z G\to M$ and
$\Theta'\colon M\to\J_p\otimes_\Z G$ with $\Theta(1\otimes g)=\iota(g)$ and $\Theta'(\iota(g))=1\otimes g$, and by the
uniqueness clauses $\Theta'\Theta$ and $\Theta\Theta'$ are the identity maps. The maps $q_M\circ\Theta$ and
$\mathrm{id}\otimes q$ are $\J_p$-linear and both send $1\otimes g$ to $q(g)$, so they are equal. Finally, the image of
$\Z_{(p)}\otimes_\Z G$ in $\J_p\otimes_\Z G$ consists of the elements $s^{-1}\otimes g$ with $s$ coprime to $p$, and
$\Theta(s^{-1}\otimes g)=s^{-1}\iota(g)$. These elements form $G_{(p)}$, which is equal to $\{y\in M:q_M(y)\in\Q^r\}$ by
Lemma~\ref{lem:scalar}(d).
\end{proof}

\noindent Thus, Lemma~\ref{lem:scalar} is the same statement whether $M$ is read as the tensor product or as the module
\eqref{eq:M} (for part (a) one also uses the standard identification of $\Z_{(p)}\otimes_\Z G$ with the group of
fractions). In the tensor product approach, property \ref{M:rel} is the statement that $\J_p$ is flat over $\Z$, applied to
the homomorphism $\Z^m\to G$ given by $\bar g$; the proof in Section~\ref{subsec:scalar} replaces the appeal to flatness.

\end{document}